\documentclass[11pt,reqno,a4paper]{amsart}
\usepackage{amsmath,amssymb,amsthm,mathrsfs,bm}
\usepackage[a4paper,margin=1in]{geometry}
\usepackage{needspace}
\usepackage{booktabs}
\usepackage{xcolor}
\usepackage{hyperref}
\usepackage[nameinlink,capitalize,noabbrev]{cleveref}
\hypersetup{colorlinks=true,linkcolor=black,citecolor=black,urlcolor=black}
\hypersetup{bookmarksdepth=2,pdfauthor={Jiahe Shen},pdftitle={Chowla's nonvanishing conjecture over global function fields of odd characteristic}}

\numberwithin{equation}{section}
\theoremstyle{plain}
\newtheorem{thm}{Theorem}[section]
\newtheorem{prop}[thm]{Proposition}
\newtheorem{lemma}[thm]{Lemma}

\newtheorem{cor}[thm]{Corollary}
\theoremstyle{definition}
\newtheorem{defi}[thm]{Definition}
\newtheorem{rmk}[thm]{Remark}
\newtheorem{example}[thm]{Example}

\crefname{thm}{theorem}{theorems}
\Crefname{thm}{Theorem}{Theorems}
\crefname{prop}{proposition}{propositions}
\Crefname{prop}{Proposition}{Propositions}
\crefname{lemma}{lemma}{lemmas}
\Crefname{lemma}{Lemma}{Lemmas}
\crefname{conj}{conjecture}{conjectures}
\Crefname{conj}{Conjecture}{Conjectures}
\crefname{cor}{corollary}{corollaries}
\Crefname{cor}{Corollary}{Corollaries}
\crefname{defi}{definition}{definitions}
\Crefname{defi}{Definition}{Definitions}
\crefname{rmk}{remark}{remarks}
\Crefname{rmk}{Remark}{Remarks}
\crefname{example}{example}{examples}
\Crefname{example}{Example}{Examples}

\newcommand{\F}{\mathbb{F}}
\newcommand{\Z}{\mathbb{Z}}
\newcommand{\Q}{\mathbb{Q}}
\newcommand{\R}{\mathbb{R}}
\newcommand{\C}{\mathbb{C}}
\newcommand{\E}{\mathbb{E}}

\renewcommand{\P}{\mathbb{P}}

\DeclareMathOperator{\Hom}{Hom}

\DeclareMathOperator{\ord}{ord}
\DeclareMathOperator{\supp}{supp}
\renewcommand{\Re}{\operatorname{Re}}

\newcommand{\OO}{\mathcal{O}}
\newcommand{\ind}{\mathbf{1}}
\DeclareMathOperator{\Gal}{Gal}
\DeclareMathOperator{\Pic}{Pic}
\DeclareMathOperator{\Div}{Div}
\DeclareMathOperator{\Jac}{Jac}
\DeclareMathOperator{\Tr}{Tr}
\DeclareMathOperator{\diag}{diag}
\DeclareMathOperator{\Art}{Art}
\DeclareMathOperator{\red}{red}
\DeclareMathOperator{\Ram}{Ram}
\DeclareMathOperator{\Frob}{Frob}

\IfFileExists{CJKutf8.sty}{\usepackage{CJKutf8}}{}
\ifdefined\CJK
  
\else
  
\fi

\title[Central nonvanishing over global function fields]{Chowla's nonvanishing conjecture over global function fields of odd characteristic}
\author{Jiahe Shen}
\date{\today}
\usepackage{tikz}
\usetikzlibrary{arrows.meta,positioning,calc}
\begin{document}
\begin{abstract}
We prove a function field analogue of Chowla's conjecture on the nonvanishing of quadratic Dirichlet $L$-functions at the central point. More precisely, let $F$ be a fixed global function field of odd characteristic. We prove that the proportion of quadratic characters $\chi$ of $F$ of conductor degree $n$ for which $L(1/2,\chi)=0$ is $O_F(n^{-1/2000})$. In particular, over $\F_q(T)$ this resolves the central point case of the conjecture of Koymans-Pagano-Shusterman \cite[Conjecture~1]{KPS} for every odd $q$ and both parities of the polynomial degree. Our proof builds on their $2$-adic approach, with the key observation that the even multiplicity of a central zero allows us to use off-diagonal Artin pairings and thereby replace quartic spin symbols with quadratic character sums.
\end{abstract}

\thanks{The author thanks Will Sawin for drawing his attention to the work of Koymans-Pagano-Shusterman \cite{KPS} and for suggesting that he investigate further extensions of their results. The author acknowledges support from Ivan Corwin's NSF grant DMS-2246576 and Simons Investigator grant~929852.}

\maketitle

\bigskip
{\raggedright

\par}

\bigskip
\setcounter{tocdepth}{1}
\tableofcontents
\newpage

\section{Introduction}\label{sec:introduction}

Chowla \cite{Chowla} conjectured that $L(1/2,\chi)\ne0$ for every primitive quadratic Dirichlet character over $\Q$. Over the rational function field $\F_q(T)$, Li \cite[Theorem~1.3]{Li} constructed infinitely many quadratic extensions with a central zero for every odd prime power $q$. Koymans-Pagano-Shusterman \cite[Conjecture~1]{KPS} formulated the following statistical version of Chowla's conjecture. Fix an odd prime power $q$ and a point $s$ on the critical line $\Re s=1/2$. Among squarefree polynomials $D\in\F_q[T]$ of degree $d$, the proportion for which $L(s,\chi_D)\ne0$ should tend to one as $d\to\infty$.

We prove the central point case $s=1/2$ of this conjecture for every odd $q$. We obtain a power saving in $d$ even after fixing the leading coefficient of $D$. More generally, we prove a quantitative nonvanishing theorem over any fixed global function field of odd characteristic.

Here $\chi_D(f):=(\frac{D}{f})$ is the Jacobi symbol and
$$
L(s,\chi_D):=\sum_{\substack{f\in\F_q[T]\\ f\ \mathrm{monic}}}\frac{\chi_D(f)}{|f|^s},\qquad |f|:=q^{\deg f}.
$$
We use the continuation of the series from $\Re s>1$. In the notation of Koymans-Pagano-Shusterman \cite[Conjecture~1]{KPS}, the proportion in question is
$$
\delta_q(s;d):=\frac{\#\{D\in\F_q[T]\mid \deg D=d,\ D\text{ squarefree},\ L(s,\chi_D)\ne0\}}{\#\{D\in\F_q[T]\mid \deg D=d,\ D\text{ squarefree}\}}.
$$
Koymans-Pagano-Shusterman \cite[Theorem~1.1]{KPS} proved the conjectured limit at the center for $q\equiv1\pmod8$ and $d$ odd. We show that
\begin{equation}\label{eq:delta}
1-\delta_q(1/2;d)\ll_q d^{-1/2000}
\end{equation}
for both parities of $d$ and every odd $q$.

\subsection{Main results}
Throughout the paper, $C$ is a smooth projective geometrically connected curve over $\F_q$, $q$ is odd, and $F:=\F_q(C)$. Let $\mathcal X_F(n)$ be the set of quadratic Hecke characters of $F$ of conductor degree $n>0$. For $\chi\in\mathcal X_F(n)$ we use the Euler product over all places of $F$,
$$
L(s,\chi):=\prod_{v\in\Omega_F}(1-\chi(v)q_v^{-s})^{-1},\qquad q_v:=q^{\deg v},
$$
where $\Omega_F$ is the set of closed points of $C$ and $\chi(v)$ is $1$, $-1$ or $0$ according as $v$ splits, is inert or ramifies in the corresponding quadratic extension. The conductor is the sum of the ramified places. We recall in \Cref{sec:preliminaries} why $L(s,\chi)$ is a polynomial in $q^{-s}$.

\begin{thm}\label{thm:main}
For every fixed global function field $F$ of odd characteristic and every $n>0$ for which $\mathcal X_F(n)$ is nonempty, we have
$$
\frac{\#\{\chi\in\mathcal X_F(n)\mid L(1/2,\chi)=0\}}{|\mathcal X_F(n)|}\ll_F n^{-1/2000}.
$$
\end{thm}

The conductor degree $n$ is necessarily even, and $|\mathcal X_F(n)|\asymp_F q^n$ for all sufficiently large even $n$ by \Cref{prop:family}. The exponent in \Cref{thm:main} is independent of the genus and the constant field. We make no attempt to optimize it.

Let $X\to C$ be the double cover associated to $\chi$. Since $L(s,\chi)=Z_X(q^{-s})/Z_C(q^{-s})$, where $Z$ denotes the zeta function of a curve, \Cref{thm:main} says that with probability tending to one the order of vanishing of the zeta function at the center stays the same on passing from $C$ to $X$. This formulation also applies when $Z_C(q^{-1/2})=0$.

For $F=\F_q(T)$ let $\mathcal H_d$ be the set of monic squarefree polynomials of degree $d$ in $\F_q[T]$. Given $D\in\mathcal H_d$ and $a\in\F_q^\times$, let $\chi$ be the quadratic Hecke character attached to $\F_q(T)(\sqrt{aD})$. The finite Euler factors agree with those of $L(s,\chi_{aD})$. At infinity we have $aD=T^d(a+O(1/T))$. Thus
\begin{equation}\label{eq:infinity}
L(s,\chi_{aD})=(1-\chi(\infty)q^{-s})L(s,\chi),\qquad
\chi(\infty)=
\begin{cases}
0 & d\text{ odd},\\
a^{(q-1)/2} & d\text{ even},
\end{cases}
\end{equation}
where we identify the two signs in $\F_q$ with $\pm1$. Since the Euler factor at infinity is finite and nonvanishing on the critical line, \Cref{thm:main} gives the following result for the usual Dirichlet $L$-functions, in which this factor is omitted.

\begin{cor}\label[cor]{cor:rational}
For every odd prime power $q$, every $a\in\F_q^\times$ and every $d\ge1$, we have
$$
\frac{\#\{D\in\mathcal H_d\mid L(1/2,\chi_{aD})=0\}}{|\mathcal H_d|}\ll_q d^{-1/2000}.
$$
In particular, \eqref{eq:delta} holds.
\end{cor}

\begin{proof}
The finite ramified places are the prime divisors of $D$, and by \eqref{eq:infinity} the place at infinity ramifies precisely when $d$ is odd. Hence the conductor degree is $n=d+1$ for $d$ odd and $n=d$ for $d$ even. Distinct $D$ give distinct characters. By \Cref{thm:main} and \Cref{prop:family}, at most $O_q(q^n n^{-1/2000})$ of these characters have $L(1/2,\chi)=0$. Dividing by $|\mathcal H_d|\asymp_q q^d$ and using \eqref{eq:infinity} gives the desired bound. Averaging over $a$ proves \eqref{eq:delta}.
\end{proof}

\subsection{Earlier work}\label{subsec:history}
One way to prove nonvanishing is to compare the first two moments of the central value. Over $\Q$, Jutila \cite{Jutila} obtained in this way a lower bound of order $X/\log X$ for the number of fundamental discriminants $|D|\le X$ with nonzero central value. Soundararajan \cite[Theorem~1]{Sound} introduced a mollifier into the moment calculation and proved nonvanishing for at least $7/8$ of the characters $\chi_{8d}$ with $d$ positive, odd and squarefree.

Over function fields there are two natural limiting questions. With the genus fixed one can let $q$ grow and study the distribution of Frobenius conjugacy classes. The symplectic model of Katz-Sarnak \cite{KS} predicts that a prescribed eigenvalue should occur with probability zero in the limit. For hyperelliptic curves of fixed genus at least two, the generic irreducibility theorem of Chavdarov \cite[Theorem~2.3]{Chav} gives density-one nonvanishing in this regime. Indeed a central zero would force a factor of degree at most two in the zeta numerator. Our interest is in the opposite order of limits, with $q$ fixed and the degree of the conductor tending to infinity.

For the family $\mathcal H_{2g+1}$, Rudnick \cite[Theorem~1 and Corollary~3]{Rudnick} computed averages of traces of powers of Frobenius and deduced a one-level density theorem. Bui-Florea \cite[Corollary~2.1]{BF} refined this analysis and obtained the lower bound $(19-\cot(1/4))/16=0.9427\ldots$ for the lower limiting proportion of nonvanishing. Ellenberg-Li-Shusterman \cite[Theorem~1.2]{ELS} approached the problem through the action of Frobenius on torsion of the Jacobian. For a fixed odd prime $p$ and $q=p^k$, their upper bound for the proportion of vanishing in the hyperelliptic family tends to zero as $k\to\infty$, uniformly in the genus. These estimates leave open the possibility of a positive density of central zeros over a fixed finite field.

The $2$-adic approach we follow goes back to Alexander Smith \cite[Sections~2 and~6]{Smith17}. For an imaginary quadratic field, one can read off the $4$-rank of the class group from a R\'edei matrix of quadratic residue symbols between the ramified primes. How does the $8$-rank vary when we fix this matrix? Smith's idea was to vary the primes in a product of prime sets, keeping their pairwise symbols fixed, and to study the pairings that determine which classes lift to the next power of two. In his work on twist families, Smith analyzes the initial Selmer groups by partitioning the twists into such products \cite[Sections~7 and~8]{SmithII} and studies the higher Selmer groups by varying the Cassels-Tate pairing within them \cite[Section~4]{SmithI}.

Smith \cite[Theorem~1.9]{SmithI} determined the joint distribution of the $2^j$-ranks, $j\ge2$, of the class groups of imaginary quadratic fields, in agreement with Gerth's extension \cite{Gerth} of the Cohen-Lenstra heuristics \cite{CL}. For instance, conditional on the $4$-rank being $r$, the limiting distribution of the $8$-rank is that of the nullity of a uniform $r$ by $r$ matrix over $\F_2$. For the initial step, Koymans-Pagano \cite[Theorem~1.1]{KPRed} obtained an exponential rate of convergence for the corank distribution of random R\'edei matrices. For real quadratic fields, Koymans-Pagano \cite[Theorem~1.1]{KPPell} combined Smith's method with new reciprocity laws to prove the conjecture of Stevenhagen \cite[Conjecture~1.2]{Stevenhagen} on the frequency with which the negative Pell equation $x^2-dy^2=-1$ has an integral solution as $d$ ranges over positive squarefree integers.

A particularly close analogue of our nonvanishing problem comes from quadratic twists of elliptic curves over $\Q$. Under hypotheses on the rational $2$-torsion and isogenies of the curve, Smith \cite[Theorem~1.2]{SmithI} proved that the $2^\infty$-Selmer coranks zero and one each occur with density $1/2$. Combining this result with their rank zero $2$-converse, Burungale-Tian \cite[Theorems~1.1 and~1.2]{BT} proved the even parity case of Goldfeld's conjecture \cite[Section~B]{Goldfeld} for the congruent number curve. For $E^{(d)}:dy^2=x^3-x$, they showed that $L(1,E^{(d)})\ne0$ for almost all positive squarefree $d\equiv1,2,3\pmod8$. More recently, OpenAI \cite{OpenAIGoldfeld,OpenAIMeanRank} announced a complete proof of Goldfeld's conjecture for every elliptic curve over $\Q$, establishing that its quadratic twists have analytic ranks zero and one each with density $1/2$ and that their average analytic rank tends to $1/2$.

Koymans-Pagano-Shusterman \cite[Theorem~1.1 and Corollary~1.2]{KPS} established density-one nonvanishing for fixed $q\equiv1\pmod8$ in odd degree. More precisely, among all squarefree polynomials of odd degree $d$, including nonmonic ones, they showed that at most $C_0 q^{d+1}d^{-c}$ have a central zero, with $C_0,c>0$ absolute. For $q\equiv3\pmod4$, Pagano \cite{Pagano} had earlier announced a density-one result in joint work with Koymans and Shusterman. The special feature of the center in our proof is that $q^{1/2}$ is fixed by $\alpha\mapsto q/\alpha$. At a general point $s$ on the critical line the two eigenvalues $q^s$ and $q^{1-s}$ can be distinct. The corresponding case of the conjecture lies beyond our argument.

\subsection{Obstacles to extending the argument of Koymans-Pagano-Shusterman}\label{subsec:kps}
For $F=\F_q(T)$, $q\equiv1\pmod8$ and $\deg D$ odd, Koymans-Pagano-Shusterman \cite[Propositions~2.9 and~2.14]{KPS} study which quadratic characters lift to cocycles modulo successively higher powers of two. Two features of this setting enter at the start. The two square roots of $q$ are $\pm q_0$ with $q_0\in\Z_2$ and $q_0\equiv1\pmod4$, and the place at infinity is ramified. For the other odd residue classes of $q$ modulo eight we must work over a quadratic extension of $\Q_2$. In even degree, infinity is unramified. Over a general base curve there is a further difficulty. For quadratic characters $\chi_f,\chi_g$ attached to $f,g\in F^\times$, equality on every inertia group $I_v$ means that all the valuations of $f/g$ are even. Thus
$$
\chi_f|_{I_v}=\chi_g|_{I_v}\ \text{for every }v \quad\Longleftrightarrow\quad \operatorname{div}(f/g)=2D\ \text{for some divisor }D.
$$
On $\P^1$ the degree-zero divisor $D$ is principal, so $f/g$ is a constant times a square. On a general curve $D$ can represent a nonzero divisor class of order two. The two characters then differ by an everywhere unramified character even after fixing the constant twist, as in \eqref{eq:unramified-torsion}.

A second difficulty arises at the higher lifts. To exclude every nonzero class that lifts indefinitely, one must deal with the case in which only one direction survives. Over $\F_2$ the surviving line has a single nonzero class, so one must evaluate the Artin pairing on the diagonal. In the argument of Koymans-Pagano-Shusterman \cite[Section~1.2 and Theorem~8.8]{KPS}, the quadratic symbol obtained by differencing on the diagonal is trivial. Their treatment of the diagonal uses a quartic spin symbol and quartic reciprocity under the assumption $q\equiv1\pmod8$.

\subsection{Two independent lifts as the key new input}\label{subsec:new}
The key new input of this paper is to test two independent classes against each other at every level. A central zero forces two such classes to survive simultaneously. Thus we can stop as soon as the surviving classes span at most one direction over the residue field. This observation allows us to use an off-diagonal pairing throughout the proof.

Let $X\to C$ be the double cover attached to $\chi$, with involution $\iota$. Write $T:=T_2\Jac(X)$ and let $\Phi$ be arithmetic Frobenius. The eigenvalues pulled back from $C$ cancel in $Z_X/Z_C$. By \Cref{prop:spectrum} the remaining factor is
$$
L(s,\chi)=\det(1-q^{-s}\Phi\mid V^-),\qquad V^-:=\{t\in T\otimes_{\Z_2}\Q_2\mid\iota t=-t\}.
$$
The Weil pairing restricts to a nondegenerate alternating form on $V^-$. If $t,t'$ are eigenvectors with eigenvalues $\alpha,\alpha'$ after extending scalars, then
$$
\alpha\alpha'\langle t,t'\rangle=\langle\Phi t,\Phi t'\rangle=q\langle t,t'\rangle.
$$
Choose a $2$-adic image $\lambda$ of $\sqrt q$. Since $q/\lambda=\lambda$ and $\Phi$ is semisimple, the $\lambda$-eigenspace pairs nondegenerately with itself. Its dimension is therefore even. In particular,
$$
L(1/2,\chi)=0\quad\Longrightarrow\quad \dim_{\overline{\Q}_2}\ker(\Phi-\lambda\mid V^-\otimes_{\Q_2}\overline{\Q}_2)\ge2.
$$
Both directions have the same Frobenius eigenvalue. This is the feature of the central point that we use.

Let $\OO$ be the ring of integers of $\Q_2(\lambda)$, let $k$ be its residue field and put $A_m:=\OO/2^m\OO$ for $m\ge1$ and $A:=A_1$. We write $\red$ for reduction to $k$ and a bar for reduction to $A$. The two reductions differ when $q\equiv3\pmod4$. An integral anti-invariant \emph{eigenfunctional} is a $\Z_2$-linear form $f:T\to\OO$ satisfying
$$
f(\Phi t)=\lambda f(t),\qquad f(\iota t)=-f(t)\qquad(t\in T).
$$
When there is a central zero, we take two members of a basis of the lattice of these forms. The lattice is saturated, so their reductions to $k$ remain independent.

To compare the two forms as $X$ varies, we record one entry of a two-dimensional Galois representation at each branch prime. For the conductors under consideration we can write the branch divisor as $D_x=Q+x_1+\cdots+x_r$ with $\deg Q$ odd. Denote the character by $\chi_x$, written additively on $G_F:=\Gal(F^{\rm sep}/F)$. Let $\chi_{\Frob}:G_F\to\Z_2$ record the $2$-adic component of the action on constants, so that $\chi_{\Frob}(\Frob_v)=\deg v$. By \Cref{lem:extend} and \Cref{rmk:functional}, $f$ gives a representation
$$
g\longmapsto M_g:=\begin{pmatrix}\rho_x(g)&z_f(g)\\0&1\end{pmatrix},\qquad
\rho_x(g):=(-1)^{\chi_x(g)}\lambda^{\chi_{\Frob}(g)}.
$$
On the geometric unramified abelian pro-$2$ quotient $T$ of the cover the matrices are $\left(\begin{smallmatrix}1&f(t)\\0&1\end{smallmatrix}\right)$. We normalize by requiring $z_f$ to vanish on the decomposition group $D_Q$. For a tame inertia generator $\sigma_i$ at $x_i$, we have
$$
M_{\sigma_i}=\begin{pmatrix}-1&z_f(\sigma_i)\\0&1\end{pmatrix},\qquad
f\longmapsto\bigl(\overline{z_f(\sigma_1)},\ldots,\overline{z_f(\sigma_r)}\bigr)\in A^r.
$$

As explained in \Cref{rmk:matrices}, the identity $M_{gh}=M_gM_h$ says that $z_f(gh)=z_f(g)+\rho_x(g)z_f(h)$. A continuous map satisfying this equation is a \emph{cocycle}. Write $Z_m(x)$ for the cocycles with this multiplier and values in $A_m$ that vanish on $D_Q$ and on inertia outside $D_x$. With $[r]:=\{1,\ldots,r\}$, put
$$
W_m(x):=\{(\overline{z(\sigma_i)})_{i\in[r]}\mid z\in Z_m(x)\},\qquad A^r\supseteq W_1(x)\supseteq W_2(x)\supseteq\cdots.
$$
We call $u,v\in A^r$ \emph{independent} if $\red(u),\red(v)$ are linearly independent over $k$. The first lift, from modulo two to modulo four, lets us detect unramified characters and hence retain independence on passing to inertia. By \Cref{prop:two},
$$
L(1/2,\chi_x)=0\quad\Longrightarrow\quad \text{there exist independent }u,v\in\bigcap_{m\ge1}W_m(x).
$$
The same pair works at every level because the two representations are integral. For example, when $A=\F_2$ and $\dim W_m(x)=d$, the number of ordered independent pairs is $(2^d-1)(2^d-2)$. This vanishes for both $d=0$ and $d=1$.

Independence alone does not separate the primes needed for the off-diagonal test. Even over $\F_2$ we could have $\supp u\subsetneq\supp v$, leaving no row $(u_i,v_i)=(1,0)$. Our first estimate shows that with high probability every independent pair lifting modulo four has many rows of each of the types $(1,0)$, $(0,1)$ and $(0,0)$. We use the first two types to vary a ramified prime and an evaluation prime separately. The third type lets us take differences while preserving both inertia vectors modulo two.

Even when $q\equiv1\pmod8$, the off-diagonal test simplifies the higher lifts by replacing the quartic spin symbol of Koymans-Pagano-Shusterman \cite[Theorem~8.8]{KPS} with a quadratic character.

\subsection{Two estimates for pairs of lifts}\label{subsec:informal}
Except for a proportion $O_F(n^{-1/200})$ of the family, we partition the characters into products of prime sets, called \emph{grids}. On a grid $\mathcal X=\prod_{i=1}^r\mathcal X_i$ we fix $Q$, the degrees and classes of the $x_i$ in $\Pic(C)/2\Pic(C)$, and an everywhere unramified twist. Put
$$
N:=\lfloor n^{1/100}\rfloor,\qquad M:=\lfloor(\log n)/1000\rfloor.
$$
Primes of degree at most $N$ are fixed. The other coordinates vary independently. We use the index sets
$$
I:=\begin{cases}
[r] & q\equiv1\pmod4,\\
\{i\in[r]\mid\deg x_i\text{ is even}\} & q\equiv3\pmod4,
\end{cases}
\qquad L:=\{i\in I\mid\deg x_i>N\}.
$$
Our choice of conductors ensures $|L|\ge0.24\log n$ and $r\le4\log n$. A pair $(u,v)\in A^r\times A^r$ is \emph{generic} if
$$
\#\{i\in L\mid (u_i,v_i)=(a,b)\}\ge M\qquad\text{for every }(a,b)\in A^2.
$$
When $q\equiv3\pmod4$, each $x_i$ with $i\in I$ splits into two primes over $F':=F\F_{q^2}$. For each $i\in L$ we make a fair choice between two systems of local data selecting opposite primes above every candidate for $x_i$. We call the collection of these choices an \emph{orientation}. Write $\P_*,\E_*$ for uniform averaging over the grid and the independent choices of orientation. When $q\equiv1\pmod4$ we average over the grid alone.

\medskip
\noindent\textbf{First lift (\Cref{prop:initial}).}
On every grid,
\begin{align*}
\begin{split}
\E_*\#\{(u,v)\in W_2(x)^2\mid (u,v)\text{ is generic}\}&\ll_F 1,\\
\P_*\bigl(W_2(x)\text{ contains an independent nongeneric pair}\bigr)&\ll_F n^{-1/600}.
\end{split}
\end{align*}
We discard the event in the second line once, using \eqref{eq:nested-spaces}. The first line bounds the sum of the probabilities that individual generic pairs survive the first lift.

\medskip
\noindent\textbf{Higher lifts (\Cref{prop:cancellation}).}
For $u,v\in W_m(x)$, \Cref{prop:artin} gives an $\F_2$-valued \emph{Artin pairing} with the property
$$
u\in W_{m+1}(x)\quad\Longrightarrow\quad \Art_{m,x}(u,v)=0.
$$
Fix an orientation and a generic pair $(u,v)$. For $2\le m\le M$, we bound the difference between the proportions of grid points giving the signs $+1$ and $-1$ by
$$
\bigl|\E_{x\in\mathcal X} g_m(x;u,v)\bigr|\le\exp(-n^{1/200}),\qquad
g_m(x;u,v):=\begin{cases}
(-1)^{\Art_{m,x}(u,v)} & u,v\in W_m(x),\\
0 & \text{otherwise}.
\end{cases}
$$
The denominator in this average is $|\mathcal X|$. This absolute error suffices even when the prescribed pair seldom lifts.

\medskip
To combine the estimates, put $p_m(u,v):=\P_*(u,v\in W_m(x))$. Only the sign $+1$ permits a further lift. Averaging over orientations gives
\begin{align*}
\begin{split}
p_{m+1}(u,v)&\le\P_*(g_m(x;u,v)=1)\\
&=\tfrac12\bigl(p_m(u,v)+\E_*g_m(x;u,v)\bigr)\\
&\le\tfrac12p_m(u,v)+\tfrac12\exp(-n^{1/200}).
\end{split}
\end{align*}
Iterating from level two and summing over the at most $|A|^{2r}\le16^r$ generic pairs yields
$$
\sum_{(u,v)\ {\rm generic}}p_M(u,v)\ll_F 2^{2-M}+16^r\exp(-n^{1/200}).
$$
A central zero supplies an independent pair for every orientation. Adding the two exceptional probabilities and using $2^{-M}\ll n^{-(\log 2)/1000}$ gives \Cref{thm:main}.

\subsection{Sketch of the proof of \texorpdfstring{\Cref{prop:initial}}{Proposition \ref{prop:initial}} (the first lift)}\label{subsec:curve}
We count pairs by translating the existence of a lift modulo four into linear equations over $\F_2$. The coefficients are quadratic residue symbols. The key point is that the count is robust under fixing the small primes. Indeed, by \eqref{eq:lengths} at most $0.05\log n$ indices in $I$ are small, whereas at least $0.24\log n$ are large. The symbols between two small primes are fixed. Once we account for reciprocity and the prescribed local data, the free symbols involving at least one large prime are jointly close to independent fair bits by \Cref{lem:law-R} and \Cref{lem:law-dual}. Even in a row indexed by a small prime, the entries in the large columns still vary. For a generic pair, these entries alone make the contribution of that row uniform in the independent model, regardless of the fixed symbols.

The resulting bound for the probability that a generic pair satisfies the equations offsets the number of possible pairs. The main issue is to show that pairs giving fewer independent equations occur with small probability.

\smallskip
\noindent\emph{The information supplied by the first lift.}
At a branch prime $x_i$ write $\Frob_i$ for a fixed lift of arithmetic Frobenius. The inertia matrix $M_{\sigma_i}$ squares to the identity. The tame relation therefore gives
$$
M_{\Frob_i}M_{\sigma_i}M_{\Frob_i}^{-1}=M_{\sigma_i}^{q^{\deg x_i}}=M_{\sigma_i}.
$$
Comparing upper right entries in the two orders of multiplication gives
$$
2z(\Frob_i)+(\rho_x(\Frob_i)-1)z(\sigma_i)=0.
$$
For $i\in I$, $c_i(x):=(\rho_x(\Frob_i)-1)/2$ belongs to $\OO$. If $z\in Z_2(x)$ realizes $w\in W_2(x)$, we can divide the congruence modulo four by two to obtain
$$
\bar z(\Frob_i)+\overline{c_i(x)}w_i=0\quad\text{in }A\qquad(i\in I).
$$

These equations explain how inertia can still detect a character on a curve of positive genus. Suppose that $\red(w)=0$. The character $\red(z)$ is everywhere unramified, so it factors through $H:=\Pic(C)/2\Pic(C)$. The equations above and the normalization at $Q$ give
$$
\red(z)(\Frob_i)=0\quad(i\in I),\qquad \red(z)(\Frob_Q)=0.
$$
Since $\deg Q$ is odd, the spanning condition in \Cref{def:typical} gives
$$
H=\langle[Q]\rangle\oplus\ker(\deg:H\to\F_2),\qquad \ker(\deg:H\to\F_2)=\langle[x_i]\mid i\in L,\ 2\mid\deg x_i\rangle.
$$
Thus $\red(z)=0$ by the perfect pairing of \Cref{lem:classes}, as we show in \Cref{lem:detection}. This is the step that preserves the independence of the eigenfunctionals.

\smallskip
\noindent\emph{Counting solutions.}
Consider first $q\equiv1\pmod4$. Here $A=k$ and $\bar z$ is additive. Let $\chi_{x_j}$ be the character ramified at $x_j$ outside a fixed set of auxiliary primes, chosen as in \Cref{subsec:aux}. For some unramified character $a$ with values in $k$, \Cref{lem:first-trivial} gives
$$
\bar z=\sum_{j=1}^r w_j\chi_{x_j}+a,\qquad \bigl(R+\overline{(\lambda-1)/2}\,D_{\rm par}\bigr)w=(a(\Frob_i))_{i\in[r]},
$$
where $D_{\rm par}:=\diag(\deg x_i\bmod2)$ and $R_{ij}:=\chi_{x_j}(\Frob_i)$ for $i\ne j$. The diagonal in \eqref{eq:R} contains $\chi_Q(\Frob_i)$. For an upper bound we can drop the equation at $Q$ and sum over the $O_F(1)$ possible $a$. This leaves the symbols against $Q$ free to vary the diagonal.

For $q\equiv1\pmod8$ a pair gives two binary columns. For $q\equiv5\pmod8$ we have $k=\F_4$, so the same binary matrix acts on four columns. If the rows of these columns on $L$ span the corresponding binary space affinely, \Cref{lem:Raction} gives the following bounds in the independent model.
$$
\begin{array}{c c c c}
\toprule
q\bmod8 & \text{binary columns} & \text{possible pairs} & \text{probability for a fixed pair}\\
\midrule
1 & 2 & 4^r & O_F(2^{-2r})\\
5 & 4 & 16^r & O_F(2^{-4r})\\
\bottomrule
\end{array}
$$
Generic pairs satisfy the spanning condition. Among all candidates, only an $O(n^{-1/600})$ fraction are nongeneric by \Cref{lem:labels}. For pairs failing the spanning condition, a nonzero binary combination of the columns is constant on $L$. Over $\F_4$ this combination can be taken to be the $\omega$-coefficient of a nonzero vector $b+\omega c$ in the span of the pair, where $\omega:=\overline{(\lambda-1)/2}$. The difficult case is $c=0$. Then the second equation of \eqref{eq:F4} prescribes $b_i$ at every odd-degree prime. The saving from these restrictions is quantified in \Cref{lem:constant-F4}.

For $q\equiv3\pmod4$ we have $A=\F_2[\epsilon]/(\epsilon^2)$ with $\epsilon:=\overline{\lambda-1}$ and $k=\F_2$. Write $w_i=a_i+\epsilon b_i$ on $I$ and $w_j=\epsilon t_j$ on $J:=[r]\setminus I$. Over $F'$ the cocycle modulo two becomes additive. Write $P_i$ for the chosen prime above $x_i$ and $P_i^*$ for its conjugate. Their respective inertia values are
$$
a_i+\epsilon b_i,\qquad (1+\epsilon)(a_i+\epsilon b_i)=a_i+\epsilon(b_i+a_i).
$$
Now $R$ is indexed by $I$, with the diagonal adjusted as in \eqref{eq:evenmatrix}. The extra term $\epsilon a_i$ introduces a second matrix $R'$ whose entries are obtained by evaluating characters ramified at $P_j^*$ at the primes $P_i$. In the notation of \Cref{lem:dual-system}, the two equations have the form
$$
Ra=(h_0(\Frob_i))_{i\in I},\qquad R'a=Rb+Bt+(\gamma_{P_i}(h_1))_{i\in I}.
$$
Here $B_{ij}:=\chi_{x_j}(\Frob_i)$ for $i\in I$, $j\in J$. The character $h_0$ is unramified over $F$, and $\gamma_{P_i}(h_1)$ evaluates a quadratic character over $F'$ at $P_i$. This character can ramify only at a fixed set of auxiliary primes. Hence there are $O_F(1)$ choices for $h_0,h_1$. Once $B$ and $h_0$ are fixed, $a$ determines $t$.

For a fixed pair on $I$ the equations prescribe first the action of $R$ and then that of $R'$ on the same two $a$-columns. Reciprocity applied to the norm and trace determines the diagonal of $R'$ from the local data (\Cref{lem:normtrace}). In the independent model, after fixing the entries between large and small indices, the blocks on $L$ are translates of a uniform symmetric and a uniform alternating matrix, respectively. When the reduced rows on $L$ span $\F_2^2$ affinely, \Cref{subsec:dual-count} bounds the expected count, for fixed auxiliary characters, by
$$
16^{|I|}\cdot 2^{-2|I|+1}\cdot 2^{-2|I|+3}=16.
$$
The first equation alone excludes exceptional reduced rows with high probability. This proves the two bounds by the same counting argument as above.

\subsection{Sketch of the proof of \texorpdfstring{\Cref{prop:cancellation}}{Proposition \ref{prop:cancellation}} (higher lifts)}\label{subsec:higher}
We turn the average of the Artin sign into a sum of quadratic characters. The main difficulty is that the requirement $u,v\in W_m(x)$ couples the prime where a character ramifies to the prime where we evaluate it. We use Cauchy-Schwarz twice. The first application separates the lifting conditions at one vertex of a cube. The second removes the conditions at the other vertices, leaving separate sets of ramification and evaluation primes.

\smallskip
\noindent\emph{Choosing the primes.}
For $z\in Z_m(x)$ realizing $u$, the local equation gives $z(\Frob_i)+c_i(x)z(\sigma_i)\in 2^{m-1}A_m$ for $i\in I$. Its quotient by $2^{m-1}$ is well defined in $A$. By \Cref{prop:artin},
$$
\Pi_{m,i}(z):=\frac{z(\Frob_i)+c_i(x)z(\sigma_i)}{2^{m-1}},\qquad \Art_{m,x}(u,v)=\beta\biggl(\sum_{i\in I}v_i\Pi_{m,i}(z)\biggr),
$$
where $\beta:A\to\F_2$ is the linear map of \Cref{subsec:coefficients}, with $\beta(1)=1$. By \eqref{eq:generic-rows} we can relabel $m+1$ varying coordinates as follows.
$$
\begin{array}{c|ccc}
x_i & Y_1,\ldots,Y_{m-1} & P & B\\
\hline
u_i & 0,\ldots,0 & 1 & 0\\
v_i & 0,\ldots,0 & 0 & 1
\end{array}
$$
Thus $P$ occurs in the inertia data of $u$ and has weight zero in the pairing. At $B$ the inertia value of $u$ is zero modulo two and the weight is one. This is where using two different classes matters.

\smallskip
\noindent\emph{Separating the tests.}
Fix $P,B$ and write $Y:=(Y_1,\ldots,Y_{m-1})$. A cocycle realizing $u$ at one choice of $Y$ may fail to exist at another. We prescribe generator values $t$ on a common free pro-$2$ group. This defines a cocycle $z_{x,t}$ at every point of the grid. It gives a lift precisely when it vanishes on a fixed set of test elements $\mathcal D$ (\Cref{lem:descent}). Interpolation as in Koymans-Pagano-Shusterman \cite[proof of Theorem~9.7]{KPS} allows us to fix lists of assignments while counting each successful grid point once.

The first application of Cauchy-Schwarz in \Cref{lem:first-box} gives two choices $Y_i^0,Y_i^1$ for each $Y_i$. For $\alpha\in\{0,1\}^{m-1}$ write $Y^\alpha:=(Y_i^{\alpha_i})_{i=1}^{m-1}$ and $|\alpha|:=\sum_i\alpha_i$. For each assignment and each group element $g$, \Cref{lem:difference} gives
$$
\Delta_{Y^0,Y^1}z_{P,B,t}(g):=\sum_{\alpha\in\{0,1\}^{m-1}}(-1)^{|\alpha|}z_{(Y^\alpha,P,B),t}(g)\in 2^{m-1}A_m.
$$
Each change of multiplier contributes a factor $1-(-1)^e$ with $e\in\{0,1\}$. When the generator value itself changes, one factor can be missing, but the value is then even by the zero rows above. After division by $2^{m-1}$ the multiplier reduces to $\bar\rho$, which is independent of $P,B$. The dependence on these two primes comes only from their assigned inertia values modulo two. Consequently,
$$
2^{1-m}\Delta_{Y^0,Y^1}z_{P,B,t}(g)=
\begin{cases}
\nabla^t_{Y^0,Y^1;P}(g) & t\text{ is an assignment for }u,\\
\nabla^t_{Y^0,Y^1;B}(g) & t\text{ is an assignment for }v.
\end{cases}
$$
The first expression is independent of $B$ and the second is independent of $P$.

Suppose all tests hold at every vertex except possibly $Y^1$. For $g\in\mathcal D$ only the term $(-1)^{m-1}z_{(Y^1,P,B),t}(g)$ remains in the difference. For instance, if $t$ is an assignment for $u$, the last test is equivalent to
$$
z_{(Y^1,P,B),t}(g)=0\quad\Longleftrightarrow\quad\nabla^t_{Y^0,Y^1;P}(g)=0.
$$
The right side is a condition on $P$ alone. Assignments for $v$ give conditions on $B$ alone, yielding the separation in \Cref{lem:last}. With $Y^0$ fixed, every other vertex omits at least one $Y_i^1$. A second application of Cauchy-Schwarz in $(Y^1,P,B)$ removes these other tests and introduces independent copies $(Y^2,P',B')$.

\smallskip
\noindent\emph{The quadratic character sum and the Weil bound.}
Once we have separated the two sets of primes, we can use the classical second moment argument of the large sieve, as in Koymans-Pagano-Shusterman \cite[Lemma~7.6]{KPS}. The Weil bound gives square root cancellation in each off-diagonal sum once we show that the corresponding product of characters is ramified.

Assume $Y_i^1\ne Y_i^2$ for every $i$. Put $\eta_i:=\chi_{Y_i^1}+\chi_{Y_i^2}$ and let $K$ be the fixed field of $\bigcap_i\ker\eta_i$ in $F^{\rm sep}$. Each $\eta_i$ ramifies at its own pair of primes, so $[K:F]=2^{m-1}$. Fix an assignment $t$ for $u$. For distinct $P,P'$ passing the retained tests, \Cref{lem:difference} and \Cref{lem:ramification} give the quadratic character of $G_K$ defined by
$$
\xi_{P,P'}:=(-1)^{\beta(\nabla^t_{Y^1,Y^2;P}+\nabla^t_{Y^1,Y^2;P'})}.
$$
We partition by the Frobenius values of the varying characters before the first application of Cauchy-Schwarz. The resulting equalities $\eta_i(\Frob_B)=\eta_i(\Frob_{B'})=0$ ensure complete splitting in $K$. Comparing $B$ and $B'$ cancels every part of the sign independent of the evaluation prime. Write $w_B,w_{B'}$ for the chosen primes of $K$ above $B,B'$. With $P',B'$ fixed, \Cref{lem:second-box} reduces the average to a bilinear sum of the form
$$
\frac{1}{|\mathcal P||\mathcal B|}\sum_{P\in\mathcal P_0\setminus\{P'\}}\sum_{B\in\mathcal B_0} \xi_{P,P'}(w_{B'})\,\xi_{P,P'}(w_B).
$$
Here $\mathcal P,\mathcal B$ are the two original prime sets, and the separated tests select subsets $\mathcal P_0,\mathcal B_0$ of them. The first factor depends only on $P$.

We apply Cauchy-Schwarz in $B$ and enlarge the resulting sum of squares to include all primes of $K$ of degree $\deg B$. We give each character the value zero at its ramified primes. On expanding the square, we bound the diagonal terms by the number of these primes. For distinct $P_1,P_2$ different from $P'$, the product $\xi_{P_1,P'}\xi_{P_2,P'}$ ramifies above $P_1$ by \Cref{lem:ramification}. The Weil bound in \Cref{lem:primes} and the genus estimate in \Cref{lem:ramification} then give
$$
\biggl|\sum_{\deg w=\deg B}\xi_{P_1,P'}(w)\xi_{P_2,P'}(w)\biggr|\ll_F 2^{m-1}nq^{\deg B/2}.
$$
The resulting bilinear estimate (\Cref{lem:bilinear}) is normalized by the original sizes of the two prime sets, so it applies even if few primes pass the tests. The two applications of Cauchy-Schwarz in \eqref{eq:first-box} and \eqref{eq:second-box} raise the average for each fixed list to the power $2^{m-1}2^{m+1}=4^m$. Taking roots as in \Cref{subsec:levels} gives
$$
\bigl|\E_{x\in\mathcal X}g_m(x;u,v)\bigr|\le\exp\biggl(O_F((\log n)^4)-\frac{N\log q}{9\cdot4^m}\biggr).
$$
For $m\le M$ we have $N/4^m\gg n^{1/100-(\log 4)/1000}$. Since $1/100-(\log 4)/1000>1/200$, this gives the required saving.

\subsection{Notation}
We follow the conventions of Koymans-Pagano-Shusterman \cite[Conjecture~1 and Sections~2.1 and~2.2]{KPS} for Galois groups, places and Frobenius elements. Their polynomial degree $n$ is our $d$. We reserve $n$ for the conductor degree, so $n=d+\ind_{\{d\text{ odd}\}}$ over $\F_q(T)$. We compare the indexing of the lifting spaces and the Artin pairings in \Cref{rmk:kps}. All logarithms are natural unless a base is indicated. In $O_F(\cdot)$ and $\ll_F$ the implied constant may depend on $F$. We use the uniform probability measure on finite sets unless stated otherwise. All Frobenius elements are arithmetic. For a quadratic character $\chi$ we use the usual multiplicative values $\chi(v)\in\{0,\pm1\}$ at places and additive values $\chi(g)\in\F_2$ on Galois elements. We explain the relation between the two conventions in \Cref{subsec:galois}.

\subsection{Outline of the paper}
In \Cref{sec:preliminaries} we relate the central value to point counts, Frobenius eigenvalues and isogeny factors of Jacobians. We also recall the Galois-theoretic description of quadratic characters and the local notions used to study their lifts.

In \Cref{sec:conductors} we partition the family, up to a small exceptional set, into products of prime sets. In \Cref{sec:lifting} we prove \Cref{prop:two}, which shows that a central zero gives rise to two independent classes admitting lifts modulo every power of two. We also construct the Artin pairing that detects obstructions to further lifting.

In \Cref{sec:reduction} we state the two estimates of \Cref{subsec:informal} precisely and deduce \Cref{thm:main}. For the first lift, \Cref{prop:initial} controls the number of generic pairs modulo four and the exceptional probability of a nongeneric independent pair. We prove it in \Cref{sec:unramified} for $q\equiv1\pmod4$ and in \Cref{sec:ramified} for $q\equiv3\pmod4$. For higher lifts, \Cref{prop:cancellation} gives cancellation for a fixed pair with the lifting conditions imposed. In \Cref{sec:differences} we establish the difference identities and prove the bilinear estimate of \Cref{lem:bilinear}. In \Cref{sec:cancellation} we deduce \Cref{prop:cancellation} from this estimate by two applications of repeated Cauchy-Schwarz.

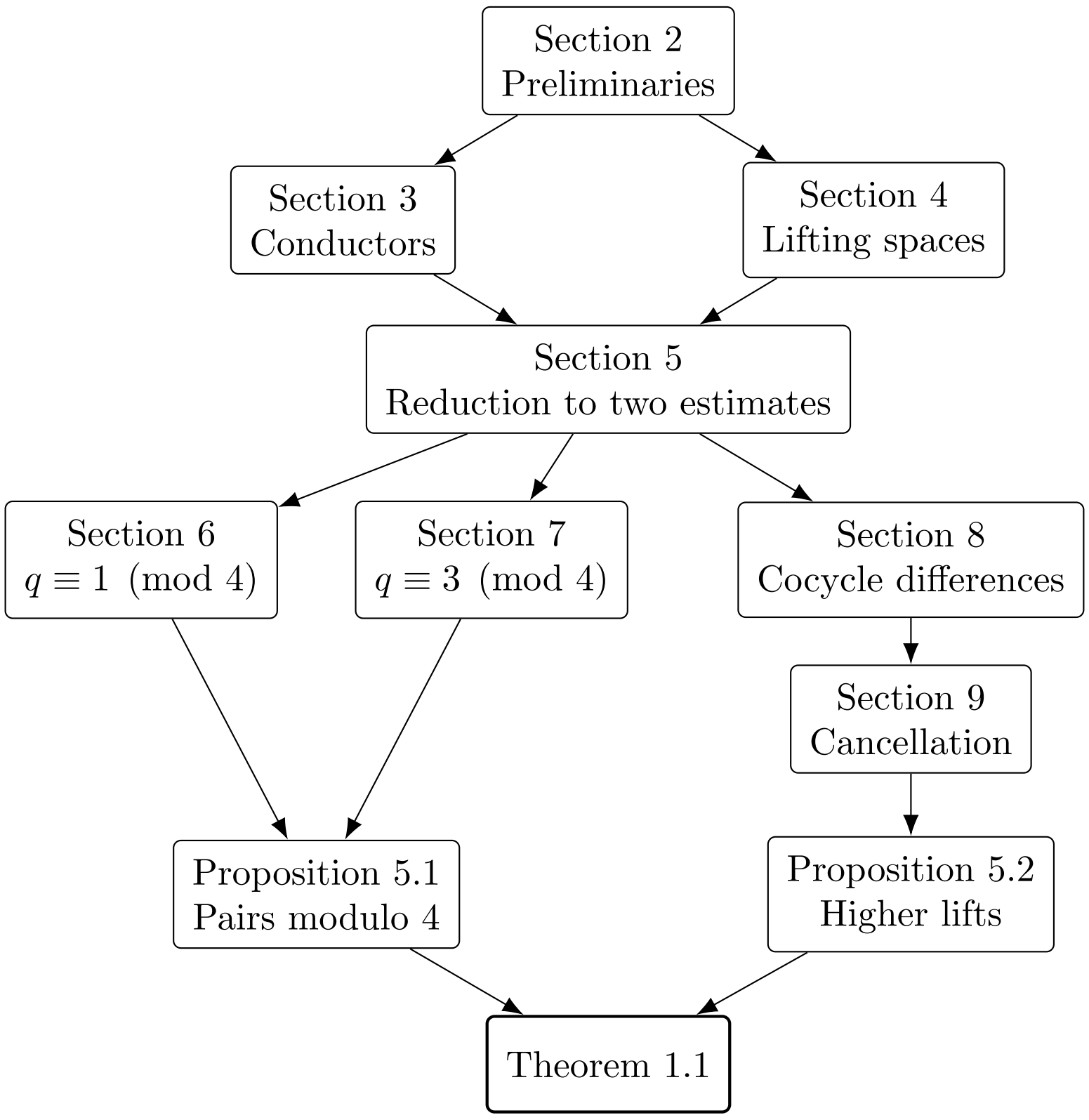
\begin{figure}[htbp]
\centering
\begin{tikzpicture}[
    every node/.style={font=\small, align=center},
    block/.style={
        draw,
        rounded corners=2pt,
        minimum height=9mm,
        inner sep=5pt
    },
    arr/.style={-{Latex[length=2mm]}}
]

\node[block] (s2) at (0,0)
    {\Cref{sec:preliminaries}\\Preliminaries};

\node[block] (s3) at (-2.5,-1.5)
    {\Cref{sec:conductors}\\Conductors};

\node[block] (s4) at (2.5,-1.5)
    {\Cref{sec:lifting}\\Lifting spaces};

\node[block] (s5) at (0,-3)
    {\Cref{sec:reduction}\\Reduction to two estimates};

\node[block] (s6) at (-4.4,-4.7)
    {\Cref{sec:unramified}\\$q\equiv1\pmod4$};

\node[block] (s7) at (-1.1,-4.7)
    {\Cref{sec:ramified}\\$q\equiv3\pmod4$};

\node[block] (s8) at (2.85,-4.7)
    {\Cref{sec:differences}\\Cocycle differences};

\node[block] (s9) at (2.85,-6.2)
    {\Cref{sec:cancellation}\\Cancellation};

\node[block] (p1) at (-2.75,-7.85)
    {\Cref{prop:initial}\\Pairs modulo $4$};

\node[block] (p2) at (2.85,-7.85)
    {\Cref{prop:cancellation}\\Higher lifts};

\node[block,thick] (main) at (0,-9.45)
    {\Cref{thm:main}};

\draw[arr] (s2) -- (s3);
\draw[arr] (s2) -- (s4);
\draw[arr] (s3) -- (s5);
\draw[arr] (s4) -- (s5);

\draw[arr] (s5) -- (s6);
\draw[arr] (s5) -- (s7);
\draw[arr] (s5) -- (s8);

\draw[arr] (s6) -- (p1);
\draw[arr] (s7) -- (p1);
\draw[arr] (s8) -- (s9);
\draw[arr] (s9) -- (p2);

\draw[arr] (p1) -- (main);
\draw[arr] (p2) -- (main);

\end{tikzpicture}
\caption{Structure of the proof of \Cref{thm:main}.}
\label{fig:outline}
\end{figure}

\Cref{fig:outline} summarizes the proof. In \Cref{sec:example} we work out a double cover of an elliptic curve for which the first projected lifting equations detect the full order of a central zero.

\subsection{AI statement}

The author directed ChatGPT to extend the method of Koymans-Pagano-Shusterman \cite{KPS}, first to the remaining congruence classes of $q$ and then to quadratic extensions of arbitrary fixed global function fields of odd characteristic. The proof of \Cref{thm:main} was developed through a series of interactions between the author and ChatGPT. ChatGPT contributed substantially to the mathematical arguments, including the use of two independent classes to test higher lifts, the analysis of the first lifting equations and the treatment of unramified characters on a general base curve.

ChatGPT was also used extensively in drafting and revising the manuscript and in preparing the example in \Cref{sec:example}. The author provided feedback on successive drafts, in particular on the comparison with earlier work, the exposition of the arithmetic background and the choice of notation. The author takes full responsibility for the content of this paper.

\Needspace{18\baselineskip}
\section{Preliminaries}\label{sec:preliminaries}

Consider first the equation $y^2=aD(T)$, where $D\in\F_q[T]$ is monic and squarefree of positive degree and $a\in\F_q^\times$. Let $\eta$ be the quadratic character of $\F_q^\times$, extended by $\eta(0)=0$. For any $t\in\F_q$ we have
$$
\#\{y\in\F_q\mid y^2=aD(t)\}=1+\eta(aD(t)).
$$
Thus a sum of quadratic characters measures the difference between two point counts. To recover the full $L$-function from such sums, we include the points above $T=\infty$ and make the same count over finite extensions of $\F_q$. We first explain what these points are and how the count extends to an arbitrary base curve $C$. We then express the differences of point counts as traces of powers of a single matrix. In \Cref{sec:lifting} we will use the fact that its $\sqrt q$-eigenspace has even dimension.

\subsection{Curves over a finite field}\label{subsec:curves}
Fix an algebraic closure $\overline{\F}_q$ of $\F_q$. We work with the \emph{smooth projective model} $C$ of $F$, unique up to $\F_q$-isomorphism. For an extension $k/\F_q$ we write $C(k)$ for the $k$-rational points of $C$. The elements of $C(\overline{\F}_q)$ are its \emph{geometric points}. Each is defined over a finite extension of $\F_q$.

Recall that $C$ is \emph{projective} if it is a closed subvariety of a projective space, \emph{smooth} if its tangent space at each geometric point has dimension one, and \emph{geometrically connected} if it remains connected over $\overline{\F}_q$. For a smooth curve the last condition means that $C_{\overline{\F}_q}$ is irreducible, since distinct irreducible components cannot meet. Equivalently, $\F_q$ is the \emph{full constant field} of $F=\F_q(C)$, meaning that every element of $F$ algebraic over $\F_q$ belongs to $\F_q$.

For example, the projective line $\P^1$ has function field $\F_q(T)$ with $T=X/Z$ in homogeneous coordinates $[X:Z]$. The complement of this affine chart consists of the rational point $\infty=[1:0]$, with local coordinate $t=Z/X=1/T$.

\subsection{Places, orders of vanishing and divisors}\label{subsec:places}
The \emph{arithmetic Frobenius} $\Frob_q$ raises coordinates to their $q$th powers. A \emph{closed point} $v$ of $C$, also called a \emph{place} or \emph{prime} of $F$, is a Frobenius orbit on $C(\overline{\F}_q)$. Its degree $\deg v:=[\kappa(v):\F_q]$ is the size of this orbit, where $\kappa(v)$ denotes its residue field. We write $q_v:=q^{\deg v}$. For $j\ge1$ the orbit of $v$ is fixed pointwise by $\Frob_q^j$ if $\deg v\mid j$ and contains no fixed point otherwise. Hence
\begin{equation}\label{eq:orbit-count}
C(\F_{q^j})=\{P\in C(\overline{\F}_q)\mid\Frob_q^jP=P\},\qquad
\#C(\F_{q^j})=\sum_{\substack{v\in\Omega_F\\ \deg v\mid j}}\deg v.
\end{equation}

The local ring at $v$ is a discrete valuation ring. A generator $\varpi_v$ of its maximal ideal is a \emph{uniformizer}. Writing $f\in F^\times$ as $\varpi_v^e b$ with $b$ a unit at $v$, we put $\ord_v(f):=e$. On $\P^1$ the finite places correspond to the monic irreducibles $P\in\F_q[T]$, with $\varpi_P:=P(T)$ and $\kappa(P)=\F_q[T]/(P)$. At $\infty$ the uniformizer $1/T$ gives $\ord_\infty(A/B)=\deg B-\deg A$ for nonzero polynomials $A,B$. This last place has degree one. A general base curve need not have a place of degree one.

A \emph{divisor} $D=\sum_v m_v v$ is a finite integral linear combination of closed points, with degree $\deg D:=\sum_v m_v\deg v$. It is \emph{effective} if all $m_v\ge0$, and \emph{reduced effective} if all $m_v\in\{0,1\}$. The \emph{principal divisor} $\operatorname{div}(f):=\sum_v\ord_v(f)v$ has degree zero. For nonconstant $f$ this follows by comparing the fibers over $0$ and $\infty$ of $f:C\to\P^1$, counted with multiplicity.

For example, the two roots of $T^2+1$ in $\overline{\F}_3$ form a single Frobenius orbit. Write $v_P$ for the place of $\F_3(T)$ associated to an irreducible $P$. Then
$$
\deg v_{T^2+1}=2,\qquad \ord_\infty(T^2+1)=-2,\qquad \operatorname{div}(T^2+1)=v_{T^2+1}-2\infty.
$$
Thus $v_{T^2+1}-\infty$ is a divisor of degree one, though it is not effective. The distinction between a divisor and a place of degree one will matter in \Cref{subsec:class}.

\subsection{Quadratic extensions and double covers}\label{subsec:covers}
Since $q$ is odd, the quadratic extensions of $F$ correspond to nontrivial square classes $f\in F^\times/F^{\times2}$. Choosing a representative, write $K:=F(y)$ with $y^2=f$. The normalization $X$ of $C$ in $K$ comes with a finite map $\pi:X\to C$ of degree two, the \emph{double cover} attached to $K/F$. Its \emph{covering involution} $\iota$ sends $y$ to $-y$. We describe the fibers on this smooth projective model, including those over the poles of $f$.

Fix a place $v$ of $F$. Write $\ord_v(f)=2m+\epsilon$, where $m\in\Z$ and $\epsilon\in\{0,1\}$. With $b$ a unit at $v$, we have
\begin{equation}\label{eq:local-cover}
f=\varpi_v^{2m+\epsilon}b,\qquad z:=y/\varpi_v^m,\qquad z^2=\varpi_v^\epsilon b.
\end{equation}
The last equation is regular at $v$ even when $m<0$. Write $\bar b\in\kappa(v)^\times$ for the residue of $b$. We distinguish two cases.
\begin{enumerate}
\item If $\epsilon=0$, the equation over the residue field is $z^2=\bar b$. It has two distinct geometric roots. Each is a smooth point of the local equation since $2z\ne0$ there, and $\varpi_v$ is still a local parameter upstairs. If $\bar b$ is a square in $\kappa(v)$, both roots are defined over $\kappa(v)$ and $v$ \emph{splits}. Otherwise they are interchanged by the $q_v$th power map and $v$ is \emph{inert}.
\item If $\epsilon=1$, the only point over each geometric point of $v$ has $z=0$. Now $z$ is a local parameter upstairs, since the equation $z^2=\varpi_v b$ has nonzero derivative in the $\varpi_v$ direction at $z=\varpi_v=0$. Thus $\varpi_v=z^2/b$ vanishes to order two upstairs. We say that $v$ \emph{ramifies} and call $v$ a \emph{branch point} on $C$.
\end{enumerate}
We write $w\mid v$ if the place $w$ of $K$ lies above $v$. The \emph{ramification index} $e(w/v):=\ord_w(\varpi_v)$ is the multiplicity with which a geometric point of $w$ occurs in its fiber. A place $v$ is \emph{unramified} if all these indices are one. This includes both the split and the inert cases.

For example, the affine equation $y^2=T^2(T+1)$ has only the point $(0,0)$ above $T=0$, and both partial derivatives vanish there. The substitution $z=y/T$ gives $z^2=T+1$. In these coordinates the cover is the map $z\mapsto T=z^2-1$, and the fiber over $0$ consists of the two points $z=1,-1$. Both map to $(0,0)$ under $(T,z)\mapsto(T,Tz)$. The smooth model separates them.

By class field theory the extension $K/F$ determines a quadratic Hecke character $\chi$. For $d=\deg v$, the table relates the closed points above $v$ to the value $\chi(v)$ in the Euler product.
$$
\begin{array}{l@{\qquad}c@{\qquad}c@{\qquad}c}
\toprule
\text{behavior of }v & \text{places above }v & e(w/v) & \chi(v)\\
\midrule
\text{split}    & \text{two of degree }d & 1 & 1\\
\text{inert}    & \text{one of degree }2d & 1 & -1\\
\text{ramified} & \text{one of degree }d & 2 & 0\\
\bottomrule
\end{array}
$$
In particular, if $\epsilon=0$ in \eqref{eq:local-cover}, the action of $\Frob_q^d$ on the two roots of $z^2=\bar b$ is given by
$$
\frac{z^{q_v}}{z}=(z^2)^{(q_v-1)/2}=\bar b^{(q_v-1)/2}=\chi(v).
$$
Thus the two roots are exchanged in the inert case and fixed in the split case. In the ramified case the fiber over a geometric point consists of one point of multiplicity two.

\subsection{The conductor and the place at infinity}\label{subsec:conductor}
Write $F_v$ for the completion of $F$ at $v$, with valuation ring $\OO_v$ and maximal ideal $\mathfrak m_v$. The local component $\chi_v:F_v^\times\to\{\pm1\}$ of $\chi$ has kernel the group of norms from $F_v[y]/(y^2-f)$ by local class field theory. Its \emph{conductor exponent} $a_v(\chi)$ is the least $j\ge0$ for which it is trivial on $U_v^{(j)}$, where $U_v^{(0)}:=\OO_v^\times$ and $U_v^{(j)}:=1+\mathfrak m_v^j$ for $j\ge1$.

Every principal unit is a square by Hensel's lemma, so $a_v(\chi)\le1$. At a split or inert place every unit is a norm. In the inert case, lift a preimage under the surjective residue field norm and correct by a principal unit. At a ramified place the two conjugates of a unit have the same residue, so a unit norm has square residue. Conversely, every unit with square residue is a square and hence a norm. Thus
$$
\ker(\chi_v)\cap\OO_v^\times=
\begin{cases}
\OO_v^\times & v\text{ unramified},\\
\{b\in\OO_v^\times\mid\bar b\in\kappa(v)^{\times2}\} & v\text{ ramified}.
\end{cases}
$$
It follows that $a_v(\chi)=1$ precisely at the ramified places. By \eqref{eq:local-cover}, the \emph{conductor} $\mathfrak f(\chi)$ and its degree are given by
\begin{equation}\label{eq:branch-conductor}
\Ram(\chi):=\{v\in\Omega_F\mid \ord_v(f)\text{ is odd}\},\qquad \mathfrak f(\chi):=\sum_v a_v(\chi)v=\sum_{v\in\Ram(\chi)}v,\qquad n:=\deg\mathfrak f(\chi).
\end{equation}
At an unramified place $\chi(v)=\chi_v(\varpi_v)$ is independent of the choice of uniformizer. Indeed, all elements are norms in the split case, while in the inert case a norm has even valuation. At a ramified place $\chi_v(\varpi_v)$ depends on this choice. We set $\chi(v):=0$ to omit the Euler factor there. The local character $\chi_v$ itself always takes values in $\{\pm1\}$.

Taking degrees in \eqref{eq:branch-conductor} gives $n=\sum_{v\in\Ram(\chi)}\deg v$. Since the principal divisor of $f$ has degree zero,
$$
\mathfrak f(\chi)\equiv\operatorname{div}(f)\pmod{2\Div(C)} \quad\Longrightarrow\quad n\equiv\sum_v\ord_v(f)\deg v=0\pmod2.
$$
Here $\Div(C)$ denotes the group of divisors on $C$ over $\F_q$. We use the full divisor congruence in \Cref{subsec:class}.

We return to $f=aD(T)$ and compute the fiber at infinity. The finite branch places are exactly the irreducible factors of $D$. Put $d:=\deg D$ and $t:=1/T$. Since $D$ is monic, $t^dD(1/t)$ is a polynomial with constant term one. The change of variables in \eqref{eq:local-cover} gives
$$
\begin{array}{c@{\qquad}l@{\qquad}l}
d=2m   & z:=t^m y    & z^2=a\,t^dD(1/t),\\
d=2m+1 & z:=t^{m+1}y & z^2=a\,t\cdot t^dD(1/t).
\end{array}
$$
For even $d$ the equation at infinity is $z^2=a$. There are two rational points above $\infty$ if $a$ is a square and a single closed point of degree two otherwise. For odd $d$ there is one ramified rational point. We recover
$$
\chi(\infty)=
\begin{cases}
a^{(q-1)/2} & d\text{ even},\\
0 & d\text{ odd},
\end{cases}
\qquad \mathfrak f(\chi)=\sum_{P\mid D}P+\ind_{\{d\text{ odd}\}}\infty,\qquad
n=d+\ind_{\{d\text{ odd}\}}.
$$
Here and below the sum over $P\mid D$ runs over the monic irreducible factors. Omitting the factor at $\infty$ from the full Euler product multiplies it by $1-\chi(\infty)q^{-s}$, as in \eqref{eq:infinity}.

For instance, over $\F_3$ the two covers $y^2=T^2+1$ and $y^2=2(T^2+1)$ both have conductor $v_{T^2+1}$ of degree two. Their fibers at infinity are split and inert, respectively. For $y^2=T(T^2+1)$ the conductor is $v_T+v_{T^2+1}+\infty$, of degree $1+2+1=4$.

Suppose now that $n>0$. The field $K$ has full constant field $\F_q$, since the only quadratic extension of $F$ with larger constant field is $F\F_{q^2}$, which is everywhere unramified. Thus $X$ is geometrically connected. Write $g_Y$ for the \emph{genus} of a smooth projective geometrically connected curve $Y$, the dimension of its space of regular differentials.

In our double cover every ramification index is prime to the characteristic. Such ramification is called \emph{tame}. Each $v\in\Ram(\chi)$ gives $\deg v$ geometric ramification points, all of index two. By \eqref{eq:branch-conductor} the Riemann-Hurwitz formula gives
\begin{equation}\label{eq:double-genus}
2g_X-2=2(2g_C-2)+\sum_{v\in\Ram(\chi)}\deg v=2(2g_C-2)+n.
\end{equation}
For the smooth projective model of $y^2=aD(T)$, the contribution at infinity gives
$$
g_X=\frac{n-2}{2}=\frac{d+\ind_{\{d\text{ odd}\}}-2}{2}=\left\lfloor\frac{d-1}{2}\right\rfloor.
$$
For the function field description of places and divisors, and for the genus formula, see Stichtenoth \cite[Chapters~1 and~3, in particular Theorem~3.4.13]{Sticht}.

\subsection{Point counts and the Euler product}\label{subsec:points}
For a smooth projective geometrically connected curve $Y$ over $\F_q$ with function field $K$, the \emph{zeta function} is
$$
Z_Y(u):=\prod_{w\in\Omega_K}(1-u^{\deg w})^{-1}.
$$
To see what it counts, expand the logarithm as a formal power series,
\begin{equation}\label{eq:zeta-log}
\log Z_Y(u)=\sum_{w\in\Omega_K}\sum_{k\ge1}\frac{u^{k\deg w}}{k}=\sum_{j\ge1}\biggl(\sum_{\deg w\mid j}\deg w\biggr)\frac{u^j}{j}=\sum_{j\ge1}\#Y(\F_{q^j})\frac{u^j}{j}.
\end{equation}
The last equality is the orbit count in \eqref{eq:orbit-count}. For example, $\#\P^1(\F_{q^j})=1+q^j$ gives $Z_{\P^1}(u)=1/((1-u)(1-qu))$.

For $\pi:X\to C$, group the factors of $Z_X$ according to the places of $C$ below them. A place $v$ of degree $d$ contributes to $Z_X(u)/Z_C(u)$ the factor
$$
\frac{1-u^d}{\prod_{w\mid v}(1-u^{\deg w})}=
\begin{cases}
(1-u^d)/(1-u^d)^2=(1-u^d)^{-1} & v\text{ split},\\
(1-u^d)/(1-u^{2d})=(1+u^d)^{-1} & v\text{ inert},\\
(1-u^d)/(1-u^d)=1 & v\text{ ramified}.
\end{cases}
$$
In each case this is $(1-\chi(v)u^d)^{-1}$. Hence
\begin{equation}\label{eq:quotient}
P_\chi(u):=\frac{Z_X(u)}{Z_C(u)}=\prod_{v\in\Omega_F}(1-\chi(v)u^{\deg v})^{-1}, \qquad L(s,\chi)=P_\chi(q^{-s}).
\end{equation}
For now the Euler product can be read as a power series at $u=0$, or as a convergent product for $|u|<q^{-1}$. We show in \Cref{prop:spectrum} that $P_\chi$ is a polynomial, which permits evaluation at $u=q^{-1/2}$ even when $Z_C$ vanishes there.

Comparing the coefficients of $u^j/j$ in the logarithm of \eqref{eq:quotient} and using \eqref{eq:zeta-log} gives
\begin{equation}\label{eq:counts}
\#X(\F_{q^j})-\#C(\F_{q^j})=\sum_{d\mid j}d\sum_{\deg v=d}\chi(v)^{j/d}.
\end{equation}
For example, the first two point counts are
\begin{align*}
\begin{split}
\#X(\F_q)-\#C(\F_q)&=\sum_{\deg v=1}\chi(v),\\
\#X(\F_{q^2})-\#C(\F_{q^2})&=\sum_{\deg v=1}\chi(v)^2+2\sum_{\deg v=2}\chi(v).
\end{split}
\end{align*}
An inert rational point contributes $-1$ to the first difference and $1$ to the second, since both points above it become rational over $\F_{q^2}$. This explains the power $j/d$ in \eqref{eq:counts}. The same local calculation proves \eqref{eq:quotient} and \eqref{eq:counts} for a geometrically connected unramified double cover, a case we also use in \Cref{sec:conductors}.

\subsection{The Jacobian and the Frobenius matrix}\label{subsec:matrix}
Let $\Pic(Y)$ be the group of divisors over $\F_q$ modulo principal divisors and $\Pic^0(Y)$ its subgroup of classes of degree zero. The \emph{Jacobian} $\Jac(Y)$ is an abelian variety of dimension $g_Y$ with
\begin{equation}\label{eq:jac-pic}
\Jac(Y)(\overline{\F}_q)=\Pic^0(Y_{\overline{\F}_q}),\qquad \Jac(Y)(\F_q)=\Pic^0(Y).
\end{equation}
The second identification uses the finiteness of the ground field. Frobenius acts by sending the class of $\sum_P m_P P$ to the class of $\sum_P m_P\Frob_q P$. For example, $\Jac(\P^1)$ is trivial, and for an elliptic curve $E$ with origin $O$ the map $P\mapsto[P-O]$ identifies $E$ with $\Jac(E)$.

Since $q$ is odd, $\Jac(Y)[2^m](\overline{\F}_q)\simeq(\Z/2^m\Z)^{2g_Y}$. Taking the inverse limit under multiplication by two gives the \emph{$2$-adic Tate module} and its associated rational vector space
$$
T_2\Jac(Y):=\varprojlim_m\Jac(Y)[2^m](\overline{\F}_q)\simeq\Z_2^{2g_Y},\qquad V_Y:=T_2\Jac(Y)\otimes_{\Z_2}\Q_2.
$$
An element of the inverse limit is a sequence $(t_m)_{m\ge1}$ with $2t_{m+1}=t_m$. Frobenius acts coordinatewise by $\Phi((t_m)_m):=(\Frob_q t_m)_m$. Projection onto the $m$th coordinate gives a Frobenius-equivariant isomorphism
$$
T_2\Jac(Y)/2^m T_2\Jac(Y)\xrightarrow{\ \sim\ }\Jac(Y)[2^m](\overline{\F}_q),\qquad (t_j)_j\bmod 2^m\longmapsto t_m.
$$
We will use the rational module to detect a central zero and the integral module to produce compatible lifts in \Cref{subsec:integral}.

The trace formula for curves and the resulting zeta function identity are
\begin{equation}\label{eq:weil}
\#Y(\F_{q^j})=1+q^j-\Tr(\Phi^j\mid V_Y),\qquad Z_Y(u)=\frac{\det(1-u\Phi\mid V_Y)}{(1-u)(1-qu)}.
\end{equation}
The first equality is the arithmetic input. To see the second, insert the first into \eqref{eq:zeta-log}. Expanding the logarithm of the determinant in terms of the eigenvalues of $\Phi$ gives
\begin{align*}
\begin{split}
\log Z_Y(u)&=-\log(1-u)-\log(1-qu)-\sum_{j\ge1}\Tr(\Phi^j\mid V_Y)\frac{u^j}{j}\\
&=-\log(1-u)-\log(1-qu)+\log\det(1-u\Phi\mid V_Y).
\end{split}
\end{align*}
The characteristic polynomial of $\Phi$ has integer coefficients, and all its complex roots have absolute value $\sqrt q$. Thus a matrix constructed from $2$-power torsion also determines the complex zeros of the zeta function. For these facts see Milne \cite[Sections~8, 12 and~19]{MilneA}, Milne \cite[Theorem~11.1]{MilneJ} and Stichtenoth \cite[Theorems~5.1.15 and~5.2.1]{Sticht}.

\subsection{The anti-invariant subspace and central zeros}\label{subsec:anti}
The covering involution $\iota$ commutes with $\Phi$ because it is defined over $\F_q$. We show that the quotient $Z_X/Z_C$ records precisely the action of $\Phi$ on the \emph{anti-invariant subspace} $V^-:=\{w\in V_X\mid\iota w=-w\}$. The decomposition below also identifies the abelian variety contributing the new zeros in \Cref{subsec:meaning}.

\begin{prop}\label[prop]{prop:spectrum}
On rational Tate modules we have
\begin{equation}\label{eq:rational-splitting}
V_X=\pi^*V_C\oplus V^-,\qquad V^-=\ker(\pi_*:V_X\to V_C),\qquad \dim V^-=2(g_X-g_C),
\end{equation}
where $\pi^*$ and $\pi_*$ are induced by pullback and pushforward of divisors. In particular,
\begin{equation}\label{eq:determinant}
P_\chi(u)=\det(1-u\Phi\mid V^-).
\end{equation}
For any embedding $\Q(\sqrt q)\hookrightarrow\overline{\Q}_2$ taking the positive square root $\sqrt q$ to $\lambda$, we have
\begin{equation}\label{eq:central-dimension}
\ord_{s=1/2}L(s,\chi)=\dim_{\overline{\Q}_2}\ker\bigl(\Phi-\lambda\mid V^-\otimes_{\Q_2}\overline{\Q}_2\bigr).
\end{equation}
This dimension is even.
\end{prop}

\begin{proof}
We first describe two maps on divisors over $\overline{\F}_q$. The \emph{pushforward} $\pi_*$ sends a point $R$ of $X$ to $\pi(R)$. The \emph{pullback} $\pi^*$ sends a point $P$ of $C$ to the sum of the points above it with their multiplicities. Thus $\pi^*P=R+\iota R$ whenever $\pi(R)=P$. This includes the ramified case, where $\iota R=R$ and $\pi^*P=2R$. For nonzero rational functions $f$ on $C$ and $h$ on $X$, the corresponding identities for principal divisors are
$$
\pi^*\operatorname{div}(f)=\operatorname{div}(f\circ\pi),\qquad \pi_*\operatorname{div}(h)=\operatorname{div}(\operatorname{Norm}_{K/F}h).
$$
By \eqref{eq:jac-pic} these maps descend to the Jacobians. The induced map $\pi_*:\Jac(X)\to\Jac(C)$ is called the \emph{norm map}.

The formulas on points give the following identities on divisor classes and hence on rational Tate modules,
\begin{equation}\label{eq:pull-push}
\pi_*\pi^*=2\,\mathrm{id}_{V_C},\qquad \pi^*\pi_*=1+\iota\quad\text{on }V_X.
\end{equation}
The first identity of \eqref{eq:pull-push} makes $\pi^*$ injective. The second gives the projections onto the two eigenspaces of $\iota$. Indeed, for $w\in V_X$,
$$
w=\frac{w+\iota w}{2}+\frac{w-\iota w}{2}=\pi^*\biggl(\frac{\pi_*w}{2}\biggr)+\frac{w-\iota w}{2}.
$$
The first summand is fixed by $\iota$ and the second belongs to $V^-$. By \eqref{eq:pull-push} and injectivity of $\pi^*$ we have $\ker\pi_*=\ker(1+\iota)=V^-$. This proves \eqref{eq:rational-splitting}. Division by two is the reason for working over $\Q_2$ here. The decomposition need not hold on the integral Tate module.

Both maps commute with Frobenius. Combining \eqref{eq:quotient}, \eqref{eq:weil} and \eqref{eq:rational-splitting} gives the cancellation in \eqref{eq:determinant},
$$
P_\chi(u)=\frac{\det(1-u\Phi\mid\pi^*V_C)\det(1-u\Phi\mid V^-)}{\det(1-u\Phi\mid V_C)}=\det(1-u\Phi\mid V^-).
$$

By \eqref{eq:quotient}, $P_\chi$ has integer coefficients. Hence we can factor the characteristic polynomial over $\C$ and compute the central order there. Each eigenvalue $\alpha$ contributes the factor $1-\alpha q^{-s}$. At $\alpha=\sqrt q$ this factor has a simple zero, since its derivative at $1/2$ is $\log q$. Thus
\begin{equation}\label{eq:zero-order}
\ord_{s=1/2}L(s,\chi)=\ord_{t=\sqrt q}\bigl(t^{2(g_X-g_C)}P_\chi(1/t)\bigr).
\end{equation}
The given embedding carries this multiplicity to the algebraic multiplicity of $\lambda$ on $V^-$.

To pass from this multiplicity to independent eigenvectors we use that $\Phi$ is \emph{semisimple}, that is, diagonalizable over $\overline{\Q}_2$. Indeed, Frobenius commutes with every endomorphism of $\Jac(X)$ defined over $\F_q$. The center of the algebra of these endomorphisms tensored with $\Q$ is a product of number fields, by Milne \cite[Sections~12 and~19]{MilneA}. An element of this product is annihilated by a squarefree polynomial over $\Q$, obtained by taking the distinct minimal polynomials of its components and multiplying them together. The same polynomial annihilates its action on $V_X$. This proves semisimplicity. Thus \eqref{eq:zero-order} gives \eqref{eq:central-dimension}.

Finally, the Weil pairing on the Jacobian gives a nondegenerate alternating form on $V_X$ with
\begin{equation}\label{eq:weil-similitude}
\langle\iota w,\iota w'\rangle=\langle w,w'\rangle,\qquad \langle\Phi w,\Phi w'\rangle=q\langle w,w'\rangle.
\end{equation}
Indeed, the pairing on $2^m$-torsion takes values in the $2^m$th roots of unity. The curve automorphism $\iota$ preserves the canonical polarization defining the pairing, and Frobenius raises roots of unity to the $q$th power. Choosing compatible primitive roots identifies the targets with $\Z/2^m\Z$ additively, so the latter action becomes multiplication by $q$. The displayed identities follow on passing to the limit and extending scalars. See Milne \cite[Section~16]{MilneA} for the pairing.

For $w\in\pi^*V_C$ and $w'\in V^-$ the first identity in \eqref{eq:weil-similitude} gives $\langle w,w'\rangle=-\langle w,w'\rangle$. Hence the summands in \eqref{eq:rational-splitting} are orthogonal, and the pairing restricts nondegenerately to $V^-$. After extending scalars, write $V^-_\alpha$ for the $\alpha$-eigenspace of $\Phi$ on $V^-$. For $w\in V^-_\alpha$ and $w'\in V^-_{\alpha'}$, the second identity in \eqref{eq:weil-similitude} gives
$$
(\alpha\alpha'-q)\langle w,w'\rangle=0,\qquad V^-_\alpha\perp V^-_{\alpha'}\quad\text{if }\alpha'\ne q/\alpha.
$$
By semisimplicity the eigenspaces span the whole space, so the pairing between $V^-_\alpha$ and $V^-_{q/\alpha}$ is perfect. In particular $V^-_\lambda$ pairs perfectly with itself since $q/\lambda=\lambda$. A nondegenerate alternating form has even dimension, as required.
\end{proof}

For the covers $y^2=a(T^2+1)$ over $\F_3$ in \Cref{subsec:conductor}, we have $g_C=g_X=0$. Thus $V^-=0$ and $P_\chi(u)=1$ for both covers. By \eqref{eq:infinity} the Dirichlet $L$-functions with the factor at infinity omitted are $1-3^{-s}$ for $a=1$ and $1+3^{-s}$ for $a=2$. The difference comes entirely from the two possible fibers above infinity.

By \eqref{eq:central-dimension} a central zero supplies at least two independent eigenvectors over $\Q_2(\lambda)$, since the rank of $\Phi-\lambda$ is unchanged by further extension of scalars. The transpose has the same rank, so the space of eigenfunctionals also has dimension at least two. Extend each such functional $\ell$ by zero on $\pi^*V_C$ in \eqref{eq:rational-splitting}. The two conditions we use in \Cref{sec:lifting} become
$$
\ell(\Phi w)=\lambda\ell(w),\qquad \ell(\iota w)=-\ell(w)\qquad (w\in V_X).
$$

\subsection{The arithmetic meaning of the central value}\label{subsec:meaning}
Combining \eqref{eq:counts} with the difference of the two trace formulas in \eqref{eq:weil} and using \eqref{eq:rational-splitting}, we obtain
$$
\sum_{d\mid j}d\sum_{\deg v=d}\chi(v)^{j/d}=\#X(\F_{q^j})-\#C(\F_{q^j})=-\Tr(\Phi^j\mid V^-).
$$
By the Weil pairing on the anti-invariant summand of \Cref{prop:spectrum}, the eigenspaces for $\alpha$ and $q/\alpha$ have equal dimension, and the eigenspaces for $\pm\sqrt q$ have even dimension. The complex roots of the characteristic polynomial therefore occur in $g_X-g_C$ pairs $\alpha,q/\alpha$. For each pair we have
$$
(1-\alpha u)(1-qu/\alpha)=1-(\alpha+q/\alpha)u+qu^2=qu^2\biggl(1-\frac{\alpha}{qu}\biggr)\biggl(1-\frac{1}{\alpha u}\biggr).
$$
Multiplying over the pairs in \eqref{eq:determinant} gives the functional equation
\begin{equation}\label{eq:functional-equation}
P_\chi(u)=(qu^2)^{g_X-g_C}P_\chi(1/(qu)),\qquad L(s,\chi)=q^{(g_X-g_C)(1-2s)}L(1-s,\chi).
\end{equation}
At the center $s=1/2$, the two arguments in \eqref{eq:functional-equation} coincide. Since $|\alpha|=\sqrt q$, we can write the pairs as $\sqrt q\,e^{\pm i\theta_j}$ with $0\le\theta_j\le\pi$. Then
\begin{equation}\label{eq:angles}
L(1/2,\chi)=\prod_{j=1}^{g_X-g_C}(1-e^{i\theta_j})(1-e^{-i\theta_j})=\prod_{j=1}^{g_X-g_C}(2-2\cos\theta_j).
\end{equation}
For a unitary symplectic matrix $U$ with eigenvalues $e^{\pm i\theta_j}$, \eqref{eq:angles} reads $L(1/2,\chi)=\det(1-U)$. Vanishing requires some $\theta_j$ to equal zero exactly. A bound on the number of angles in a small interval about zero can leave this event undetermined.

At $s=0$ we have $u=1$. The identity $\det(1-\Phi\mid V_Y)=\#\Jac(Y)(\F_q)$ from Milne \cite[Theorem~19.1]{MilneA} gives
$$
L(0,\chi)=\frac{\#\Jac(X)(\F_q)}{\#\Jac(C)(\F_q)}.
$$
At $s=1/2$ the analogous determinant is $\det(1-q^{-1/2}\Phi\mid V^-)$, and its vanishing has an interpretation in terms of the factors of $\Jac(X)$. We give this interpretation for context and for the example in \Cref{sec:example}. For the lifting argument, the eigenspace description in \Cref{prop:spectrum} suffices.

An \emph{isogeny} is a surjective homomorphism of abelian varieties with finite kernel. It induces an isomorphism on rational Tate modules, so abelian varieties isogenous over $\F_q$ have the same Frobenius characteristic polynomial. The \emph{Prym variety} $\operatorname{Prym}(X/C)$ is the connected component containing zero in the kernel of $\pi_*:\Jac(X)\to\Jac(C)$. Its rational Tate module is $\ker(\pi_*:V_X\to V_C)=V^-$, by \Cref{prop:spectrum}. Addition of the pullback from $\Jac(C)$ and the inclusion of the Prym variety gives an isogeny over $\F_q$,
$$
\Jac(C)\times\operatorname{Prym}(X/C)\longrightarrow\Jac(X), \qquad (x,y)\longmapsto\pi^*x+y.
$$
Indeed, by \eqref{eq:rational-splitting} the induced map on rational Tate modules has inverse $w\mapsto(\pi_*w/2,(w-\iota w)/2)$.

Up to isogeny over $\F_q$, every abelian variety is a product of \emph{simple} ones, meaning those with no nonzero proper abelian subvariety over $\F_q$. The Honda-Tate classification gives a unique simple isogeny class with Frobenius eigenvalue $\sqrt q$. Write $A_q$ for a representative. The two possibilities for its Frobenius characteristic polynomial are given by Waterhouse \cite[pp.~527--528]{Waterhouse},
$$
\det(t-\Phi\mid T_2A_q\otimes_{\Z_2}\Q_2)=
\begin{cases}
(t-\sqrt q)^2 & q\text{ a square},\\
(t^2-q)^2 & q\text{ a nonsquare}.
\end{cases}
$$
Thus $A_q$ is a supersingular elliptic curve in the first case and a simple abelian surface in the second. In the second case the conjugate $-\sqrt q$ must also occur, since the characteristic polynomial has integer coefficients. In either case each copy of $A_q$ contributes exactly two eigenvalues equal to $\sqrt q$, counted with multiplicity. We obtain
\begin{equation}\label{eq:multiplicity}
\ord_{s=1/2} L(s,\chi)=2\cdot\bigl(\text{multiplicity of }A_q\text{ in }\operatorname{Prym}(X/C)\text{ up to }\F_q\text{-isogeny}\bigr).
\end{equation}
For $C=\P^1$ the Prym variety is the whole Jacobian of $X$, recovering the criterion of Li \cite[Theorem~2.2 and Propositions~2.4 and~2.5]{Li}. For general $C$, any copies of $A_q$ already present in $\Jac(C)$ cancel in \eqref{eq:quotient}. Thus \Cref{thm:main} bounds the probability that the multiplicity of $A_q$ increases when we pass to the double cover.

\begin{example}\label[example]{ex:twist}
Consider $E:y^2=T^3-T$ over $\F_3$, viewed as a double cover of $\P^1$. Its three finite branch points are $0,1,-1$, and the fourth is $\infty$. Thus $g_E=1$ by \eqref{eq:double-genus}. Each rational point of $\P^1$ has one rational point above it, so $\#E(\F_3)=4$. Writing $\Phi_3$ for Frobenius over $\F_3$, \eqref{eq:weil} gives
$$
\Tr(\Phi_3\mid V_E)=1+3-4=0,\qquad \det(t-\Phi_3\mid V_E)=t^2+3.
$$

Over $\F_9$ both eigenvalues of $\Phi_3^2$ are $-3$. Choose a nonsquare $a\in\F_9^\times$ and form the \emph{quadratic twist} $E_a:y^2=a(T^3-T)$. The two curves become isomorphic after adjoining $\sqrt a$. For each $T\in\F_9$, the numbers of solutions of their two equations add up to two, since multiplication by $a$ exchanges nonzero squares and nonsquares. Each curve also has one rational point above infinity. Hence
$$
\#E(\F_9)=1+9-2(-3)=16,\qquad \#E_a(\F_9)=2(9+1)-\#E(\F_9)=4.
$$
The trace for $E_a$ is $6$, so its two eigenvalues are $3,3$. Write $\chi,\chi_a$ for the two characters over $\F_9(T)$. Since $\Jac(\P^1)$ is trivial, \eqref{eq:determinant} gives
$$
\begin{array}{lll}
P_\chi(u)=(1+3u)^2, &\qquad& L(1/2,\chi)=4,\\
P_{\chi_a}(u)=(1-3u)^2, && L(1/2,\chi_a)=0.
\end{array}
$$
The covers have the same branch divisor, yet only the twist is isogenous to $A_9$ over $\F_9$.
\end{example}

\subsection{Galois characters and local conditions}\label{subsec:galois}
\Cref{ex:twist} shows why we need to record more than the set of ramified places. We now describe the two pieces of local information used in the lifting argument, following Koymans-Pagano-Shusterman \cite[Sections~2.1 and~2.2]{KPS}. Inertia detects ramification. At an unramified place, Frobenius tells us whether the place splits or is inert.

Fix a separable closure $F^{\mathrm{sep}}$ of $F$ and write $G_F:=\Gal(F^{\mathrm{sep}}/F)$ for the \emph{absolute Galois group}. For $f\in F^\times$, an element $g\in G_F$ must send $\sqrt f$ to one of the two roots of $x^2-f$. We record its choice by the \emph{Kummer character} $\chi_f:G_F\to\F_2$ defined by
\begin{equation}\label{eq:kummer-sign}
g(\sqrt f)=(-1)^{\chi_f(g)}\sqrt f.
\end{equation}
Composing two automorphisms multiplies their signs, so $\chi_f$ is an additive character. Write $F(\chi_f):=(F^{\rm sep})^{\ker\chi_f}=F(\sqrt f)$ for the fixed field of its kernel. The character $\chi_f$ is zero exactly when $f$ is a square. Since $\chi_{fh}=\chi_f+\chi_h$ and every index-two open subgroup fixes a quadratic extension, we obtain
\begin{equation}\label{eq:square-characters}
F^\times/F^{\times2}\simeq H^1(F,\F_2)=\Hom_{\mathrm{cont}}(G_F,\F_2).
\end{equation}
Here $H^1(F,\F_2)$ denotes continuous Galois cohomology with the trivial action on $\F_2$. This character group is $\Gamma_{\F_2}(F)$ in Koymans-Pagano-Shusterman \cite[Section~2.1]{KPS}. For this action the cocycle rule is additivity and every coboundary is zero. Continuity means that the character factors through the Galois group of a finite Galois extension. We identify quadratic Hecke characters with their Galois characters by class field theory.

To discuss a particular place $v$, choose a place of $F^{\mathrm{sep}}$ above it. The subgroup of $G_F$ preserving this choice is the \emph{decomposition group} $D_v$. Its elements act on the residue field, and those acting trivially form the \emph{inertia group} $I_v$. We have an exact sequence
$$
1\longrightarrow I_v\longrightarrow D_v\longrightarrow \Gal(\overline{\kappa(v)}/\kappa(v))\longrightarrow1.
$$
The last group is topologically generated by $x\mapsto x^{q_v}$, meaning that this map generates the Galois group on each finite extension of $\kappa(v)$. Choose a lift $\Frob_v\in D_v$ of this generator. Since $q_v=q^{\deg v}$, its restriction to $\overline{\F}_q$ is $\Frob_q^{\deg v}$.

For a quadratic extension the image of $D_v$ consists of the automorphisms preserving a chosen place above $v$. In the split case the involution exchanges the two places. In the inert and ramified cases it preserves the unique place and acts trivially on its residue field only in the ramified case. In additive notation,
$$
\bigl(\chi(D_v),\chi(I_v)\bigr)=
\begin{cases}
(\{0\},\{0\}) & v\text{ split},\\
(\F_2,\{0\}) & v\text{ inert},\\
(\F_2,\F_2) & v\text{ ramified}.
\end{cases}
$$
Thus the additive Galois character determines the local Euler factors by
$$
\Ram(\chi)=\{v\mid\chi|_{I_v}\ne0\},\qquad
\chi(v)=
\begin{cases}
(-1)^{\chi(\Frob_v)} & v\notin\Ram(\chi),\\
0 & v\in\Ram(\chi).
\end{cases}
$$
Two lifts of Frobenius differ by an element of $I_v$. This explains why the sign is well defined at an unramified place and why we keep the lift fixed when evaluating different characters at a ramified place.

For instance, let $P$ be a finite place of $\F_q(T)$ with $P\nmid D$. Reducing \eqref{eq:kummer-sign} for $g=\Frob_P$ and $f=D$ at the chosen place and dividing by the nonzero residue of $\sqrt D$ gives
$$
\chi_D(P)=(-1)^{\chi_D(\Frob_P)}=(D\bmod P)^{(q^{\deg P}-1)/2}=\left(\frac{D}{P}\right).
$$
Following Koymans-Pagano-Shusterman \cite[Section~2.1]{KPS}, fix a nonsquare $\varepsilon_{\F_q}\in\F_q^\times$. Since $\Frob_q$ sends $\sqrt{\varepsilon_{\F_q}}$ to $-\sqrt{\varepsilon_{\F_q}}$, the corresponding everywhere unramified character satisfies
\begin{equation}\label{eq:constant-twist}
\chi_{\varepsilon_{\F_q}}(\Frob_v)=\deg v\bmod 2,\qquad \chi_{\varepsilon_{\F_q}f}(v)=(-1)^{\deg v}\chi_f(v).
\end{equation}
Thus the constant twist preserves the branch divisor and reverses the signs at precisely the unramified places of odd degree.

A \emph{pro-$2$ group} is an inverse limit of finite groups of order a power of two. Let $p$ be the characteristic of $\F_q$. The inertia group $I_v$ has a normal pro-$p$ subgroup called \emph{wild inertia}, and the quotient is called \emph{tame inertia}. Since $F_v\simeq\kappa(v)((t))$, the local description of Koymans-Pagano-Shusterman \cite[Proposition~2.1]{KPS} applies. In the maximal pro-$2$ quotient of $D_v$, the image of $I_v$ is isomorphic to $\Z_2$. Choose $\sigma_v\in I_v$ mapping to a topological generator of this image. In every pro-$2$ quotient we have the \emph{tame relation}
$$
\Frob_v\sigma_v\Frob_v^{-1}=\sigma_v^{q_v}.
$$
In particular $\sigma_v$ changes the sign of $\sqrt{\varpi_v}$ and fixes the square root of every unit, since adjoining such a square root is unramified or trivial. For $f=\varpi_v^e b$ with $b$ a unit, \eqref{eq:kummer-sign} gives
\begin{equation}\label{eq:inertia-parity}
(-1)^{\chi_f(\sigma_v)}=\frac{\sigma_v(\sqrt f)}{\sqrt f}=\biggl(\frac{\sigma_v(\sqrt{\varpi_v})}{\sqrt{\varpi_v}}\biggr)^e=(-1)^{\ord_v(f)}.
\end{equation}

Finally let $\rho:G_F\to R^\times$ be a continuous character with values in the units of a commutative topological ring $R$. A continuous map $z:G_F\to R$ is a \emph{$1$-cocycle} for this action if
\begin{equation}\label{eq:cocycle}
z(gh)=z(g)+\rho(g)z(h)\qquad(g,h\in G_F).
\end{equation}
For $\rho=1$ this is the additive character identity.

\begin{rmk}[Cocycles as two-dimensional Galois representations]\label[rmk]{rmk:matrices}
For each $g\in G_F$ form the upper triangular matrix $M_g:=\left(\begin{smallmatrix}\rho(g)&z(g)\\0&1\end{smallmatrix}\right)$. Multiplication gives
$$
M_gM_h=\begin{pmatrix}\rho(g)\rho(h)&z(g)+\rho(g)z(h)\\0&1\end{pmatrix}.
$$
Thus $g\mapsto M_g$ is a continuous representation $G_F\to\mathrm{GL}_2(R)$ exactly when \eqref{eq:cocycle} holds. The matrices preserve the line of vectors with second coordinate one, on which
$$
M_g\binom{t}{1}=\binom{\rho(g)t+z(g)}{1}.
$$
This is the \emph{affine action} associated to $z$. On $\ker\rho$ the matrices act by translations. If $\rho(\sigma_v)=-1$, the matrix of inertia is $\left(\begin{smallmatrix}-1&z(\sigma_v)\\0&1\end{smallmatrix}\right)$ and acts by $t\mapsto-t+z(\sigma_v)$. Its square is the identity.

Changing the origin to $b\in R$ amounts to writing $t=b+t'$ in the old coordinate. In the new coordinate the matrices are
$$
\begin{pmatrix}1&-b\\0&1\end{pmatrix}M_g\begin{pmatrix}1&b\\0&1\end{pmatrix}
=\begin{pmatrix}\rho(g)&z(g)+(\rho(g)-1)b\\0&1\end{pmatrix}.
$$
The change in the upper right entry is the \emph{coboundary} $g\mapsto(\rho(g)-1)b$. In particular, at a ramified prime where $\rho(\sigma_v)=-1$ the entry changes by $-2b$. This explains both the normalization at $Q$ in \Cref{subsec:integral} and the use of inertia values modulo two in \eqref{eq:W}.
\end{rmk}

\section{Conductors and products of prime sets}\label{sec:conductors}

The conductor of a ramified quadratic character is a reduced effective divisor. Our aim is to vary its prime factors independently. The only global restriction on the divisor is a relation among their classes modulo $2$. We will impose this relation by fixing the class of each factor. We choose a square class for each prime so that the quotient of two characters differing in one prime factor ramifies at exactly two places.

\subsection{Prime counts}\label{subsec:primes}
An extension of function fields is called \emph{geometric} if the full constant field is unchanged. We keep track of the genus in the following estimates since the curves used in \Cref{sec:differences} will depend on the conductor. We use the zeta function and the genus formula as in Stichtenoth \cite[Theorems~3.4.13, 5.1.15 and~5.2.1]{Sticht}.

\begin{lemma}\label[lemma]{lem:primes}
Let $K$ have full constant field $\F_b$ and genus $g$. Write $\pi_d(K)$ for the number of primes of degree $d$. If $\xi$ is the quadratic character of an extension with the same constant field and genus $g'$, extend $\xi$ by zero at its ramified places. For $d\ge1$ we have, with absolute constants,
\begin{equation}\label{eq:primebounds}
\pi_d(K)=\frac{b^d}{d}+O\bigl((1+g)b^{d/2}\bigr),\qquad \biggl|\sum_{\deg v=d}\xi(v)\biggr|\ll (1+g+g')b^{d/2}.
\end{equation}
\end{lemma}

\begin{proof}
Let $Y$ be the curve of $K$ and $Y'$ the curve of the quadratic extension. By \eqref{eq:orbit-count} and \eqref{eq:weil}, with $b$ in place of $q$,
\begin{equation}\label{eq:prime-orbits}
\sum_{e\mid d}e\pi_e(K)=\#Y(\F_{b^d})=b^d+1+O(gb^{d/2}).
\end{equation}
In particular, $e\pi_e(K)\le b^e+1+2gb^{e/2}$. Every proper divisor of $d$ is at most $d/2$, so
\begin{equation}\label{eq:prime-proper}
\sum_{\substack{e\mid d\\e<d}}e\pi_e(K)\le\sum_{1\le e\le d/2}(b^e+1+2gb^{e/2})\ll(1+g)b^{d/2}.
\end{equation}
Combining \eqref{eq:prime-orbits} and \eqref{eq:prime-proper} gives the first estimate in \eqref{eq:primebounds}. For the second, isolate the term $e=d$ in \eqref{eq:counts} to obtain
$$
d\sum_{\deg v=d}\xi(v)=\#Y'(\F_{b^d})-\#Y(\F_{b^d})-\sum_{\substack{e\mid d\\e<d}}e\sum_{\deg v=e}\xi(v)^{d/e}.
$$
The difference of the two point counts is bounded by $2(g+g')b^{d/2}$ by \eqref{eq:weil}. The last sum is bounded in absolute value by \eqref{eq:prime-proper}.
\end{proof}

\subsection{The class of a conductor}\label{subsec:class}
We now determine which sets of places can occur as $\Ram(\chi)$ for $\chi\in H^1(F,\F_2)$. As in \Cref{subsec:matrix}, $\Pic(C)$ is the quotient of $\Div(C)$ by principal divisors. We put
$$
H:=\Pic(C)/2\Pic(C),\qquad H^0:=\ker(\deg:H\longrightarrow\F_2),
$$
where the degree is reduced modulo two. For a divisor $D$ we denote its image in $H$ by $[D]$. By \Cref{lem:primes} there are primes of each sufficiently large degree. Subtracting primes of two consecutive degrees gives a divisor of degree one, even when $C(\F_q)$ is empty. Its class splits the degree map, giving
\begin{equation}\label{eq:degree-splitting}
\Pic(C)\simeq\Pic^0(C)\oplus\Z,\qquad H\simeq H^0\oplus\F_2,\qquad H^0\simeq\Pic^0(C)/2\Pic^0(C).
\end{equation}

Write $\mathcal U:=H^1_{\mathrm{ur}}(F,\F_2)$ for the $\F_2$-space of everywhere unramified quadratic characters, including the zero character. The constant character $\chi_{\varepsilon_{\F_q}}$ belongs to $\mathcal U$ by \eqref{eq:constant-twist}. To see how the other elements arise, suppose $\chi_f$ and $\chi_g$ have the same inertia values. By \eqref{eq:inertia-parity},
$$
\chi_f(\sigma_v)=\chi_g(\sigma_v)\ \text{for all }v \quad\Longleftrightarrow\quad \operatorname{div}(f/g)=2D\ \text{for some }D\in\Div(C).
$$
Then $\deg D=0$ and the class of $D$ in $\Pic^0(C)$ is killed by two. If $D=\operatorname{div}(h)$, then $f/g=ah^2$ for some $a\in\F_q^\times$, so the two characters differ at most by a constant twist. This always happens on $\P^1$, where $\Pic^0(\P^1)=0$.

On the elliptic curve $E:y^2=T^3-T$ of \Cref{ex:twist}, let $P=(0,0)$ and let $O$ be the point at infinity. The map $T:E\to\P^1$ ramifies over $0$ and $\infty$, so
$$
\operatorname{div}(T)=2P-2O,\qquad P-O\ \text{represents the nonzero point }P\in E(\F_3)[2].
$$
Thus $\chi_T$ on $\F_3(E)$ is everywhere unramified and does not come from a constant twist. In general, the extra twists and the extra restrictions on the conductor are related by the following lemma.

\begin{lemma}\label[lemma]{lem:classes}
There is an exact sequence
\begin{equation}\label{eq:kummer}
0\longrightarrow\mathcal U\longrightarrow F^\times/F^{\times2} \xrightarrow{\ \operatorname{div}\ }\Div(C)/2\Div(C)\longrightarrow H\longrightarrow0.
\end{equation}
The ambiguity after allowing for constant twists is given by
\begin{equation}\label{eq:unramified-torsion}
\mathcal U/\langle\chi_{\varepsilon_{\F_q}}\rangle\xrightarrow{\ \sim\ }\Pic^0(C)[2],\qquad \chi_f\bmod\langle\chi_{\varepsilon_{\F_q}}\rangle\longmapsto\text{the class of }\tfrac12\operatorname{div}(f).
\end{equation}
Evaluation $(h,[v])\mapsto h(\Frob_v)$ induces a perfect pairing $\mathcal U\times H\to\F_2$. For $c\in H$ of degree $d\bmod 2$ we have
\begin{equation}\label{eq:classcount}
\#\{v\mid \deg v=d,\ [v]=c\}=\frac{2q^d}{|H|d}+O_F(q^{d/2}).
\end{equation}
\end{lemma}

\begin{proof}
By \eqref{eq:square-characters} and \eqref{eq:inertia-parity}, the kernel of the divisor map modulo two is $\mathcal U$. Exactness at the next term in \eqref{eq:kummer} follows from
$$
[D]=0\text{ in }H\quad\Longleftrightarrow\quad D=\operatorname{div}(f)+2D'\quad\text{for some }f\in F^\times,\ D'\in\Div(C).
$$
For $\chi_f\in\mathcal U$, changing $f$ to $fh^2$ changes $\tfrac12\operatorname{div}(f)$ by the principal divisor of $h$. Every class in $\Pic^0(C)[2]$ has a representative $D$ with $2D=\operatorname{div}(f)$, and $D$ is principal precisely when $f\in\F_q^\times F^{\times2}$. This proves \eqref{eq:unramified-torsion}. The kernel and cokernel of multiplication by two on the finite group $\Pic^0(C)$ have the same order. Hence \eqref{eq:unramified-torsion} and \eqref{eq:degree-splitting} give
\begin{equation}\label{eq:class-dual-order}
|\mathcal U|=2|\Pic^0(C)[2]|=2|\Pic^0(C)/2\Pic^0(C)|=|H|.
\end{equation}

Write $(f,g)_v\in\F_2$ for the additive quadratic Hilbert symbol, which is zero precisely when $g$ is a norm from $F_v(\sqrt f)$. For an unramified quadratic field extension the norms are exactly the elements of even valuation. Thus if $f$ represents $h\in\mathcal U$, Hilbert reciprocity gives
$$
\sum_v\ord_v(g)h(\Frob_v)=\sum_v(f,g)_v=0\qquad(g\in F^\times).
$$
It follows that evaluation descends to $H$. Every nonzero $h$ is detected by some prime. For $\chi_{\varepsilon_{\F_q}}$ one uses a prime of odd degree. For any other nonzero $h$, the double cover is geometrically connected, so \Cref{lem:primes} gives
$$
\#\{v\mid\deg v=d,\ h(\Frob_v)=1\}=\frac12\biggl(\pi_d(F)-\sum_{\deg v=d}(-1)^{h(\Frob_v)}\biggr)=\frac{q^d}{2d}+O_F(q^{d/2}).
$$
This is positive for large $d$. Together with \eqref{eq:class-dual-order} this proves perfection.

Writing $h(c)$ for the resulting evaluation on $c\in H$, Fourier inversion gives
$$
\#\{v\mid\deg v=d,\ [v]=c\}=\frac{1}{|H|}\sum_{h\in\mathcal U}(-1)^{h(c)}\sum_{\deg v=d}(-1)^{h(\Frob_v)}.
$$
By \eqref{eq:constant-twist} and the prescribed parity, the terms for $0$ and $\chi_{\varepsilon_{\F_q}}$ both contribute $\pi_d(F)/|H|$. Applying \eqref{eq:primebounds} to these counts and the remaining character sums proves \eqref{eq:classcount}.
\end{proof}

\begin{prop}\label[prop]{prop:family}
A nonzero reduced effective divisor $D$ is a quadratic conductor precisely when $[D]=0$. In this case it is the conductor of $|\mathcal U|$ characters. In particular $\mathcal X_F(n)$ is empty for odd $n$, and for positive even $n$ we have
\begin{equation}\label{eq:family}
|\mathcal X_F(n)|=2c_Cq^n+O_F(q^{3n/4}),\qquad c_C:=\frac{\lim_{z\to q^{-1}}(1-qz)Z_C(z)}{Z_C(q^{-2})}>0.
\end{equation}
\end{prop}

\begin{proof}
By \eqref{eq:branch-conductor} the conductor records the valuations of the defining square class modulo two. By \eqref{eq:kummer} the fiber over $D$ is empty if $[D]\ne0$ and is a coset of $\mathcal U$ otherwise. In particular $[D]=0$ forces $\deg D$ to be even. For a reduced effective divisor $D$ of positive degree, the perfect pairing of \Cref{lem:classes} gives
$$
\#\{\chi\mid\mathfrak f(\chi)=D\}=|\mathcal U|\ind_{\{[D]=0\}}=\sum_{h\in\mathcal U}\prod_{v\mid D}(-1)^{h(\Frob_v)}.
$$
Summing over such $D$ of degree $n$, and using $1+t=(1-t^2)/(1-t)$ for each local factor, gives
\begin{align}\label{eq:family-series}
\begin{split}
|\mathcal X_F(n)|&=[z^n]\sum_{h\in\mathcal U}\prod_v\bigl(1+(-1)^{h(\Frob_v)}z^{\deg v}\bigr)\\
&=[z^n]\frac{1}{Z_C(z^2)}\sum_{h\in\mathcal U}\prod_v(1-(-1)^{h(\Frob_v)}z^{\deg v})^{-1}.
\end{split}
\end{align}
By \eqref{eq:constant-twist}, the products in the second line for $0$ and $\chi_{\varepsilon_{\F_q}}$ are $Z_C(z)$ and $Z_C(-z)$. For every other $h$, the corresponding cover is geometrically connected, so its product is the zeta quotient in \eqref{eq:quotient}, holomorphic for $|z|<q^{-1/2}$ by \eqref{eq:weil}. The factor $1/Z_C(z^2)$ is holomorphic on the same disk. In this disk, the two possible poles are accounted for by
$$
\frac{Z_C(z)+Z_C(-z)}{Z_C(z^2)}=\frac{c_C}{1-qz}+\frac{c_C}{1+qz}+\text{a holomorphic function}.
$$
Applying Cauchy's coefficient estimate on $|z|=q^{-3/4}$ to the holomorphic terms in \eqref{eq:family-series} yields
$$
|\mathcal X_F(n)|=c_C\bigl(q^n+(-q)^n\bigr)+O_F(q^{3n/4}).
$$
For even $n$ this is \eqref{eq:family}.
\end{proof}

\subsection{Choosing representatives prime by prime}\label{subsec:aux}
In the rest of the proof $n$ is sufficiently large and even. We want a choice of defining square class for each admissible conductor that is compatible with replacing one prime at a time. For $C=\P^1$ we can multiply monic irreducible polynomials, allowing a pole at infinity. On $C$ a single auxiliary place may fail to account for all classes in $H$. We therefore allow a set $S$ of auxiliary places whose classes form a basis of $H$. We let their degrees grow slowly with $n$, so that we can discard conductors meeting $S$ at a negligible cost.

Choose an odd integer $d_0$ in $[5\log_q n,5\log_q n+2]$. The odd coset of $H^0$ spans $H$, since every even class is the sum of two odd ones. For each odd class $c$, \eqref{eq:classcount} gives
$$
\#\{s\mid\deg s=d_0,\ [s]=c\}=\frac{2q^{d_0}}{|H|d_0}+O_F(q^{d_0/2})>0
$$
for $n$ sufficiently large. We can thus choose a set $S$ of primes of degree $d_0$ whose classes form a basis of $H$.

We will also use $F':=F\F_{q^2}$ with curve $C':=C_{\F_{q^2}}$. Denote the nontrivial constant automorphism by $*$. Take a $*$-stable set $S'$ of primes of $F'$ containing all the primes above $S$ and spanning $\Pic(C')/2\Pic(C')$. To do so, add a basis of primes of degree $d_0$ over $\F_{q^2}$ and their conjugates. Both sets have size $O_F(1)$. The primes of $F$ below $S'$ have degrees between $d_0$ and $2d_0$.

Fix a uniformizer $\varpi_s$ at each $s\in S$. For every prime $P\notin S$ write $[P]=\sum_{s\in S}m_s(P)[s]$ in $H$, with $m_s(P)\in\{0,1\}$. We choose $f_P\in F^\times/F^{\times2}$ by the requirements
\begin{equation}\label{eq:rep}
\operatorname{div}(f_P)\equiv P+\sum_{s\in S}m_s(P)s\pmod{2\Div(C)},\qquad f_P\equiv\varpi_s^{m_s(P)}\pmod{F_s^{\times2}}\quad(s\in S),
\end{equation}
where $F_s$ is the completion at $s$. The divisor on the right has class zero in $H$, so \eqref{eq:kummer} gives the first condition. Since the $[s]$ form a basis, the perfect pairing of \Cref{lem:classes} gives an isomorphism
\begin{equation}\label{eq:aux-evaluation}
\mathcal U\xrightarrow{\ \sim\ }\F_2^S,\qquad h\longmapsto (h(\Frob_s))_{s\in S}.
\end{equation}
At $s$ a twist with $h(\Frob_s)=1$ multiplies the local square class by a nonsquare unit, while one with $h(\Frob_s)=0$ leaves it unchanged. Thus \eqref{eq:aux-evaluation} gives exactly one twist satisfying the second requirement in \eqref{eq:rep}.

The two conditions have different roles. The first allows a single prime to be used even if $[P]\ne0$. The second chooses the unramified twist once and for all. For instance, when $[P]=[R]$, evenness of the valuations of $f_Pf_R$ at $S$ would by itself permit nonsquare units there. The second condition forces $f_Pf_R$ to be a square in every $F_s$.

For a prime $P\notin S$ we abbreviate $\chi_{f_P}$ to $\chi_P$. On the rational curve, taking $S=\{\infty\}$ and $\varpi_\infty=1/T$ in \eqref{eq:rep} would give the monic irreducible polynomial $\pi_P$ corresponding to $P$. Thus $\chi_P$ extends the notation of Koymans-Pagano-Shusterman \cite[Section~2.1]{KPS} for a finite prime. Their $\chi_\infty$ is the constant character $\chi_{\varepsilon_{\F_q}}$. For each $s\in S$ we choose $\Frob_s$ to fix $\sqrt{\varpi_s}$, so that $\chi_P(\Frob_s)=0$. We record three consequences of these choices.

\begin{lemma}\label[lemma]{lem:representatives}
For distinct $P,R\notin S$,
\begin{equation}\label{eq:reciprocity}
\chi_P(\Frob_R)+\chi_R(\Frob_P)=\sum_{s\in S}(f_P,f_R)_s.
\end{equation}
The right side depends only on $[P]$ and $[R]$. If $[P]=[R]$, then $\chi_P+\chi_R$ ramifies precisely at $P$ and $R$. Finally, for $D$ reduced, disjoint from $S$ and satisfying $[D]=0$, its characters are parametrized without repetition by
\begin{equation}\label{eq:parameter}
\chi=h_*+\sum_{P\mid D}\chi_P,\qquad h_*\in\mathcal U.
\end{equation}
\end{lemma}

\begin{proof}
Outside $S$ both classes are unramified except at $P$ and $R$. At $P$, the class of $f_R$ is unramified while $f_P$ has odd valuation, and the roles are reversed at $R$. Hilbert reciprocity and \eqref{eq:rep} therefore give
$$
0=\sum_v(f_P,f_R)_v=\chi_R(\Frob_P)+\chi_P(\Frob_R)+\sum_{s\in S}m_s(P)m_s(R)(\varpi_s,\varpi_s)_s.
$$
This proves \eqref{eq:reciprocity} and its dependence on the classes. If $[P]=[R]$, the two vectors of coefficients $m_s$ agree, so the auxiliary parities cancel and $\chi_P+\chi_R$ ramifies exactly at $P,R$.

For the last assertion, summing the basis expansions gives
$$
0=[D]=\sum_{s\in S}\biggl(\sum_{P\mid D}m_s(P)\biggr)[s] \quad\Longrightarrow\quad \sum_{P\mid D}m_s(P)=0\quad\text{in }\F_2\quad(s\in S).
$$
Hence $\sum_{P\mid D}\chi_P$ has conductor $D$. Its twists by $\mathcal U$ exhaust the fiber without repetition by \eqref{eq:kummer}, proving \eqref{eq:parameter}.
\end{proof}

For example, suppose a branch prime $P$ is replaced by $R$ with $[P]=[R]$. Keeping $h_*$ fixed makes the difference of the two additive characters exactly $\chi_P+\chi_R$. In particular there is no change in the local square class at any $s\in S$. If several primes are varied in disjoint sets, each such difference has a place of ramification of its own. This observation will give the degree of the field in \Cref{subsec:resulting}.

\subsection{Typical conductors}\label{subsec:typical}
We adapt the grids of Koymans-Pagano-Shusterman \cite[Definitions~7.1 and~7.2]{KPS}. We use the cutoffs
\begin{equation}\label{eq:cutoffs}
N:=\lfloor n^{1/100}\rfloor,\qquad M:=\lfloor(\log n)/1000\rfloor.
\end{equation}
A prime is \emph{large} if its degree exceeds $N$, and \emph{small} otherwise. Prime sums over the large coordinates give a saving of order $q^{-cN}$ for an absolute $c>0$. In \Cref{subsec:levels} we take a $4^m$th root of such a saving at level $m$. The two requirements on the cutoffs in \eqref{eq:cutoffs} are reflected in the bounds
$$
\frac{N}{4^M}\gg n^{1/100-(\log 4)/1000},\qquad 2^{-M}\ll n^{-(\log 2)/1000}.
$$
The first bound leaves a power of $n$ in the exponent after taking roots. The second gives a power saving in the iteration of \Cref{sec:reduction}.

\begin{defi}\label[defi]{def:typical}
A reduced effective divisor of degree $n$ is \emph{typical} if it avoids all primes below $S'$ and has the following properties.
\begin{enumerate}
\item It has at most $4\log n$ prime factors, of which at most $0.05\log n$ are small. Its large prime factors have distinct degrees.
\item It has at least $0.30\log n$ prime factors of each degree parity.
\item The classes of its large prime factors of even degree span $H^0$.
\end{enumerate}
\end{defi}

Distinct large degrees will make it possible to vary the large primes independently without introducing repeated factors. Having many odd-degree primes leaves us enough of them after fixing $Q$ to control exceptional solutions over $\F_4$ in \Cref{lem:constant-F4}. The even-degree primes provide the varying coordinates in \Cref{sec:ramified}, and their spanning property is exactly the hypothesis used in \Cref{lem:detection} to detect unramified characters.

\begin{lemma}\label[lemma]{lem:discard}
There are $O_F(q^n n^{-1/200})$ reduced effective divisors of degree $n$ which are not typical.
\end{lemma}

\begin{proof}
We count all reduced effective divisors $D$ of degree $n$ without imposing the conductor class constraint. In this proof counts are divided by $q^n$. There are $O_F(q^a)$ effective divisors of degree $a$ by the pole structure of $Z_C$. Removing a prescribed prime of degree $j$ therefore costs a factor $q^{-j}$ in the upper bound, and removing two distinct primes of degree $j$ costs $q^{-2j}$. Since $|S'|\ll_F1$, the normalized count meeting a prime below $S'$ or containing two large primes of equal degree is bounded up to a constant by
\begin{equation}\label{eq:discard-degrees}
q^{-d_0}+\sum_{j>N}\binom{\pi_j(F)}{2}q^{-2j}\ll_F n^{-5}+\sum_{j>N}j^{-2}\ll_F n^{-5}+N^{-1},
\end{equation}
where the first bound follows from \eqref{eq:primebounds}.

For the restrictions on the number of factors, assign weight $0\le w_j\le2$ to each prime of degree $j$. With $[z^n]$ denoting coefficient extraction, we have
$$
q^{-n}\sum_D\prod_{v\mid D}w_{\deg v}=[z^n]\prod_{j\ge1}(1+w_j q^{-j}z^j)^{\pi_j(F)} \le [z^n]\exp\biggl(\sum_{j\ge1}\pi_j(F)w_j q^{-j}z^j\biggr).
$$
Indeed $1+t$ is bounded coefficientwise by $\exp(t)$. Separating $1/j$ from $\pi_j(F)q^{-j}$ and using $w_j\le2$ bounds the last coefficient by
\begin{equation}\label{eq:weight}
[z^n]\left\{\exp\biggl(\sum_{j\ge1}\frac{w_j z^j}{j}\biggr) \exp\biggl(2\sum_{j\ge1}\biggl|\pi_j(F)q^{-j}-\frac1j\biggr|z^j\biggr)\right\}.
\end{equation}
The second exponential is independent of the weights. By \eqref{eq:primebounds} it is analytic for $|z|<q^{1/2}$, so its coefficients decay exponentially.

For the upper tails, first give all primes weight two. Then give weight two only to the small primes, leaving the others with weight one. The first factor in \eqref{eq:weight} has coefficients
\begin{align*}
\begin{split}
[z^n](1-z)^{-2}&=n+1,\\
{[z^n]}\frac{1}{1-z}\exp\biggl(\sum_{j\le N}\frac{z^j}{j}\biggr)&\le\exp\biggl(\sum_{j\le N}\frac1j\biggr)\ll N,
\end{split}
\end{align*}
respectively. The inequality follows by summing all the nonnegative coefficients of the exponential. Convolution with the second factor in \eqref{eq:weight} preserves both upper bounds up to a constant. By Markov's inequality the normalized count exceeding either upper threshold is at most a constant times
\begin{equation}\label{eq:discard-upper}
\frac{n+1}{2^{4\log n}}+\frac{N}{2^{0.05\log n}}\ll n^{1-4\log 2}+n^{0.01-0.05\log 2}.
\end{equation}

For the lower tails take weight $1/2$ on one parity and one on the other. Since $\sum_{j\ {\rm even}}z^j/j=-\tfrac12\log(1-z^2)$, the first factor in \eqref{eq:weight} is
$$
\exp\biggl(\sum_{j\ge1}\frac{w_j z^j}{j}\biggr)=
\begin{cases}
(1-z)^{-1/2}(1-z^2)^{-1/4} & w_j=1/2\text{ for odd }j,\\
(1-z^2)^{1/4}/(1-z) & w_j=1/2\text{ for even }j.
\end{cases}
$$
In the first case, use the binomial series and split the sum at $n/4$ to get
\begin{align*}
\begin{split}
[z^n](1-z)^{-1/2}(1-z^2)^{-1/4}
&\ll\sum_{0\le j\le n/2}(j+1)^{-3/4}(n-2j+1)^{-1/2}\\
&\ll n^{-1/2}n^{1/4}+n^{-3/4}n^{1/2}\ll n^{-1/4}.
\end{split}
\end{align*}
In the second case, summing the coefficients of even powers up to degree $n$ gives
$$
[z^n]\frac{(1-z^2)^{1/4}}{1-z}=[z^{\lfloor n/2\rfloor}](1-z)^{-3/4}\ll n^{-1/4}.
$$
Convolution with the second factor in \eqref{eq:weight} preserves the estimate. Up to index $n/2$ in that factor we sum a convergent series times $O(n^{-1/4})$, and the rest of the convolution is exponentially small. Every divisor with fewer than $0.30\log n$ factors of the selected parity has weight at least $2^{-0.30\log n}$. Hence for each $\epsilon\in\{0,1\}$,
\begin{equation}\label{eq:discard-lower}
q^{-n}\#\biggl\{D\ \biggm|\ \sum_{\substack{v\mid D\\\deg v\equiv\epsilon\bmod 2}}1<0.30\log n\biggr\}
\ll_F 2^{0.30\log n}n^{-1/4}=n^{-1/4+0.30\log 2}.
\end{equation}

Finally fix the degrees and small prime factors satisfying the numerical restrictions. The large primes have distinct degrees, so their choices are independent at this stage. At least $(0.30-0.05)\log n=0.25\log n$ of them have even degree. For any nonzero linear form $\ell:H^0\to\F_2$ and any even $d>N$, \eqref{eq:classcount} and \eqref{eq:primebounds} give
$$
\frac{\#\{v\mid\deg v=d,\ \ell([v])=0\}}{\pi_d(F)}=\frac{|\ker\ell|}{|H^0|}+O_F(dq^{-d/2})\le0.51
$$
for sufficiently large $n$. If the classes fail to span $H^0$, some such $\ell$ vanishes on all of them. By independence and a union bound, the conditional probability of this event is at most
\begin{equation}\label{eq:discard-span}
(|H^0|-1)(0.51)^{0.25\log n}\ll_F n^{-1/200}.
\end{equation}
The total normalized count is $O_F(1)$, so \eqref{eq:discard-span} also gives an $O_F(n^{-1/200})$ bound after summing over the fixed data. Combining this with \eqref{eq:discard-degrees}, \eqref{eq:discard-upper} and \eqref{eq:discard-lower}, and restoring the factor $q^n$, proves the lemma.
\end{proof}

\subsection{The product sets}\label{subsec:grid}
Choose a character uniformly among those in $\mathcal X_F(n)$ with typical conductor $D$. By \Cref{def:typical},
$$
\#\{P\in\supp D\mid \deg P>N,\ \deg P\text{ odd}\}\ge(0.30-0.05)\log n.
$$
Since all large prime factors have distinct degrees, there is a unique prime $Q$ of largest odd degree among the factors. Write $D=Q+P_1+\cdots+P_r$. Order the remaining prime factors by increasing degree, breaking ties between small primes according to a fixed ordering of $\Omega_F$.

We condition on the multiset of degrees of the prime factors of $D$, the prime $Q$, all small prime factors, and the unramified twist $h_*$ in \eqref{eq:parameter}. For each remaining large prime $P_i$, we also fix its class $[P_i]$ in $H=\operatorname{Pic}(C)/2\operatorname{Pic}(C)$. The possible choices for the $i$th prime are then
$$
\mathcal X_i:=
\begin{cases}
\{P_i\}, & \deg P_i\leq N,\\
\{P\in\Omega_F\mid \deg P=\deg P_i,\ [P]=[P_i]\}, & \deg P_i>N.
\end{cases}
$$
We call the Cartesian product of these sets a \emph{grid}. We write $\mathcal X_i$ for the sets denoted by $X_i$ in Koymans-Pagano-Shusterman \cite[Definition~7.2]{KPS}, reserving $X$ for the covering curve. Here the fixed prime $Q$ plays the role of their ramified place at infinity. For $x=(x_1,\ldots,x_r)$ in this product, put
\begin{equation}\label{eq:grid}
\mathcal X:=\prod_{i=1}^r\mathcal X_i,\qquad D_x:=Q+\sum_{i=1}^r x_i,\qquad \chi_x:=h_*+\chi_Q+\sum_{i=1}^r\chi_{x_i}.
\end{equation}
Replacing $P_i$ by $x_i\in\mathcal X_i$ preserves both the degree and the class of the prime. Thus \eqref{eq:grid} gives
$$
\deg D_x=\deg Q+\sum_{i=1}^r\deg P_i=n,\qquad [D_x]=[Q]+\sum_{i=1}^r[P_i]=[D]=0.
$$
The classes of the large even-degree prime factors still span $H^0$. The varying primes have pairwise distinct degrees, all greater than $N$ and different from $\deg Q$. Small prime factors may have the same degree, but they are fixed. Thus $D_x$ is reduced. Since every prime below $S^{\prime}$ is small for sufficiently large $n$, $D_x$ also avoids these primes and hence remains typical. For each large coordinate, \eqref{eq:classcount} gives
\begin{equation}\label{eq:gridsize}
|\mathcal X_i|=\frac{2q^{\deg x_i}}{|H|\deg x_i}+O_F(q^{\deg x_i/2})\asymp_F\frac{q^{\deg x_i}}{\deg x_i}.
\end{equation}

By the ordering of the prime factors and the uniqueness in \eqref{eq:parameter}, the map $x\mapsto\chi_x$ is a bijection from $\mathcal X$ onto the set of characters with the prescribed data. For arbitrary subsets $E_i\subseteq\mathcal X_i$ the conditional probability is therefore
$$
\P\bigl(x_i\in E_i\text{ for all }i\mid\text{prescribed data}\bigr)=\frac{|\prod_{i=1}^r E_i|}{|\mathcal X|}=\prod_{i=1}^r\frac{|E_i|}{|\mathcal X_i|}.
$$
Thus the $x_i$ are independent and each $x_i$ is uniform on $\mathcal X_i$. As the prescribed data vary, these sets of characters partition the family with typical conductor. Averaging with weights proportional to the grid sizes therefore extends any uniform probability bound on the grids to this family.

\section{From a central zero to two compatible lifts}\label{sec:lifting}

Fix a grid as in \Cref{subsec:grid} and a point $x$ of this grid. In \Cref{prop:spectrum} we detected a central zero using a matrix of size $2(g_X-g_C)$, which grows linearly with $n$. We now record only one coordinate for each branch prime other than $Q$. The resulting vectors have length at most $4\log n$. Passing to this much smaller set of coordinates raises two questions. Can two different eigenfunctionals become indistinguishable on inertia? Given only the inertia values of a cocycle modulo two, how can we obstruct a further lift?

We answer the first question for the reductions of a basis of the lattice of eigenfunctionals in \Cref{prop:two}. For the second we give a necessary condition in \Cref{prop:artin}. A single nonzero value of the pairing will suffice to exclude a lift. We will need no converse to this assertion.

\subsection{Coefficients and inertia vectors}\label{subsec:coefficients}
Fix an embedding $\Q(\sqrt q)\hookrightarrow\overline{\Q}_2$ and denote the image of the positive square root by $\lambda$. When $q\equiv1\pmod8$, we have $\lambda\in\{q_0,-q_0\}$ in the notation of \Cref{subsec:kps}. If $q$ is a square, $\lambda$ is the positive integer $\sqrt q$ in $\Z_2$. Write $\OO$ for the ring of integers of $\Q_2(\lambda)$, $k$ for its residue field and $A_m:=\OO/2^m\OO$ for $m\ge1$. Set $A:=A_1$ and let $\mathfrak m$ be the maximal ideal of $\OO$. A bar denotes reduction modulo $2$, and $\red$ denotes reduction to $k$ from any of these rings. We will need to distinguish the two reductions.
$$
\begin{array}{c c c c}
\toprule
q\bmod 8 & \OO & A & k\\
\midrule
1 & \Z_2 & \F_2 & \F_2\\
5 & \Z_2[(\lambda-1)/2] & \F_4 & \F_4\\
3,7 & \Z_2[\lambda] & \F_2[\epsilon]/(\epsilon^2) & \F_2\\
\bottomrule
\end{array}
$$
The first line follows from the square criterion in $\Z_2^\times$. In the second line $(\lambda-1)/2$ satisfies $X^2+X+(1-q)/4=0$, whose reduction is irreducible. Write $\omega$ for its reduction, so $\omega^2=\omega+1$. In the last line $\varpi:=\lambda-1$ has an Eisenstein polynomial, $\epsilon:=\bar\varpi$, and $\varpi^2/2=(q-1)/2-\varpi$ is a unit.

For example, in the last line $2\OO=\mathfrak m^2$. The class of $\varpi$ is nonzero modulo two but zero in $k$. More explicitly, $\overline{a+b\varpi}=(a\bmod 2)+\epsilon(b\bmod 2)$ for $a,b\in\Z_2$, whereas $\red(a+b\varpi)=a\bmod 2$. We keep both bits when we take differences of cocycles in \Cref{sec:differences}. Only the first enters the criterion for linear independence.

Fix the $\F_2$-linear map $\beta:A\to\F_2$ given by $\red$ if $k=\F_2$ and by $\beta(a+b\omega):=a$ if $k=\F_4$. We will use that $\beta$ factors through $k$ in \Cref{prop:artin} and that $\beta(1)=1$ in \Cref{lem:ramification}. The latter condition ensures that an inertia value of $1$ survives the projection. This explains the choice of a coordinate projection over $\F_4$, where the field trace of $1$ is zero.

Restriction to the constant field gives the degree map $\deg:G_F\to\widehat\Z$, where $\Frob_q$ corresponds to $1$. Following Koymans-Pagano-Shusterman \cite[Section~2.1]{KPS}, write $\chi_{\Frob}:G_F\to\Z_2$ for its composition with the projection $\widehat\Z\to\Z_2$. In particular $\chi_{\Frob}(\Frob_v)=\deg v$. Define
\begin{equation}\label{eq:rho}
\rho_x(g):=(-1)^{\chi_x(g)}\lambda^{\chi_{\Frob}(g)},\qquad
\bar\rho(g)=
\begin{cases}
1 & q\equiv1\pmod4,\\
1+\epsilon(\chi_{\Frob}(g)\bmod 2)&q\equiv3\pmod4.
\end{cases}
\end{equation}
To interpret the exponent, note that $\lambda\equiv1\bmod\mathfrak m$ in each of the three cases. The group $1+\mathfrak m$ is pro-$2$, since the successive quotients of its filtration by $1+\mathfrak m^j$ are additive groups of characteristic two. Thus the map $d\mapsto\lambda^d$ on the integers extends continuously to $\Z_2$. The character $\rho_x$ acts by $-1$ on the chosen inertia generator at each branch prime. On an element of degree one fixing the double cover it acts by $\lambda$. These are precisely the two actions prescribed by an anti-invariant eigenfunctional.

Two consequences of \eqref{eq:rho} will be used repeatedly. For any two grid points $x,x'$ and $g\in G_F$ we have
\begin{equation}\label{eq:multiplier-square}
\rho_x(g)^2=q^{\chi_{\Frob}(g)},\qquad \overline{\rho_x(g)}=\overline{\rho_{x'}(g)}=\bar\rho(g).
\end{equation}
The first character is the \emph{$2$-adic cyclotomic character}, the action on all roots of unity of $2$-power order, since these roots lie in the algebraic closure of the constant field. The second identity holds because the sign disappears modulo two. In the ramified case $\bar\lambda=1+\epsilon$ still has order two in $A^\times$. After reduction to $k$ the action is trivial in all cases.

With the choices of \Cref{subsec:galois}, write $\sigma_i:=\sigma_{x_i}$ and $\Frob_i:=\Frob_{x_i}$. Write $\OO(\rho_x)$ and $A_m(\rho_x)$ for the additive groups of $\OO$ and $A_m$ with $g$ acting by multiplication by $\rho_x(g)$. We write $Z_m(x)$ for the submodule of $Z^1(G_F,A_m(\rho_x))$ cut out by the ramification and normalization conditions below. Explicitly, its elements are continuous maps $z:G_F\to A_m$ such that
\begin{align*}
\begin{split}
z(gh)&=z(g)+\rho_x(g)z(h)\qquad(g,h\in G_F),\\
z|_{I_v}&=0\qquad(v\notin\supp D_x),\qquad z|_{D_Q}=0.
\end{split}
\end{align*}
We call the maps satisfying the same conditions with values in $\OO$ \emph{integral cocycles}. In the matrix language of \Cref{rmk:matrices}, normalization at $Q$ means
$$
M_g=\begin{pmatrix}\rho_x(g)&0\\0&1\end{pmatrix}\quad(g\in D_Q),\qquad
M_{\sigma_Q}=\begin{pmatrix}-1&0\\0&1\end{pmatrix}.
$$
In particular we set both upper right entries at $\sigma_Q$ and $\Frob_Q$ equal to zero. The linear action on inertia is still multiplication by $-1$.

We retain only the reductions modulo two of the other inertia values. Define
\begin{equation}\label{eq:W}
W_m(x):=\{(\overline{z(\sigma_i)})_{i\in[r]}\mid z\in Z_m(x)\}\subset A^r.
\end{equation}
A scalar in $A$ acts on this image by any lift to $A_m$. Reduction of cocycles preserves every entry in \eqref{eq:W}, so these $A$-modules satisfy
\begin{equation}\label{eq:nested-spaces}
A^r\supseteq W_1(x)\supseteq W_2(x)\supseteq\cdots\supseteq W_m(x)\supseteq W_{m+1}(x)\supseteq\cdots.
\end{equation}
We say that $w\in A^r$ \emph{lifts to level $m$} if $w\in W_m(x)$. A pair $u,v\in A^r$ is \emph{independent} if $\red(u)$ and $\red(v)$ are linearly independent over $k$. For example, a lift of $w$ to level two is a cocycle modulo four with prescribed inertia values modulo two.

To distinguish lifting a vector from lifting a particular cocycle, fix $z\in Z_m(x)$ realizing $w$. For $z'\in Z_{m+1}(x)$ we have
$$
z'\bmod 2^m=z\quad\Longrightarrow\quad \overline{z'(\sigma_i)}=w_i\quad(i\in[r]).
$$
Membership in $W_{m+1}(x)$ requires only the condition on the right for some $z'$. We take account of the freedom to change $z$ in \Cref{subsec:artin}.

\subsection{The local lifting equation}\label{subsec:local}
Let $z$ be an integral cocycle or an element of $Z_m(x)$. The matrices of \Cref{rmk:matrices} have pro-$2$ image, since the translations and the image of $\rho_x$ are pro-$2$ groups. At every branch prime $v$, including $Q$, we have $M_{\sigma_v}^2=1$ and $q_v$ is odd. As in the proof of Koymans-Pagano-Shusterman \cite[Proposition~2.6]{KPS}, the tame relation of \Cref{subsec:galois} therefore implies that $M_{\Frob_v}$ commutes with $M_{\sigma_v}$. Comparing the upper right entries gives
\begin{equation}\label{eq:tame}
2z(\Frob_v)+(\rho_x(\Frob_v)-1)z(\sigma_v)=0.
\end{equation}
To see when we can divide this equation by two, set
\begin{equation}\label{eq:even-indices}
I:=\{i\in[r]\mid\bar\rho(\Frob_i)=1\}=
\begin{cases}
[r] & q\equiv1\pmod4,\\
\{i\in[r]\mid\deg x_i\text{ is even}\} & q\equiv3\pmod4,
\end{cases}
\qquad J:=[r]\setminus I.
\end{equation}
For $j\in J$ we have $\bar\rho(\Frob_j)=1+\epsilon$ by \eqref{eq:rho}. Reducing \eqref{eq:tame} modulo two gives
\begin{equation}\label{eq:odd-inertia}
\epsilon\overline{z(\sigma_j)}=0\quad\Longrightarrow\quad \overline{z(\sigma_j)}\in(\epsilon)\quad\Longrightarrow\quad \red(z(\sigma_j))=0.
\end{equation}
The coefficient of $\epsilon$ can still be nonzero. We determine it at the first lift in \Cref{lem:dual-system}.

For $i\in I$ both coefficients in \eqref{eq:tame} are divisible by two. For $z\in Z_m(x)$ put
\begin{equation}\label{eq:obstruction}
c_i(x):=\frac{\rho_x(\Frob_i)-1}{2}\in\OO,\qquad \Pi_{m,i}(z):=\frac{z(\Frob_i)+c_i(x)z(\sigma_i)}{2^{m-1}}\in A.
\end{equation}
Indeed, \eqref{eq:tame} puts the numerator in $A_m[2]:=\{y\in A_m\mid 2y=0\}$. Division in \eqref{eq:obstruction} means applying the inverse of the isomorphism
$$
A\xrightarrow{\ \sim\ } A_m[2]=2^{m-1}A_m,\qquad a\bmod 2\longmapsto 2^{m-1}a\bmod 2^m.
$$
We call $\Pi_{m,i}(z)$ the \emph{local obstruction} at $x_i$. If $z'\in Z_{m+1}(x)$ reduces to $z$, then \eqref{eq:tame} for $z'$ gives
\begin{align}\label{eq:lift-obstruction}
\begin{split}
z'(\Frob_i)+c_i(x)z'(\sigma_i)&\in 2^m A_{m+1},\\
2^{m-1}\Pi_{m,i}(z)&=z(\Frob_i)+c_i(x)z(\sigma_i)=0\quad\text{in }A_m.
\end{split}
\end{align}
Thus every $\Pi_{m,i}(z)$ must vanish. For instance, a cocycle modulo four makes $z(\Frob_i)+c_i(x)z(\sigma_i)$ even. A lift modulo eight forces the same expression to vanish modulo four.

For later use, if $z\in Z_2(x)$ and $w$ is its vector, the condition obtained before extracting the obstruction is
\begin{equation}\label{eq:first-local}
\bar z(\Frob_i)+\overline{c_i(x)}w_i=0\quad\text{in }A\qquad(i\in I).
\end{equation}
Indeed, the numerator defining $\Pi_{2,i}$ in \eqref{eq:obstruction} is zero modulo two. This is the source of the matrix equations in \Cref{sec:unramified} and \Cref{sec:ramified}.

Koymans-Pagano-Shusterman \cite[Section~2.2 and Proposition~2.7]{KPS} use the lift $\Frob_v(\chi_x)\in\{\Frob_v,\Frob_v\sigma_v\}$ on which $\chi_x$ vanishes. We keep $\Frob_v$ fixed across the grid and include the sign in $\rho_x$. The local expression is unchanged. Indeed, for $i\in I$ the cocycle law gives
$$
z(\Frob_i\sigma_i)+\frac{\rho_x(\Frob_i\sigma_i)-1}{2}z(\sigma_i)=z(\Frob_i)+\frac{\rho_x(\Frob_i)-1}{2}z(\sigma_i).
$$

By \eqref{eq:inertia-parity} and \eqref{eq:kummer}, the kernel of the map sending a quadratic character to all its inertia values is $\mathcal U$. For a character coming from level two, \eqref{eq:first-local} supplies additional evaluations on Frobenius. These remove the ambiguity.

\begin{lemma}\label[lemma]{lem:detection}
For $z\in Z_2(x)$, the character $\red(z):G_F\to k$ is determined by the values $\red(z(\sigma_i))$ for $i\in[r]$.
\end{lemma}

\begin{proof}
By subtraction we may assume $\red(z(\sigma_i))=0$ for every $i$. The character $\red(z)$ is then everywhere unramified, since $z$ vanishes on $D_Q$ and on inertia away from $D_x$. By \Cref{lem:classes} we can view it as a linear map $H\to k$. Its values on the branch classes are given by \eqref{eq:first-local} and the normalization at $Q$,
\begin{equation}\label{eq:detect-values}
\red(z)([x_i])=-\red(c_i(x))\red(z(\sigma_i))=0\quad(i\in I),\qquad \red(z)([Q])=0.
\end{equation}
By \eqref{eq:even-indices} every even-degree coordinate lies in $I$. The spanning condition in \Cref{def:typical} and the odd degree of $Q$ give
\begin{equation}\label{eq:detect-span}
\bigl\langle [x_i]\mid \deg x_i>N,\ 2\mid\deg x_i\bigr\rangle=H^0,\qquad H=H^0\oplus\F_2[Q].
\end{equation}
Together \eqref{eq:detect-values} and \eqref{eq:detect-span} imply $\red(z)=0$ on $H$, hence on $G_F$.
\end{proof}

\subsection{Integral eigenfunctionals}\label{subsec:integral}
Let $X_x\to C$ be the double cover associated to $\chi_x$ and let $\iota$ be its involution. The cover is geometrically connected because it is ramified. Put $T:=T_2\Jac(X_x)$ and write $\Phi$ for arithmetic Frobenius acting on $T$. We wish to extend an eigenfunctional on $T$ to a cocycle on $G_F$ normalized at $Q$.

In the coordinates of \Cref{rmk:matrices}, normalization amounts to choosing an origin fixed by $D_Q$. For a cocycle with values in $\Q_2(\lambda)$, the two fixed point conditions are
$$
-t+z(\sigma_Q)=t,\qquad \rho_x(\Frob_Q)t+z(\Frob_Q)=t.
$$
The first gives $t=z(\sigma_Q)/2$. Substituting into the second gives exactly \eqref{eq:tame} at $Q$. Even a reflection preserving $\OO$ can have its fixed point outside $\OO$. Multiplying the functional by two to clear a denominator would destroy the independence we seek after reduction to $k$.

We can recover the upper right entry directly. For a normalized cocycle, matrix multiplication gives
\begin{equation}\label{eq:matrix-commutator}
M_g M_{\sigma_Q}M_g^{-1}M_{\sigma_Q}^{-1}=\begin{pmatrix}1&2z(g)\\0&1\end{pmatrix}.
\end{equation}
The commutator on the left has degree zero and fixes the cover. Thus the restriction to the geometric group determines $z(g)$ uniquely in characteristic zero. To justify division by two we first work over the extension of constants of degree $\deg Q$, where the ramification point above $Q$ becomes rational. We then use the oddness of $\deg Q$ to descend integrality to $F$.

\begin{lemma}\label[lemma]{lem:extend}
Every $f\in\Hom_{\Z_2}(T,\OO)$ satisfying $f\Phi=\lambda f$ and $f\iota=-f$ extends to an integral cocycle $z_f$ on $G_F$. Its restriction to the absolute Galois group of $\overline{\F}_q(X_x)$ factors through the geometric unramified abelian pro-$2$ quotient $T$ and agrees there with $f$.
\end{lemma}

\begin{proof}
The geometric Galois group in the statement is the kernel of $(\chi_x,\deg):G_F\to\F_2\times\widehat\Z$. This map is onto since inertia at $Q$ generates the first factor. By the Abel-Jacobi map, the maximal abelian pro-$2$ quotient of the geometric group unramified on $X_x$ is $T$, as in Milne \cite[Proposition~9.1]{MilneJ}. The identification is independent of the geometric base point because translations act trivially on the abelian fundamental group of the Jacobian. The kernel of this quotient is normal in $G_F$. Factoring it out gives an extension
\begin{equation}\label{eq:extension-group}
1\longrightarrow T\longrightarrow\Gamma\longrightarrow\F_2\times\widehat\Z\longrightarrow1.
\end{equation}
For $g\in\Gamma$ mapping to $(e,j)$, conjugation by $g$ acts on $T$ by $\iota^e\Phi^j$ by functoriality. Thus for $t\in T$ the two identities for $f$ give
\begin{equation}\label{eq:functional-equivariance}
f(gtg^{-1})=f(\iota^e\Phi^j t)=(-1)^e\lambda^{\chi_{\Frob}(g)}f(t)=\rho_x(g)f(t).
\end{equation}
Here the formula for integer powers of $\Phi$ extends to $\widehat\Z$ by continuity.

Let $\Delta_Q$ be the image in $\Gamma$ of the decomposition group at $Q$. Its projection to $\F_2\times\widehat\Z$ is $\F_2\times(\deg Q)\widehat\Z$. Indeed, inertia gives the first factor and a lift of Frobenius has degree $\deg Q$. To see injectivity, an element in the kernel fixes the constants, so its residue action at $Q$ is trivial. It also fixes the cover, hence belongs to inertia on the geometric cover. Such inertia dies in the unramified quotient $T$. Consequently \eqref{eq:extension-group} gives
\begin{equation}\label{eq:decomposition-image}
\Delta_Q\simeq\F_2\times(\deg Q)\widehat\Z,\qquad \Gamma/(T\Delta_Q)\simeq\widehat\Z/(\deg Q)\widehat\Z.
\end{equation}
In particular, $\Delta_Q$ is abelian, whereas its action by conjugation on $T$ need not be trivial.

Use $\sigma_Q$ also for its image in $\Gamma$. Since $\Gamma/T$ is abelian, $[g,\sigma_Q]:=g\sigma_Qg^{-1}\sigma_Q^{-1}$ lies in $T$ for every $g\in\Gamma$. Motivated by \eqref{eq:matrix-commutator}, define a function with values initially in the fraction field of $\OO$ by
\begin{equation}\label{eq:commutator}
z_f(g):=\tfrac12 f([g,\sigma_Q]).
\end{equation}
Combining the commutator identity with \eqref{eq:functional-equivariance} gives
\begin{align*}
\begin{split}
[gh,\sigma_Q]&=g[h,\sigma_Q]g^{-1}[g,\sigma_Q],\\
2z_f(gh)&=\rho_x(g)f([h,\sigma_Q])+f([g,\sigma_Q])\\
&=2\rho_x(g)z_f(h)+2z_f(g).
\end{split}
\end{align*}
Dividing by two proves the cocycle identity. On $T$ the element $\sigma_Q$ acts by $\iota$, and on $\Delta_Q$ it acts trivially by conjugation. Thus \eqref{eq:commutator} and anti-invariance give
\begin{align}\label{eq:integral-on-subgroup}
\begin{split}
z_f(t)&=\tfrac12 f(t-\iota t)=f(t)\qquad(t\in T),\\
z_f(td)&=z_f(t)+\rho_x(t)z_f(d)=f(t)\in\OO\qquad(t\in T,\ d\in\Delta_Q).
\end{split}
\end{align}
For arbitrary $g\in\Gamma$ we have $g^{\deg Q}\in T\Delta_Q$ by \eqref{eq:decomposition-image}. Repeated application of the cocycle identity and \eqref{eq:integral-on-subgroup} give
$$
\biggl(\sum_{j=0}^{\deg Q-1}\rho_x(g)^j\biggr)z_f(g)=z_f(g^{\deg Q})\in\OO,\qquad \sum_{j=0}^{\deg Q-1}\rho_x(g)^j\equiv\deg Q\equiv1\pmod{\mathfrak m}.
$$
The coefficient is a unit, so $z_f(g)\in\OO$. Pulling back along $G_F\to\Gamma$ gives the required continuous cocycle. At every place outside $D_x$ inertia fixes the cover and dies in $T$, which verifies the last ramification condition.
\end{proof}

\Needspace{4\baselineskip}
\begin{rmk}[The matrix attached to an eigenfunctional]\label[rmk]{rmk:functional}
On the quotient $T$ in \Cref{lem:extend} the multiplier is trivial. The representation associated to $f$ is therefore given on $T$ and on $G_F$, respectively, by
$$
M_t=\begin{pmatrix}1&f(t)\\0&1\end{pmatrix}\quad(t\in T),\qquad
M_g=\begin{pmatrix}\rho_x(g)&z_f(g)\\0&1\end{pmatrix}\quad(g\in G_F).
$$
To see the two conditions on $f$ in these matrices, take $g$ acting on $T$ by conjugation. Then
$$
M_g M_t M_g^{-1}=\begin{pmatrix}1&\rho_x(g)f(t)\\0&1\end{pmatrix}.
$$
For $g$ fixing the double cover and acting as $\Frob_q$ on constants, the left side is $M_{\Phi t}$ and the upper right entry is $\lambda f(t)$. For $g=\sigma_Q$ the left side is $M_{\iota t}$ and the entry is $-f(t)$. These are exactly the identities $f\Phi=\lambda f$ and $f\iota=-f$. The inertia vector in \eqref{eq:W} records the upper right entries of $M_{\sigma_i}$ modulo two.
\end{rmk}

\begin{thm}\label[thm]{prop:two}
Suppose $L(s,\chi_x)$ vanishes to order $a$ at $s=1/2$. Then $a$ is even, and there are $a$ integral cocycles whose inertia vectors are linearly independent after reduction to $k$. In particular a central zero gives an independent pair in $\bigcap_{m\ge1}W_m(x)$.
\end{thm}

\begin{proof}
By \eqref{eq:central-dimension} in \Cref{prop:spectrum}, the $\lambda$-eigenspace on the anti-invariant part of $T\otimes_{\Z_2}\Q_2(\lambda)$ has even dimension $a$. Let $\mathcal E$ be the lattice of integral anti-invariant eigenfunctionals,
$$
\mathcal E:=\{f\in\Hom_{\Z_2}(T,\OO)\mid f\Phi=\lambda f,\ f\iota=-f\}.
$$
The transpose on the anti-invariant part has the same eigenspace dimension as $\Phi$, so $\mathcal E$ has rank $a$ over $\OO$. This lattice is \emph{saturated}. Indeed, a nonzero multiple of $f$ satisfies both defining equations only if $f$ does, by torsion-freeness of $\OO$. Since $\mathfrak m$ is principal, this gives
\begin{equation}\label{eq:saturation}
\mathcal E\cap\mathfrak m\Hom_{\Z_2}(T,\OO)=\mathfrak m\mathcal E,\qquad \mathcal E/\mathfrak m\mathcal E\hookrightarrow\Hom_{\Z_2}(T,k).
\end{equation}
In particular, a basis $f_1,\ldots,f_a$ of $\mathcal E$ remains independent after reduction to $k$. This argument avoids an integral splitting of the involution at $2$.

Apply \Cref{lem:extend} to each $f_j$. To test a relation over $k$, choose lifts $b_1,\ldots,b_a\in\OO$ of its coefficients and put $z:=\sum_{j=1}^a b_j z_{f_j}\bmod4$. The relation and \Cref{lem:detection} give
\begin{align*}
\begin{split}
\sum_{j=1}^a\red(b_j)\red(z_{f_j}(\sigma_i))=0\quad(i\in[r])
&\quad\Longrightarrow\quad \red(z)=0\quad\text{on }G_F\\
&\quad\Longrightarrow\quad \sum_{j=1}^a\red(b_j)\red(f_j)=0\quad\text{on }T.
\end{split}
\end{align*}
By \eqref{eq:saturation} all $\red(b_j)$ vanish. Reducing the same integral cocycles modulo $2^m$ for every $m$ gives the asserted vectors in the intersection of the spaces in \eqref{eq:nested-spaces}.
\end{proof}

\subsection{Testing one lift against another}\label{subsec:artin}
Suppose we choose $z\in Z_m(x)$ realizing $u$ and find $\Pi_{m,i}(z)\ne0$ at some prime. This rules out an extension of $z$. To rule out $u\in W_{m+1}(x)$ we must also exclude every other choice of $z$ with the same inertia vector modulo two. If $z+a$ is another choice, \eqref{eq:W} and \eqref{eq:obstruction} give
\begin{equation}\label{eq:change-obstruction}
a(\sigma_i)\in2A_m\quad(i\in[r]),\qquad \Pi_{m,i}(z+a)-\Pi_{m,i}(z)=\Pi_{m,i}(a)\quad(i\in I).
\end{equation}
We seek weights that annihilate these changes. At each branch prime we can remove the even inertia entry of $a$ by a local change of origin as in \Cref{rmk:matrices}. For $i\in I$ this leaves the Frobenius entry $2^{m-1}\Pi_{m,i}(a)$.

The local cup product suggests the weights. For binary characters $\psi,\psi'$ at a place $v$ with $\psi$ unramified, applying Koymans-Pagano-Shusterman \cite[Lemma~6.8]{KPS} to the cocycle $(g,h)\mapsto\psi(g)\psi'(h)$ gives, in $\F_2$,
\begin{equation}\label{eq:binary-invariant}
\operatorname{inv}_v(\psi\cup\psi')=\psi(\Frob_v)\psi'(\sigma_v).
\end{equation}
Thus the inertia values of a second global cocycle supply the weights for the Frobenius entries of the first.

We fix conventions for the cup products used here and in \Cref{rmk:symmetry}. Multiplication of coefficients has target $A_m(1):=A_m\otimes_{\Z/2^m\Z}\mu_{2^m}$, since $\rho_x^2$ is the cyclotomic character by \eqref{eq:multiplier-square}. We use compatible primitive roots of unity to write the product in coordinates. The local invariant $\operatorname{inv}_v$ takes values in $A_m$. It is obtained from the usual invariant with values in $\frac{1}{2^m}\Z/\Z$ by identifying $1/2^m$ with $1$ and extending scalars. In particular, reducing coefficients from $A_{m+1}$ to $A_m$ reduces the invariant modulo $2^m$.

For the local calculation we need a copy of $k$ inside $A_m$ on which $\rho_x$ acts trivially. Set $\delta:=1$ for $q\equiv1\pmod4$ and $\delta:=\varpi$ for $q\equiv3\pmod4$. Multiplication by $2^{m-1}\delta$ induces an isomorphism
\begin{equation}\label{eq:residue-embedding}
\jmath_m:k\longrightarrow A_m[\mathfrak m]:=\{y\in A_m\mid\mathfrak m y=0\},\qquad \red(a)\longmapsto 2^{m-1}\delta a.
\end{equation}
Indeed, this subgroup is $2^{m-1}A_m$ if $2\OO=\mathfrak m$ and $2^{m-1}\varpi A_m$ if $2\OO=\mathfrak m^2$. In either case multiplication on it factors through $k$. In particular, $\rho_x$ acts trivially since $\red(\rho_x)=1$.

\begin{prop}\label[prop]{prop:artin}
For $u,v\in W_m(x)$ choose $z\in Z_m(x)$ realizing $u$ in \eqref{eq:W}. The formula
\begin{equation}\label{eq:artin}
\Art_{m,x}(u,v):=\beta\biggl(\sum_{i\in I}v_i\Pi_{m,i}(z)\biggr)
\end{equation}
is independent of $z$ and defines an $\F_2$-bilinear pairing. It vanishes whenever $u\in W_{m+1}(x)$.
\end{prop}

\begin{proof}
Let $a$ be the difference of two choices for $u$, and let $z'$ realize $v$. By \eqref{eq:change-obstruction} it suffices to show that
\begin{equation}\label{eq:artin-independence}
\red\biggl(\sum_{i\in I}v_i\Pi_{m,i}(a)\biggr)=0,
\end{equation}
since $\beta$ factors through $k$. We first modify $a$ separately at each branch prime to make its local class unramified.

Since $a(\sigma_i)\in2A_m$, choose $b_i\in A_m$ with $2b_i=a(\sigma_i)$. Adding the coboundary $g\mapsto(\rho_x(g)-1)b_i$ of \Cref{rmk:matrices} to $a$ on the decomposition group at $x_i$ preserves its cohomology class. On $\sigma_i$ this adds $-2b_i$, so the new cocycle vanishes on inertia. Its Frobenius value is
\begin{equation}\label{eq:urvalue}
a_i^{\rm ur}:=a(\Frob_i)+(\rho_x(\Frob_i)-1)b_i,\qquad 2a_i^{\rm ur}=0,
\end{equation}
where the last equality is \eqref{eq:tame} for $a$. For $i\in I$, substituting $2b_i=a(\sigma_i)$ gives
\begin{equation}\label{eq:ur-ob}
a_i^{\rm ur}=a(\Frob_i)+c_i(x)a(\sigma_i)=2^{m-1}\Pi_{m,i}(a)\qquad\text{in }A_m.
\end{equation}

By \eqref{eq:urvalue}, $\delta a_i^{\rm ur}\in A_m[\mathfrak m]$. The factor $\delta$ matters when $q\equiv3\pmod4$. In this case $A_m[2]$ is a copy of the dual numbers, and an odd-degree Frobenius acts on it by $1+\epsilon$. Multiplication by $\varpi$ kills the $\epsilon$-component and puts the remaining component in the image of $\jmath_m$.

We now apply global reciprocity. The cup product of the two cocycles $\delta a$ and $z'$ is represented by the function
$$
(g,h)\longmapsto \delta a(g)\rho_x(g)z'(h).
$$
Brauer reciprocity, as in Neukirch-Schmidt-Wingberg \cite[Theorem~8.1.17]{NSW}, gives
\begin{equation}\label{eq:brauer}
\sum_{v\in\Omega_F}\operatorname{inv}_v\bigl((\delta a)\cup z'\bigr)=0.
\end{equation}
At $Q$ the local class is zero by normalization. Away from the branch divisor both cocycles and the action are unramified, so the class comes from the unramified quotient. Its second cohomology vanishes since this quotient is procyclic of $2$-cohomological dimension one.

At $x_i$ we may compute with the unramified representative for the first factor. It takes values in $A_m[\mathfrak m]$, since it is unramified and its Frobenius value belongs to this subgroup. In the cup product only the character $\red(z')$ remains in the second factor. Applying \eqref{eq:binary-invariant} in binary components and extending by bilinearity gives
$$
\operatorname{inv}_{x_i}\bigl((\delta a)\cup z'\bigr)=\delta a_i^{\rm ur}\red(z'(\sigma_i))=\delta a_i^{\rm ur}\red(v_i).
$$
In our normalization the inclusion $\mu_2\hookrightarrow\mu_{2^m}$ sends the invariant $1\bmod 2$ to $2^{m-1}\bmod 2^m$, as in \eqref{eq:residue-embedding}. For $i\in J$ we have $v_i\in(\epsilon)$ by \eqref{eq:odd-inertia} applied to $z'$, so $\red(v_i)=0$ regardless of the choice of $b_i$. This accounts for the omission of $J$ from \eqref{eq:artin}. For $i\in I$ we use \eqref{eq:ur-ob}. Thus
\begin{equation}\label{eq:local-inv}
\operatorname{inv}_{x_i}\bigl((\delta a)\cup z'\bigr)=
\begin{cases}
\jmath_m\bigl(\red(v_i\Pi_{m,i}(a))\bigr)& i\in I,\\
0 & i\in J.
\end{cases}
\end{equation}
Combining \eqref{eq:brauer} and \eqref{eq:local-inv} gives
$$
0=\sum_{i\in I}\jmath_m\bigl(\red(v_i\Pi_{m,i}(a))\bigr)=\jmath_m\biggl(\red\biggl(\sum_{i\in I}v_i\Pi_{m,i}(a)\biggr)\biggr).
$$
Injectivity of $\jmath_m$ proves \eqref{eq:artin-independence}, so \eqref{eq:artin} is well defined. Adding realizing cocycles proves bilinearity. Finally, if $u\in W_{m+1}(x)$, we are free to compute the pairing using the reduction of a lift to level $m+1$. In this choice every local obstruction is zero by \eqref{eq:lift-obstruction}.
\end{proof}

Thus $W_{m+1}(x)$ lies in the left kernel of $\Art_{m,x}$. If a candidate pair $u,v\in W_m(x)$ satisfies $\Art_{m,x}(u,v)\ne0$, it cannot be the pair supplied by a central zero in \Cref{prop:two}. We can therefore discard the pair using a single value of the pairing, without characterizing its full kernel.

\begin{rmk}[Symmetry of the Artin pairing]\label[rmk]{rmk:symmetry}
For every $m\ge1$ and every $u,v\in W_m(x)$ we have
$$
\Art_{m,x}(u,v)=\Art_{m,x}(v,u).
$$
We do not use this symmetry in the counting argument. We give the verification since the primes in $J$ require an extra step compared with Koymans-Pagano-Shusterman \cite[Theorem~3.3 and Propositions~3.5 and~3.6]{KPS}.

Choose $z,z'\in Z_m(x)$ realizing $u,v$. We apply global reciprocity to $(\delta z)\cup z'$. At $Q$ both cocycles vanish, and outside $D_x$ both are unramified. For $j\in J$ we have $\delta=\varpi$ and $\rho_x(\Frob_j)-1\equiv\varpi\pmod{\varpi^2}$, since $\deg x_j$ is odd. In particular
$$
b_j:=\frac{\varpi}{\rho_x(\Frob_j)-1}z(\Frob_j)\in A_m
$$
is well defined, with the quotient taken in $\OO$ before reduction. By \eqref{eq:tame},
$$
(\rho_x(\Frob_j)-1)b_j=\varpi z(\Frob_j),\qquad (\rho_x(\sigma_j)-1)b_j=-2b_j=\varpi z(\sigma_j).
$$
Thus $\delta z$ is a coboundary on the decomposition group at $x_j$, since these elements generate its pro-$2$ quotient. This local contribution is zero.

For $i\in I$ the multiplier is one modulo two on the whole decomposition group. Hence $e_i(g):=(1-\rho_x(g))/2$ is an integral local cocycle with $e_i(\sigma_i)=1$ and $e_i(\Frob_i)=-c_i(x)$. Reducing $e_i$ modulo $2^m$, we can write locally
\begin{align*}
\begin{split}
z&=z(\sigma_i)e_i+z_i^{\rm ur},\qquad z_i^{\rm ur}(\Frob_i)=2^{m-1}\Pi_{m,i}(z),\\
z'&=z'(\sigma_i)e_i+{z'}_i^{\rm ur},\qquad {z'}_i^{\rm ur}(\Frob_i)=2^{m-1}\Pi_{m,i}(z').
\end{split}
\end{align*}
The remainders vanish on inertia, so their cup product is zero. The class of $e_i\cup e_i$ is also zero. Indeed, compute it first modulo $2^{m+1}$. By graded commutativity, twice this class is zero. Hence its local invariant belongs to $A_{m+1}[2]=2^m A_{m+1}$. The invariant map commutes with reduction to $A_m$ under our normalization. Since $e_i$ lifts integrally, the invariant at level $m$ is therefore zero.

Only the two mixed terms remain. After multiplication by $\delta$ the unramified factors take values in $A_m[\mathfrak m]$. Applying \eqref{eq:binary-invariant} to an unramified character and $\red(e_i)$, whose inertia value is one, gives
\begin{equation}\label{eq:symmetric-invariant}
\operatorname{inv}_{x_i}\bigl((\delta z)\cup z'\bigr)=\jmath_m\bigl(\red(v_i\Pi_{m,i}(z)+u_i\Pi_{m,i}(z'))\bigr).
\end{equation}
The sign from reversing the two factors has no effect on a class killed by two. Summing \eqref{eq:symmetric-invariant} and using reciprocity and injectivity of $\jmath_m$ gives
$$
\red\biggl(\sum_{i\in I}v_i\Pi_{m,i}(z)\biggr)=\red\biggl(\sum_{i\in I}u_i\Pi_{m,i}(z')\biggr).
$$
Since $\beta$ factors through $k$, this proves the symmetry in \eqref{eq:artin}.
\end{rmk}

\begin{rmk}[Comparison with the lifting spaces of Koymans-Pagano-Shusterman]\label[rmk]{rmk:kps}
For this comparison only, take $F=\F_q(T)$, $q\equiv1\pmod8$ and $D=\prod_{i=1}^r x_i$ monic and squarefree of odd degree, with the $x_i$ monic irreducible. Use $Q=\infty$ in \eqref{eq:W} and put $\chi_x:=\chi_D$. Write $\lambda=hq_0$ with $h\in\{1,-1\}$. In the notation of Koymans-Pagano-Shusterman \cite[Section~2.3, Proposition~2.9 and Definitions~7.7 and~9.5]{KPS}, the correspondence is
\begin{align*}
\begin{split}
\OO(\rho_x)&=T_h(\chi_x),\qquad A_m(\rho_x)\simeq N_h(\chi_x)[2^m],\\
W_m(x)&=W^{(h)}_{m-1}(x),\qquad \Art_{m,x}(u,v)=\Art^{(h)}_{x,m}(u,v).
\end{split}
\end{align*}
We index $W_m(x)$ by the modulus $2^m$ of the realizing cocycle. Their index counts the number of lifts starting from a quadratic character.

Indeed, the coefficient isomorphism sends $a\bmod 2^m$ to $2^{-m}a\bmod\Z_2$. Under this isomorphism $Z_m(x)$ consists of the elements of $B_h(\chi_x)[2^m]$ vanishing on $D_\infty$. At level one, triviality at infinity means that the product of the selected monic factors has even degree and the constant twist is trivial. Thus
$$
W_1(x)=\biggl\{w\in\F_2^r\ \biggm|\ \sum_{i=1}^r w_i\deg x_i\equiv0\pmod2\biggr\}=W^{(h)}_0,\qquad f_x(w):=\sum_{i=1}^r w_i\chi_{x_i}.
$$
Here $f_x(w)$ is their quadratic character attached to the vector $w$. It is the unique character with these finite inertia values that is trivial at infinity, since the only nontrivial everywhere unramified character is $\chi_{\varepsilon_{\F_q}}$.

For $m\ge2$, membership in $W^{(h)}_{m-1}(x)$ means that $f_x(w)$ lies in $C^{(h)}_{m-1}(\chi_x)^\circ$, so it has a lift in $B_h(\chi_x)[2^m]$. Write $z$ for this lift in $A_m$-coordinates. Since $z(\sigma_\infty)$ is even, a change of origin as in \Cref{rmk:matrices} kills this entry without changing $\bar z$. By \eqref{eq:tame} the new Frobenius entry at infinity belongs to $2^{m-1}A_m$. If it is nonzero, adding $2^{m-1}\chi_{\varepsilon_{\F_q}}$ kills it by \eqref{eq:constant-twist} and still preserves $\bar z$. This gives a normalized lift. Conversely, every normalized lift reduces to $f_x(w)$, proving the equality of the spaces.

Under the same coefficient isomorphism, $\Pi_{m,i}(z)$ is their $\Pi_{x_i}(2^{-m}z)$, with the identification $\frac12\Z_2/\Z_2\simeq\F_2$. The map $\mathrm{Sym}(\chi_x)$ of Koymans-Pagano-Shusterman \cite[Remark~3.2 and Theorem~3.3]{KPS} sends $f_x(v)$ to the vector of finite inertia values $v$ with a zero at infinity. Thus the dot product defining their pairing is exactly \eqref{eq:artin}. For general $F$ we use only the implication in \Cref{prop:artin} and make no assertion that the kernel equals the next lifting space.
\end{rmk}

\section{Counting pairs and iterating the lifting test}\label{sec:reduction}

We prove \Cref{thm:main} from two estimates. At the first lift we control the expected number of generic pairs and the probability that an independent nongeneric pair occurs. At higher levels we fix a generic pair and average its Artin pairing sign with all the lifting conditions imposed. This gives a recurrence for the expected number of pairs that survive.

\subsection{The two estimates}

Throughout this section, we work on a fixed grid $\mathcal X=\prod_{i=1}^r\mathcal X_i$ as in \Cref{subsec:grid}. Recall that the small primes are fixed on the grid, while each large prime varies independently over primes of its prescribed degree and divisor class.

We call an index $i\in[r]$ \emph{large} if $\deg x_i>N$, where $N=\lfloor n^{1/100}\rfloor$ as in \eqref{eq:cutoffs}. Recall from \eqref{eq:even-indices} that $I=[r]$ when $q\equiv1\pmod4$, whereas $I$ consists of the even-degree indices when $q\equiv3\pmod4$. Let $L:=\{i\in I\mid \deg x_i>N\}$. By \Cref{def:typical}, at least $(0.30-0.05)\log n$ branch primes are both large and of even degree. All these primes contribute indices to $L$, since $Q$ has odd degree. In particular, we have
\begin{equation}\label{eq:lengths}
|L|\ge0.24\log n,\qquad |I\setminus L|\le0.05\log n,\qquad r\le4\log n.
\end{equation}
The set $L$ will be used twice. Its size gives enough random matrix entries at the first lift and enough independently varying primes to obtain cancellation at later lifts.

The spaces in \eqref{eq:nested-spaces} all consist of vectors in $A^r$. On each grid, \Cref{prop:two} gives
$$
\{L(1/2,\chi_x)=0\}\subseteq\{W_M(x)\text{ contains an independent pair}\}.
$$
We count ordered pairs. For example, if $A=\F_2$ and $\dim W_M(x)=d$, the number of independent pairs is $(2^d-1)(2^d-2)$, since the second vector must lie outside the span of the first.

We say that $(u,v)\in A^r\times A^r$ is \emph{generic} if
\begin{equation}\label{eq:generic-rows}
\#\{i\in L\mid (u_i,v_i)=(a,b)\}\ge M\qquad\text{for every }(a,b)\in A^2,
\end{equation}
where $M=\lfloor(\log n)/1000\rfloor$ as in \eqref{eq:cutoffs}. For example, when $A=\F_2$, each of the four row types $(0,0)$, $(0,1)$, $(1,0)$ and $(1,1)$ must occur at least $M$ times on the coordinates in $L$. Since the rows $(1,0)$ and $(0,1)$ occur, every generic pair is independent.

Koymans-Pagano-Shusterman \cite[Definition~9.6]{KPS} impose a genericity condition on one vector to study a diagonal pairing. Here we need primes with prescribed entries in both vectors, so we impose genericity on the ordered pair. The single condition \eqref{eq:generic-rows} lets us choose the coordinates in \eqref{eq:chosen} at every level $2\le m\le M$. After relabeling, the required submatrix is
$$
\begin{pmatrix}u_1&\cdots&u_{m-1}&u_m&u_{m+1}\\v_1&\cdots&v_{m-1}&v_m&v_{m+1}\end{pmatrix}
=\begin{pmatrix}0&\cdots&0&1&0\\0&\cdots&0&0&1\end{pmatrix}.
$$ In the ramified coefficient case we require $(0,0)$ in $A^2$ itself, since vanishing after reduction to $k^2$ would not give the divisibility needed in \Cref{sec:differences}. Note also that genericity depends only on the pair and the grid, not on the particular choice of $x\in\mathcal X$.

When $q\equiv3\pmod4$, we augment the grid measure by a choice of a prime of $F'$ above each large even-degree prime. More precisely, for every candidate prime in such a coordinate, we fix in advance two systems of local choices, one inducing each of the two primes over it in $F'$. One independent fair bit per coordinate selects the system throughout that coordinate. We call this collection of choices an \emph{orientation}. At small even-degree primes, we fix either choice. Write $\P_*,\E_*$ for probability and expectation including orientations. When $q\equiv1\pmod4$, these are simply probability and expectation on $\mathcal X$.

For $q\equiv3\pmod4$ write $\theta\in\{0,1\}^L$ for an orientation. For each $i\in L$ the selected prime $P_i$ above $x_i$ is uniform among the $2|\mathcal X_i|$ possibilities. For any function $f$ of the grid point and the orientation,
\begin{equation}\label{eq:orientation-average}
\E_* f=\frac{1}{2^{|L|}}\sum_{\theta\in\{0,1\}^L}\frac{1}{|\mathcal X|}\sum_{x\in\mathcal X}f(x,\theta).
\end{equation}
In each inner sum the same bit selects the prime above every candidate in a given coordinate. The inertia vectors can depend on $\theta$, whereas $L(1/2,\chi_x)$ depends only on $x$.

\begin{prop}[The first lift]\label[prop]{prop:initial}
Uniformly on the grids of \Cref{subsec:grid},
\begin{align}
\P_*\bigl(W_2(x)\text{ contains an independent nongeneric pair}\bigr)&\ll_F n^{-1/600},\label{eq:badpair}\\
\E_*\#\{(u,v)\in W_2(x)^2\mid (u,v)\text{ is generic}\}&\ll_F 1.\label{eq:goodpairs}
\end{align}
\end{prop}

The two bounds enter the iteration in different ways. By \eqref{eq:nested-spaces}, for $m\ge2$ we have
$$
\{W_m(x)\text{ contains an independent nongeneric pair}\} \subseteq\{W_2(x)\text{ contains such a pair}\}.
$$
We therefore pay the exceptional probability in \eqref{eq:badpair} only once. For generic pairs, expanding the count in \eqref{eq:goodpairs} gives
$$
\sum_{(u,v)\ {\rm generic}}\P_*(u,v\in W_2(x))\ll_F1.
$$
Our next estimate controls how fast this sum decreases when we replace $W_2(x)$ by $W_m(x)$.

To estimate the number of pairs at higher precision, recall from \Cref{prop:artin} that for $u,v\in W_m(x)$ the Artin pairing
$$
\Art_{m,x}(u,v)=\beta\left(\sum_{i\in I}v_i\Pi_{m,i}(z)\right)\in\F_2
$$
is independent of the choice of the cocycle $z$ realizing $u$. Moreover, if $u\in W_{m+1}(x)$, then $\Art_{m,x}(u,v)=0$ for every $v\in W_m(x)$. In particular, a nonzero value of the pairing prevents the pair from surviving to level $m+1$. We use only this implication.

For a fixed generic pair and $2\le m\le M$, define the real function
\begin{equation}\label{eq:sign}
g_m(x;u,v):=
\begin{cases}
(-1)^{\Art_{m,x}(u,v)} & u,v\in W_m(x),\\
0 & \text{otherwise}.
\end{cases}
\end{equation}
This is the two-variable analogue of the function $g(x)$ defined by Koymans-Pagano-Shusterman \cite[Definition~9.6 and Theorem~9.7]{KPS} for a diagonal pairing. Fix an orientation. The only randomness now comes from the uniform choice of $x\in\mathcal X$. Among the grid points $x$ for which $u,v\in W_m(x)$, we distinguish two cases according to whether $\Art_{m,x}(u,v)$ is zero or one. By \Cref{prop:artin}, only grid points in the first case can satisfy $u,v\in W_{m+1}(x)$. We therefore wish to compare the sizes of these two sets. By definition,
\begin{align}\label{eq:sign-imbalance}
\begin{split}
\E_{x\in\mathcal X}g_m(x;u,v)
&=\P\bigl(u,v\in W_m(x),\ \Art_{m,x}(u,v)=0\bigr)\\
&\quad-\P\bigl(u,v\in W_m(x),\ \Art_{m,x}(u,v)=1\bigr).
\end{split}
\end{align}
The denominator in \eqref{eq:sign-imbalance} is $|\mathcal X|$. To see the distinction from a conditional estimate, suppose that $\P(u,v\in W_m(x))>0$. For the same fixed orientation,
$$
\P\bigl(\Art_{m,x}(u,v)=0\mid u,v\in W_m(x)\bigr)-\frac12=\frac{\E_{x\in\mathcal X}g_m(x;u,v)}{2\P(u,v\in W_m(x))}.
$$
The denominator on the right can be very small for a prescribed pair. We will sum an absolute error over all generic pairs, so it suffices to estimate the numerator.

\Needspace{3\baselineskip}
\begin{prop}[Cancellation at higher precision]\label[prop]{prop:cancellation}
For every grid, every fixed orientation, every generic pair and $2\le m\le M$, we have
$$
\bigl|\E_{x\in\mathcal X}g_m(x;u,v)\bigr|\le \exp(-n^{1/200})
$$
for all sufficiently large $n$ depending only on $F$.
\end{prop}

The estimate in \Cref{prop:cancellation} is useful even for pairs whose probability of lifting is comparable to the error term. In that case it may give no information on the conditional distribution of the sign. Such pairs make a negligible total contribution, since there are at most $16^r$ candidates. For every pair the same absolute error suffices in the following recurrence.

\begin{proof}[Proof of \Cref{thm:main}, assuming \Cref{prop:initial} and \Cref{prop:cancellation}]
Fix a grid and a generic pair $(u,v)\in A^r\times A^r$. For $m\ge2$ put $p_m(u,v):=\P_*(u,v\in W_m(x))$. By \Cref{prop:artin} and \eqref{eq:sign},
$$
\ind_{\{u,v\in W_{m+1}(x)\}}\le\ind_{\{g_m(x;u,v)=1\}}=\frac{\ind_{\{u,v\in W_m(x)\}}+g_m(x;u,v)}{2}.
$$
Indeed, when both vectors lift to level $m$, the numerator on the right is two or zero according to the sign. When either vector fails to lift, both terms in the numerator vanish. Taking expectations gives
\begin{equation}\label{eq:recursion-before-cancellation}
p_{m+1}(u,v)\le\frac12p_m(u,v)+\frac12\E_*g_m(x;u,v).
\end{equation}
For $q\equiv3\pmod4$, \eqref{eq:orientation-average} and \Cref{prop:cancellation} give
$$
\bigl|\E_*g_m(x;u,v)\bigr| \le\frac{1}{2^{|L|}}\sum_{\theta\in\{0,1\}^L} \bigl|\E_*\bigl[g_m(x;u,v)\mid\text{orientation}=\theta\bigr]\bigr| \le\exp(-n^{1/200}),
$$
where each conditional expectation is an average over the original grid. For $q\equiv1\pmod4$ the same bound follows directly from \Cref{prop:cancellation}. Substitution in \eqref{eq:recursion-before-cancellation} gives
\begin{equation}\label{eq:recursion}
p_{m+1}(u,v)\le\frac12p_m(u,v)+\frac12\exp(-n^{1/200})
\end{equation}
for every $2\le m<M$.

The factor $1/2$ comes from the cancellation between the two possible values of the Artin pairing among the choices at which the pair survives to level $m$. Vanishing is only a necessary condition for a further lift, which accounts for the inequality in \eqref{eq:recursion}.

We now pass from the survival probability of a prescribed pair to the expected number of all surviving generic pairs. For $2\le m\le M$, define
$$
Y_m(x):=\#\{(u,v)\in W_m(x)^2\mid (u,v)\text{ is generic}\}.
$$
Since genericity is independent of the choice of $x$, we may write
$$
Y_m(x)=\sum_{(u,v)\ {\rm generic}}\ind_{\{u,v\in W_m(x)\}},
$$
where the sum is over the generic pairs in $A^r\times A^r$. By linearity of expectation,
\begin{equation}\label{eq:expected-pairs}
\E_*Y_m(x)=\sum_{(u,v)\ {\rm generic}}p_m(u,v).
\end{equation}
In particular, \eqref{eq:goodpairs} gives
\begin{equation}\label{eq:initial-expected-pairs}
\E_*Y_2(x)\ll_F 1.
\end{equation}

There are at most $|A|^{2r}\le16^r$ pairs. Summing \eqref{eq:recursion} over the generic pairs and using \eqref{eq:expected-pairs} gives
\begin{equation}\label{eq:expected-pairs-recursion}
\E_*Y_{m+1}(x)\le\frac12\E_*Y_m(x)+\frac12 16^r\exp(-n^{1/200}).
\end{equation}

Iterating \eqref{eq:expected-pairs-recursion} from level two gives
$$
\E_*Y_M(x)\le 2^{2-M}\E_*Y_2(x)+\biggl(\sum_{j=1}^{M-2}2^{-j}\biggr)16^r\exp(-n^{1/200}).
$$
Each step multiplies the preceding bound by $1/2$, so the accumulated errors form a geometric sum. The iteration requires no independence between levels. Using \eqref{eq:initial-expected-pairs} and $\sum_{j\ge1}2^{-j}=1$, we obtain
\begin{equation}\label{eq:final-expected-pairs}
\E_*Y_M(x)\ll_F 2^{-M}+16^r\exp(-n^{1/200}).
\end{equation}

We estimate the two terms on the right separately. By the choice of $M$ in \eqref{eq:cutoffs},
$$
2^{-M}\le 2\exp\left(-\frac{\log2}{1000}\log n\right)=2n^{-(\log2)/1000}.
$$
Since $(\log2)/1000>1/2000$, this term is $O(n^{-1/2000})$. On the other hand, by \eqref{eq:lengths}, we have $r\le4\log n$ and hence
$$
16^r\exp(-n^{1/200})\le n^{4\log16}\exp(-n^{1/200}).
$$
Thus the number of possible pairs grows at most polynomially in $n$, whereas the cancellation error decays faster than every negative power of $n$. In particular, the second term in \eqref{eq:final-expected-pairs} is negligible. We conclude that
\begin{equation}\label{eq:high-pairs}
\E_*Y_M(x)\ll_F n^{-1/2000}.
\end{equation}
Since $Y_M(x)$ is a nonnegative integer-valued random variable, Markov's inequality gives
\begin{equation}\label{eq:high-generic-pair}
\P_*\bigl(W_M(x)\text{ contains a generic pair}\bigr)=\P_*(Y_M(x)\ge1)\le\E_*Y_M(x).
\end{equation}

It remains to relate this estimate to central vanishing. By \Cref{prop:two}, a central zero gives an independent pair in $W_M(x)$ for every orientation. If this pair is generic, then $Y_M(x)\ge1$. Otherwise, since $W_M(x)\subseteq W_2(x)$, the space $W_2(x)$ contains an independent nongeneric pair. Consequently,
\begin{align*}
\begin{split}
\P_*\bigl(L(1/2,\chi_x)=0\bigr)
&\le\P_*\bigl(W_2(x)\text{ contains an independent nongeneric pair}\bigr)+\P_*(Y_M(x)\ge1)\\
&\ll_F n^{-1/600}+n^{-1/2000}\\
&\ll_F n^{-1/2000},
\end{split}
\end{align*}
where we used \eqref{eq:badpair}, \eqref{eq:high-pairs} and \eqref{eq:high-generic-pair}. Since the event of central vanishing is independent of the orientation, this proves
\begin{equation}\label{eq:grid-nonvanishing}
\frac{\#\{x\in\mathcal X\mid L(1/2,\chi_x)=0\}}{|\mathcal X|}\ll_F n^{-1/2000}.
\end{equation}

Finally, \Cref{subsec:grid} partitions the characters with typical conductor into disjoint grids. Summing \eqref{eq:grid-nonvanishing} with weight $|\mathcal X|$ gives
\begin{align}\label{eq:typical-weighted-sum}
\begin{split}
\sum_{\mathcal X}\#\{x\in\mathcal X\mid L(1/2,\chi_x)=0\}
&\ll_F n^{-1/2000}\sum_{\mathcal X}|\mathcal X|\\
&\le n^{-1/2000}|\mathcal X_F(n)|.
\end{split}
\end{align}
For the remaining characters we use \Cref{lem:discard} and the fiber size in \Cref{prop:family}. For all sufficiently large even $n$, \eqref{eq:family} gives
\begin{equation}\label{eq:atypical-fraction}
\frac{\#\{\chi\in\mathcal X_F(n)\mid \text{the conductor of }\chi\text{ is not typical}\}}{|\mathcal X_F(n)|} \ll_F\frac{|\mathcal U|q^n n^{-1/200}}{q^n}\ll_F n^{-1/200}.
\end{equation}
Combining \eqref{eq:typical-weighted-sum} and \eqref{eq:atypical-fraction}, we conclude that
$$
\frac{\#\{\chi\in\mathcal X_F(n)\mid L(1/2,\chi)=0\}}{|\mathcal X_F(n)|}\ll_F n^{-1/2000}+n^{-1/200}\ll_F n^{-1/2000}.
$$
Enlarging the implied constant handles the remaining nonempty degrees.
\end{proof}

\subsection{Two elementary counting facts}\label{subsec:counting}

We prepare two counting estimates used in the proof of \Cref{prop:initial}. The first bounds the probability that a random symmetric or alternating matrix acts in a prescribed way on several fixed vectors. The second bounds the fraction of pairs that fail the genericity condition. In the first estimate the vectors are fixed and the matrix is random. In the second the vectors themselves are chosen uniformly, with no lifting conditions imposed.

To see where the two symmetry types enter, we write the first lifting equations in binary components. Let $R$ be the matrix of quadratic residue symbols in \eqref{eq:R} or \eqref{eq:evenmatrix}, and let $D_{\rm par}:=\diag(\deg x_i\bmod2)$. For $q\equiv1\pmod8$ we put the equations for $u$ and $v$ together. In the other two cases we write the equations for each $w\in\{u,v\}$ separately, using the basis of $A$ in \Cref{subsec:coefficients}. For $q\equiv5\pmod8$ write $w=b+\omega c$. For $q\equiv3,7\pmod8$ write $w_I=a+\epsilon b$ and $w_J=\epsilon t$, where $J:=[r]\setminus I$. Here $R'$ is the matrix of conjugate symbols in \eqref{eq:conj}. We leave the contribution $Bt$ of the odd-degree primes on the right, with $B$ as in \eqref{eq:evenmatrix}, and put the equation for $Rb$ first to display the symmetry.

The table gives the coefficient matrices in \eqref{eq:first-trivial}, \eqref{eq:F4} and \eqref{eq:dual-system}. For the random part we restrict each block to $L\times L$ and omit fixed translations in the independent model. Write $Z$ for a uniform symmetric binary matrix on $L$ and $Z'$ for an independent uniform alternating binary matrix on $L$.
$$
\setlength{\arraycolsep}{4pt}
\begin{array}{@{}c c c c c@{}}
\toprule
q\bmod8 & \text{Input} & \text{Coefficient matrix} & \text{Random part on }L & \text{Symmetry}\\
\midrule
1 & \begin{pmatrix}u\\v\end{pmatrix} & \begin{pmatrix}R+\overline{(\lambda-1)/2}\,D_{\rm par}&0\\0&R+\overline{(\lambda-1)/2}\,D_{\rm par}\end{pmatrix} & \begin{pmatrix}Z&0\\0&Z\end{pmatrix} & \text{symmetric}\\
\addlinespace[5pt]
5 & \begin{pmatrix}b\\c\end{pmatrix} & \begin{pmatrix}R&D_{\rm par}\\D_{\rm par}&R+D_{\rm par}\end{pmatrix} & \begin{pmatrix}Z&0\\0&Z\end{pmatrix} & \text{symmetric}\\
\addlinespace[5pt]
3,7 & \begin{pmatrix}a\\b\end{pmatrix} & \begin{pmatrix}R'&R\\R&0\end{pmatrix} & \begin{pmatrix}Z'&Z\\Z&0\end{pmatrix} & \text{alternating}\\
\bottomrule
\end{array}
$$
The last column refers to the entire random part. In the last row this matrix is symmetric with zero diagonal, hence alternating over $\F_2$. In each case both copies of $Z$ are the same matrix. Thus for $q\equiv5\pmod8$ we prescribe the action of one symmetric matrix on four binary columns. For $q\equiv3,7\pmod8$ we first prescribe the action of $Z$ on the two $a$-columns, then fix $Z$ and prescribe the action of $Z'$ on those same columns.

To obtain the random blocks, we use the independent models of \Cref{lem:law-R} and \Cref{lem:law-dual} and fix the entries between large and small indices. In the last row we also fix the odd-degree primes, the labels in \eqref{eq:dual-label} and the matrix $B$ in \eqref{eq:evenmatrix}. Reciprocity fixes the sum of opposite entries by \eqref{eq:reciprocity} and \eqref{eq:conj-recip}. The symbols $\chi_Q(\Frob_i)$ for $i\in L$ leave the diagonal of $R_{L,L}$ free, whereas \Cref{lem:normtrace} fixes the diagonal of $R'_{L,L}$. Thus $Z'$ has zero diagonal even when $R'_{L,L}$ does not.

We view the rows $U_i$ of a binary matrix $U$ with $d$ columns as points in $\F_2^d$. The rows indexed by $L$ span $\F_2^d$ \emph{affinely} if their pairwise differences span $\F_2^d$. This implies that for any fixed $b\in\F_2^d$ we have
\begin{equation}\label{eq:affine-span}
\langle U_i-U_j\mid i,j\in L\rangle=\F_2^d \quad\Longrightarrow\quad \langle U_i-b\mid i\in L\rangle=\F_2^d.
\end{equation}
Indeed, $U_i-U_j=(U_i-b)-(U_j-b)$. Conversely, if the differences fail to span, a nonzero linear form annihilating them is constant on $L$, and taking $b$ to be any row on $L$ makes the second span proper.

\begin{lemma}\label[lemma]{lem:linear}
Let $U$ be a fixed $\ell$ by $d$ binary matrix of rank $d$. For a uniform symmetric $\ell$ by $\ell$ binary matrix $Z$ and a prescribed matrix $V$,
$$
\P(ZU=V)\le 2^{-d\ell+\binom d2}.
$$
For a uniform alternating matrix the corresponding bound is $2^{-d\ell+\binom{d+1}2}$. Both bounds hold after adding a fixed matrix to $Z$.
\end{lemma}

\begin{proof}
We may absorb the product of the fixed matrix with $U$ into $V$. It therefore suffices to consider the uniform symmetric and alternating matrix spaces themselves.

Since $U$ has rank $d$, we can extend its columns to an invertible $\ell$ by $\ell$ matrix $T$. The map $Z\mapsto T^{\mathsf t}ZT$ is a bijection on the space of symmetric matrices. It is also a bijection on the space of alternating matrices, by the characterization $y^{\mathsf t}Zy=0$ for every $y\in\F_2^\ell$, valid also in characteristic two. Consequently, $T^{\mathsf t}ZT$ is uniform on the same matrix space as $Z$.

Write $T=(U\ \ U')$. The first $d$ columns of $T^{\mathsf t}ZT$ are $T^{\mathsf t}ZU$. Since $T$ is invertible, we have the block description
\begin{equation}\label{eq:prescribed-block}
ZU=V\quad\Longleftrightarrow\quad
T^{\mathsf t}ZT=\begin{pmatrix}U^{\mathsf t}V&V^{\mathsf t}U'\\ (U')^{\mathsf t}V& *\end{pmatrix}.
\end{equation}
The lower right block is unrestricted within the given matrix space. The upper left block $U^{\mathsf t}V$ must be symmetric in the first case and alternating in the second. If it fails this test the probability is zero.

Otherwise the lower left block in \eqref{eq:prescribed-block} fixes $(\ell-d)d$ independent bits. Counting the independent entries of the upper left block as well gives
\begin{align*}
\begin{split}
\text{symmetric}\qquad &(\ell-d)d+\binom{d+1}{2}=d\ell-\binom d2,\\
\text{alternating}\qquad &(\ell-d)d+\binom d2=d\ell-\binom{d+1}{2}.
\end{split}
\end{align*}
Each prescribed bit contributes a factor of $1/2$, which gives the two bounds.
\end{proof}

For example, take $U=(u\ \ v)$ of rank two and $V=(a\ \ b)$. For a uniform symmetric matrix we obtain
$$
\P(Zu=a,\ Zv=b)=2^{-2\ell+1}\ind_{\{u^{\mathsf t}b=v^{\mathsf t}a\}}.
$$
For a uniform alternating matrix we additionally need $u^{\mathsf t}a=v^{\mathsf t}b=0$, and the probability for compatible data is $2^{-2\ell+3}$. These are the two factors for the large blocks in \Cref{subsec:dual-count}. The mixed entries there are handled using \eqref{eq:affine-span}.

The next lemma shows that the genericity condition is satisfied by most pairs in the ambient module.

\Needspace{3\baselineskip}
\begin{lemma}\label[lemma]{lem:labels}
Among all pairs of vectors on the coordinates $I$, the fraction failing the genericity condition on $L$ is at most $16\exp(-|L|/128)\ll n^{-1/600}$.
\end{lemma}

\begin{proof}
Choose $(u,v)$ uniformly from $A^I\times A^I$. Then the rows $(u_i,v_i)$ are independent and uniform on $A^2$. For any prescribed value $(a,b)\in A^2$, the number of occurrences of this value on $L$ has the binomial distribution
$$
\#\{i\in L\mid (u_i,v_i)=(a,b)\}\sim\operatorname{Bin}(|L|,|A|^{-2}).
$$
Its mean is $|L|/|A|^2\ge|L|/16$. By \eqref{eq:cutoffs} and \eqref{eq:lengths},
$$
M\le\frac{\log n}{1000}\le\frac{|L|}{32}\le\frac{|L|}{2|A|^2}.
$$
Thus $M$ is at most half the mean of the binomial random variable. The multiplicative Chernoff bound gives
$$
\P\bigl(\#\{i\in L\mid (u_i,v_i)=(a,b)\}<M\bigr)\le\exp\left(-\frac{|L|}{8|A|^2}\right)\le\exp(-|L|/128).
$$
A pair fails the genericity condition if at least one of the values in $A^2$ occurs fewer than $M$ times on $L$. Taking a union bound in \eqref{eq:generic-rows} and using \eqref{eq:lengths}, we obtain
$$
\P\bigl((u,v)\text{ is nongeneric}\bigr)\le |A|^2\exp(-|L|/128)\le16n^{-0.24/128}\ll n^{-1/600}.
$$
\end{proof}

Note that \Cref{lem:labels} alone does not imply \eqref{eq:badpair}. The distribution of a pair satisfying the first lifting equations need not be uniform on the ambient module. To bound the probability that $W_2(x)$ contains an independent nongeneric pair, we must combine the combinatorial estimate in \Cref{lem:labels} with bounds on the probability that prescribed vectors satisfy the lifting equations. Pairs for which these equations impose fewer independent conditions will require separate consideration.

In \Cref{sec:unramified} and \Cref{sec:ramified}, we express the first lifting equations using matrices of quadratic residue symbols. After accounting for the deterministic reciprocity relations, we compare suitable collections of the remaining symbols with independent fair bits. We recall here the elementary Fourier estimate used in this comparison.

For probability measures $\mu,\nu$ on the same finite set $\Omega$, define their \emph{total variation distance} by
\begin{equation}\label{eq:tv}
d_{\mathrm{TV}}(\mu,\nu):=\frac12\sum_{y\in\Omega}|\mu(y)-\nu(y)|=\max_{E\subseteq\Omega}|\mu(E)-\nu(E)|.
\end{equation}
Write $\mathcal L(X)$ for the law of a random vector $X$ and $\mathrm{Unif}(\Omega)$ for the uniform law on $\Omega$. For $X\in\F_2^b$, Fourier inversion gives
$$
\P(X=y)-2^{-b}=2^{-b}\sum_{0\ne t\in\F_2^b}(-1)^{t\cdot y}\E(-1)^{t\cdot X}.
$$
Taking absolute values and summing over $y\in\F_2^b$ gives
\begin{equation}\label{eq:tv-fourier}
d_{\mathrm{TV}}\bigl(\mathcal L(X),\mathrm{Unif}(\F_2^b)\bigr)\le\frac12\sum_{0\ne t\in\F_2^b}\bigl|\E(-1)^{t\cdot X}\bigr|.
\end{equation}
Thus, to compare a collection of binary random variables with independent fair bits, it suffices to estimate the expectation of every nonempty product of the corresponding signs, even when these signs involve many of the same primes.

In our applications, the number of bits satisfies $b=O(r^2)$. If every nontrivial Fourier coefficient is $O_F(n^2q^{-N/2})$, then \eqref{eq:tv-fourier} gives
$$
d_{\mathrm{TV}}\bigl(\mathcal L(X),\mathrm{Unif}(\F_2^b)\bigr)\ll_F 2^b n^2q^{-N/2}\ll_F q^{-N/3}.
$$
Indeed, $b=O((\log n)^2)$ by \eqref{eq:lengths}, whereas $N=\lfloor n^{1/100}\rfloor$ grows faster than every fixed power of $\log n$.

By \eqref{eq:tv}, this error bounds the change in probability of each event defined by the matrix entries. It also controls expected counts. If $Y$ counts pairs satisfying the matrix conditions, then $0\le Y\le16^r$ and
\begin{align*}
\begin{split}
|\E_\mu Y-\E_\nu Y|
&\le\sum_{j=1}^{16^r}\bigl|\mu(Y\ge j)-\nu(Y\ge j)\bigr|\\
&\le16^r d_{\mathrm{TV}}(\mu,\nu).
\end{split}
\end{align*}
For the actual and uniform laws the resulting error is $O_F(16^r q^{-N/3})$, which decays faster than every negative power of $n$ by \eqref{eq:cutoffs} and \eqref{eq:lengths}.

\section{The first lift when the action modulo two is trivial}\label{sec:unramified}

Suppose $q\equiv1\pmod4$. Here $I=[r]$ and $A=k$. Since the action on $A$ is trivial, the reduction modulo two of a cocycle is a character. Its inertia vector and an unramified character determine its values on Frobenius. Equating these values with the ones prescribed by \eqref{eq:first-local} gives a necessary condition for membership in $W_2(x)$. We count solutions of this condition to prove \Cref{prop:initial}.

The matrix of quadratic symbols is binary in both congruence classes of $q$ modulo eight. When $k=\F_2$ we must prescribe its action on two binary columns. When $k=\F_4$ the same matrix acts on four binary columns, and independence over $k$ alone gives no guarantee that the four columns are independent over $\F_2$. This is where the parity of the prime degrees will enter.

\subsection{A residue symbol matrix}
Let $D_{\rm par}:=\diag(\deg x_i\bmod 2)$. For $a\in\mathcal U\otimes_{\F_2}k$ consider the vector $(a(\Frob_i))_{i\in[r]}$. This vector records Frobenius evaluations of an unramified character. It is constant on a grid, by the pairing with the classes $[x_i]$ in \Cref{lem:classes}. Define a binary matrix $R$ by
\begin{equation}\label{eq:R}
R_{ij}:=\chi_{x_j}(\Frob_i)\quad(i\ne j),\qquad R_{ii}:=\sum_{j\ne i}R_{ij}+\chi_Q(\Frob_i)+h_*(\Frob_i).
\end{equation}

\Needspace{4\baselineskip}
\begin{lemma}\label[lemma]{lem:first-trivial}
For every $w\in W_2(x)$ there exists $a\in\mathcal U\otimes_{\F_2}k$ such that
\begin{equation}\label{eq:first-trivial}
(R+\overline{(\lambda-1)/2} D_{\rm par})w=(a(\Frob_i))_{i\in[r]}.
\end{equation}
\end{lemma}

\begin{proof}
Take $z\in Z_2(x)$ realizing $w$. Since $\bar\rho=1$, the reduction $\bar z$ is an additive character. Its inertia value at $Q$ is zero, so applying \eqref{eq:kummer} to each binary component gives
$$
\sum_{j=1}^r w_j[x_j]=0\quad\text{in }H\otimes_{\F_2}k,\qquad \sum_{j=1}^r w_jm_s(x_j)=0\quad(s\in S).
$$
The second equality follows by taking the coefficient of $[s]$ in the first. By \eqref{eq:rep} the auxiliary inertia values therefore cancel in $\sum_jw_j\chi_{x_j}$. This character agrees with $\bar z$ on inertia everywhere, giving
\begin{equation}\label{eq:trivial-character}
\bar z=\sum_{j=1}^r w_j\chi_{x_j}+a,\qquad a\in\mathcal U\otimes_{\F_2}k.
\end{equation}

Since $\lambda-1\in2\OO$, the binomial expansion in \eqref{eq:rho} gives
\begin{align*}
\begin{split}
\rho_x(\Frob_i)&=(1-2\chi_x(\Frob_i))\lambda^{\deg x_i}\\
&\equiv1-2\chi_x(\Frob_i)+(\deg x_i)(\lambda-1)\pmod{4\OO},
\end{split}
\end{align*}
where we represent $\chi_x(\Frob_i)$ by $0$ or $1$. Subtracting one and dividing by two as in \eqref{eq:obstruction} gives
\begin{equation}\label{eq:trivial-multiplier}
\overline{c_i(x)}=\chi_x(\Frob_i)+\overline{(\lambda-1)/2}(\deg x_i\bmod2).
\end{equation}
Now substitute \eqref{eq:trivial-character} and \eqref{eq:trivial-multiplier} into \eqref{eq:first-local}. Expanding $\chi_x$ by \eqref{eq:grid} gives
\begin{align*}
\begin{split}
a(\Frob_i)&=\sum_{j=1}^r w_j\chi_{x_j}(\Frob_i)+w_i\overline{c_i(x)}\\
&=\sum_{j\ne i}(w_j+w_i)R_{ij}+w_i\bigl(\chi_Q(\Frob_i)+h_*(\Frob_i)\bigr)\\
&\quad+\overline{(\lambda-1)/2}(\deg x_i\bmod2)w_i.
\end{split}
\end{align*}
The coefficient of $\chi_{x_i}(\Frob_i)$ is $w_i+w_i=0$. By \eqref{eq:R} the second line is $(Rw)_i$, proving \eqref{eq:first-trivial}.
\end{proof}

The coefficient $w_j+w_i$ explains the row sum in \eqref{eq:R}. For example, over $\F_2$ a symbol between $i$ and $j$ enters this row precisely when the pair of indices straddles the support of $w$. The term involving $Q$ also has this form if we give $Q$ the value zero. We will use only this necessary condition. In particular we may sum over all $O_F(1)$ possible $a$ without conditioning on the value of $\bar z$ at $\Frob_Q$. This leaves the symbols $\chi_Q(\Frob_i)$ available in \eqref{eq:R}.

In the special case of \Cref{rmk:kps}, take the monic representatives of the finite primes. Then $\chi_D=\sum_j\chi_{x_j}$, and the diagonal before the parity correction is determined by zero row sums. The resulting matrix is $\operatorname{R\acute{e}dei}(\chi_D)$ in Koymans-Pagano-Shusterman \cite[Proposition~3.1]{KPS}. Since $\overline{(\lambda-1)/2}$ is zero for $h=1$ and one for $h=-1$, adding the parity correction gives the finite block of their $R^{(h)}(\chi_D)$. In \eqref{eq:R} the terms involving $Q$ and $h_*$ account for the chosen branch prime and unramified twist on our grids.

We compare the free entries with independent fair bits. For a vector $X$ of $b$ bits, the distance in \eqref{eq:tv} takes the form
$$
d_{\mathrm{TV}}\bigl(\mathcal L(X),\mathrm{Unif}(\F_2^b)\bigr)=\frac12\sum_{y\in\F_2^b}\bigl|\P(X=y)-2^{-b}\bigr|.
$$
\begin{lemma}\label[lemma]{lem:law-R}
Let $X\in\F_2^b$ be the vector consisting of one $R_{ij}$ for each unordered pair $\{i,j\}$ of distinct indices meeting $L$, together with $\chi_Q(\Frob_i)$ for $i\in L$. Then
$$
d_{\mathrm{TV}}\bigl(\mathcal L(X),\mathrm{Unif}(\F_2^b)\bigr)\ll_F q^{-N/3}.
$$
\end{lemma}

\begin{proof}
Fix $0\ne t\in\F_2^b$ and choose a large coordinate $i$ occurring in the product $(-1)^{t\cdot X}$. Hold all the other primes fixed. By \eqref{eq:reciprocity}, interchanging the two primes in a symbol adds a bit depending only on their classes. We can therefore write
\begin{equation}\label{eq:trivial-phase}
(-1)^{t\cdot X}=\pm(-1)^{\psi(\Frob_i)},\qquad \psi:=\sum_{P\in T}\chi_P,\qquad \varnothing\ne T\subseteq\{Q\}\cup\{x_j\mid j\ne i\},
\end{equation}
with a sign independent of $x_i$. There is only one bit for each unordered pair, so each prime in $T$ occurs just once.

Write $c\in H$ for the prescribed class of $x_i$. By \Cref{lem:classes}, for any prime $v$ of the prescribed degree,
$$
\ind_{\{[v]=c\}}=\frac1{|\mathcal U|}\sum_{h\in\mathcal U}(-1)^{h(\Frob_v)+h(c)},
$$
where $h(c)$ denotes the class pairing. By \eqref{eq:rep}, every $\psi+h$ ramifies at each prime in $T$ and is unramified outside $T\cup S$. Its cover is geometric, of genus $O_F(n)$ by Riemann-Hurwitz. All primes in $T\cup S$ have degree different from $\deg x_i$ by \Cref{def:typical} and the choice of $S$. Thus \eqref{eq:trivial-phase}, \eqref{eq:primebounds} and \eqref{eq:gridsize} give
\begin{align*}
\begin{split}
\left|\E_{x_i\in\mathcal X_i}(-1)^{t\cdot X}\right|&\le\frac1{|\mathcal X_i||\mathcal U|}\sum_{h\in\mathcal U}\left|\sum_{\deg v=\deg x_i}(-1)^{(\psi+h)(\Frob_v)}\right|\\
&\ll_F\frac{nq^{\deg x_i/2}}{|\mathcal X_i|}\ll_F n(\deg x_i)q^{-\deg x_i/2}\le n^2q^{-N/2}.
\end{split}
\end{align*}
This bound is uniform in the other primes. Averaging over them and applying \eqref{eq:tv-fourier} gives the claim, since $b=O(r^2)$.
\end{proof}

For a binary matrix $R$ let $\mathcal S(R)$ consist of the vectors $w\in k^r$ satisfying \eqref{eq:first-trivial} for some $a\in\mathcal U\otimes_{\F_2}k$. Since the equation is linear in $(w,a)$, this is a $k$-subspace. For the actual symbols, \Cref{lem:first-trivial} gives $W_2(x)\subseteq\mathcal S(R)$. Write $\P$ for the model in which the bits of \Cref{lem:law-R} are independent and fair. For each fixed pair, that lemma and \eqref{eq:tv} give
\begin{equation}\label{eq:trivial-comparison}
\P_*(u,v\in W_2(x))\le\P\bigl(u,v\in\mathcal S(R)\bigr)+O_F(q^{-N/3}).
\end{equation}
The same comparison holds for the event that there exists an independent nongeneric pair. Summing \eqref{eq:trivial-comparison} over the generic pairs costs at most $O_F(16^rq^{-N/3})$ in total error by \Cref{subsec:counting}.

The entries in the opposite order are determined by \eqref{eq:reciprocity}. Once the off-diagonal entries are fixed, the large diagonal entries are still independent and fair, since each $R_{ii}$ with $i\in L$ is a translate of $\chi_Q(\Frob_i)$ by \eqref{eq:R}. Consequently, conditional on the entries between large and small indices, $R_{L,L}$ is uniform on a translate of the space of symmetric matrices.

For a binary matrix $U$ with rows $U_j$, \eqref{eq:R} gives
\begin{equation}\label{eq:trivial-row}
(RU)_j=\sum_{i\ne j}R_{ji}(U_i+U_j)+\bigl(\chi_Q(\Frob_j)+h_*(\Frob_j)\bigr)U_j.
\end{equation}
When $j\notin L$, only the terms with $i\in L$ vary. The appearance of $U_i+U_j$ explains the affine spanning hypothesis below.

\begin{lemma}\label[lemma]{lem:Raction}
In this model let $U$ be an $r$ by $d$ binary matrix whose rows on $L$ span $\F_2^d$ affinely. For each fixed right side $V$,
\begin{equation}\label{eq:Raction}
\P(RU=V)\le 2^{-dr+\binom d2}.
\end{equation}
If $b$ is a nonzero binary column constant on $L$, the probability of any prescribed value of $Rb$ is at most $2^{-|L|}$.
\end{lemma}

\begin{proof}
For every $j\in I\setminus L$, \eqref{eq:affine-span} gives
$$
\operatorname{span}_{\F_2}\{U_i+U_j\mid i\in L\}\supseteq\operatorname{span}_{\F_2}\{U_i+U_k\mid i,k\in L\}=\F_2^d.
$$
Thus \eqref{eq:trivial-row} is uniform on $\F_2^d$ for each such $j$. Distinct small rows use disjoint sets of random bits, so
\begin{equation}\label{eq:trivial-small}
\P\bigl((RU)_j=V_j\text{ for all }j\in I\setminus L\bigr)=2^{-d|I\setminus L|}.
\end{equation}
Now condition on the entries used in these rows. With subscripts denoting restriction to the indicated rows or columns, the remaining equations read
$$
R_{L,L}U_L=V_L-R_{L,I\setminus L}U_{I\setminus L}.
$$
The right side is fixed by reciprocity, and $U_L$ has rank $d$. Thus \Cref{lem:linear} bounds the conditional probability by $2^{-d|L|+\binom d2}$. Multiplying by \eqref{eq:trivial-small} proves \eqref{eq:Raction} since $I=[r]$.

If $b$ is one on $L$, condition on all off-diagonal entries. The remaining diagonal entries give one independent bit in each large row of $Rb$. If $b$ is zero on $L$, choose $j\notin L$ with $b_j=1$. Then
$$
(Rb)_i=R_{ij}+\sum_{k\notin L,\ k\ne j}R_{ik}b_k\qquad(i\in L).
$$
The $R_{ij}$ for $i\in L$ are independent fair bits even after fixing all terms in the sum. In either case the probability of the prescribed large rows is $2^{-|L|}$.
\end{proof}

\subsection{The case \texorpdfstring{$q\equiv1\pmod8$}{q = 1 modulo 8}}
\begin{proof}[Proof of \Cref{prop:initial} for $q\equiv1\pmod8$]
Here $k=\F_2$. If an independent pair $(u,v)\in\mathcal S(R)^2$ fails to span affinely on $L$, then for some $(\alpha,\gamma)\ne(0,0)$ in $\F_2^2$,
$$
0\ne\alpha u+\gamma v\in\mathcal S(R),\qquad \alpha u_i+\gamma v_i=\alpha u_j+\gamma v_j\quad(i,j\in L).
$$
There are at most $2^{|I\setminus L|+1}$ binary columns constant on $L$. For each nonzero candidate and each $a\in\mathcal U$, \eqref{eq:first-trivial} prescribes its image under $R$. By \Cref{lem:Raction} and \eqref{eq:lengths},
\begin{equation}\label{eq:binary-exception}
\P\bigl(\exists\,0\ne w\in\mathcal S(R)\text{ constant on }L\bigr) \le|\mathcal U|2^{|I\setminus L|+1}2^{-|L|}\ll_F n^{-1/600}.
\end{equation}

For a fixed pair spanning affinely on $L$, apply \eqref{eq:Raction} with $U=(u\ v)$ and $d=2$. Summing over the two auxiliary characters gives
\begin{equation}\label{eq:binary-pair}
\P\bigl(u,v\in\mathcal S(R)\bigr)\le|\mathcal U|^2\,2^{-2r+1}.
\end{equation}
Every generic pair spans affinely. Using \eqref{eq:trivial-comparison} and summing \eqref{eq:binary-pair} over at most $4^r$ such pairs gives \eqref{eq:goodpairs}, since $4^r2^{-2r+1}=2$. By \Cref{lem:labels}, summing over just the nongeneric pairs spanning affinely costs at most
$$
4^r\cdot16\exp(-|L|/128)\cdot|\mathcal U|^2\,2^{-2r+1}\ll_F n^{-1/600}.
$$
Adding \eqref{eq:binary-exception} gives \eqref{eq:badpair} after the comparison in \Cref{lem:law-R}.
\end{proof}

\subsection{The case \texorpdfstring{$q\equiv5\pmod8$}{q = 5 modulo 8}}
Now $k=\F_4$ and $\overline{(\lambda-1)/2}=\omega$. Write $w=b+\omega c$ and $a=a_0+\omega a_1$ in binary components. Since $\omega^2=\omega+1$, the two components on the left of \eqref{eq:first-trivial} are given by
$$
(R+\omega D_{\rm par})(b+\omega c)=Rb+D_{\rm par}c+\omega\bigl(Rc+D_{\rm par}(b+c)\bigr).
$$
Thus $w\in\mathcal S(R)$ precisely when there are $a_0,a_1\in\mathcal U$ such that
\begin{equation}\label{eq:F4}
Rb=D_{\rm par}c+(a_0(\Frob_i))_{i\in[r]},\qquad Rc=D_{\rm par}(b+c)+(a_1(\Frob_i))_{i\in[r]}.
\end{equation}
The same random matrix acts in both equations. For example, two independent vectors in $\F_2^r$ remain independent over $\F_4$, but their two $\omega$-columns vanish. Here the second equation at $c=0$ prescribes $b_i$ at every odd-degree prime. We use this restriction to bound the probability of a nonzero solution with $c$ constant on $L$. We will then show that every independent pair failing the affine spanning condition gives such a solution.

\begin{lemma}\label[lemma]{lem:constant-F4}
In the independent model, the probability that \eqref{eq:F4} has a nonzero solution $b+\omega c$ with $c$ constant on $L$, for some $a_0,a_1\in\mathcal U$, is
$$
\ll_F 2^{2|I\setminus L|-|L|}+2^{|I\setminus L|-0.30\log n}.
$$
\end{lemma}

\begin{proof}
Fix $a_0,a_1$. If $b$ and $c$ are both constant on $L$, there are at most $2^{2|I\setminus L|+2}$ choices for the two columns. At least one column is nonzero. By \Cref{lem:Raction}, prescribing its image under $R$ costs a factor $2^{-|L|}$. A union bound for this case gives
\begin{equation}\label{eq:both-constant}
2^{2|I\setminus L|+2}\cdot2^{-|L|}=4\cdot2^{2|I\setminus L|-|L|}.
\end{equation}

Suppose now that $b$ varies on $L$ and $c\ne0$. If $c$ is one on $L$, then $(b_L\ c_L)$ has rank two. Conditional on the entries between large and small indices, \eqref{eq:F4} prescribes the action of the translated symmetric block $R_{L,L}$ on these columns. By \Cref{lem:linear} the probability is at most $2^{-2|L|+1}$.

If $c$ is zero on $L$ but nonzero elsewhere, first expose the entries between large and small indices, and then the large block. The large rows of the two equations read, in this order,
\begin{align*}
\begin{split}
R_{L,I\setminus L}c_{I\setminus L}&=\bigl((D_{\rm par}b)_i+a_1(\Frob_i)\bigr)_{i\in L},\\
R_{L,L}b_L&=(a_0(\Frob_i))_{i\in L}+R_{L,I\setminus L}b_{I\setminus L}.
\end{split}
\end{align*}
The first event has probability $2^{-|L|}$ since $c_{I\setminus L}\ne0$. Given the exposed entries, the second has probability at most $2^{-|L|}$ by \Cref{lem:linear} since $b_L\ne0$. For either constant value of $c$ on $L$ we have at most $2^{|L|+2|I\setminus L|}$ choices. Together the last two cases thus contribute at most
\begin{equation}\label{eq:one-constant}
2^{|L|+2|I\setminus L|}\bigl(2^{-2|L|+1}+2^{-|L|}2^{-|L|}\bigr)=3\cdot 2^{2|I\setminus L|-|L|}.
\end{equation}

Finally suppose $c=0$ and $b$ varies on $L$. The second equation in \eqref{eq:F4} now gives
$$
D_{\rm par}b=(a_1(\Frob_i))_{i\in[r]}\quad\Longrightarrow\quad b_i=a_1(\Frob_i)\quad\text{if }\deg x_i\text{ is odd}.
$$
By \Cref{def:typical}, at least $0.30\log n-1$ odd-degree indices remain after removing $Q$. The first equation still prescribes the action of $R_{L,L}$ on $b_L\ne0$ once the entries between large and small indices are fixed. By \Cref{lem:linear} this case contributes at most
\begin{equation}\label{eq:zero-omega}
2^{r-0.30\log n+1}\cdot2^{-|L|}=2\cdot2^{|I\setminus L|-0.30\log n}.
\end{equation}
Adding \eqref{eq:both-constant}, \eqref{eq:one-constant} and \eqref{eq:zero-omega} and summing over the $|\mathcal U|^2=O_F(1)$ choices of $a_0,a_1$ proves the claim.
\end{proof}

\begin{proof}[Proof of \Cref{prop:initial} for $q\equiv5\pmod8$]
For $\alpha=\alpha_0+\omega\alpha_1$ with $\alpha_0,\alpha_1\in\F_2$ we have
$$
\alpha(b+\omega c)=(\alpha_0b+\alpha_1c)+\omega\bigl(\alpha_1b+(\alpha_0+\alpha_1)c\bigr).
$$
The map $(\alpha_0,\alpha_1)\mapsto(\alpha_1,\alpha_0+\alpha_1)$ is invertible. Applying it separately to the two entries of a row, we see that every nonzero binary linear form on $k^2$ extracts the $\omega$-coefficient of $\alpha u_i+\gamma v_i$ for some $(\alpha,\gamma)\in k^2\setminus\{(0,0)\}$.

Thus if the four binary columns of an independent pair in $\mathcal S(R)^2$ fail to span affinely on $L$, we obtain
$$
0\ne\alpha u+\gamma v=b+\omega c\in\mathcal S(R),\qquad c_i=c_j\quad(i,j\in L).
$$
Here we used that $\mathcal S(R)$ is a $k$-space. By \Cref{lem:constant-F4} and \eqref{eq:lengths}, the probability of this exception is
\begin{equation}\label{eq:F4-exception}
\ll_F 2^{2|I\setminus L|-|L|}+2^{|I\setminus L|-0.30\log n}\le 2^{-0.14\log n}+2^{-0.25\log n}\ll n^{-1/600}.
\end{equation}

For a fixed affinely spanning pair, \eqref{eq:F4} prescribes the action of $R$ on four binary columns once we choose the four auxiliary characters. Applying \eqref{eq:Raction} gives
\begin{equation}\label{eq:F4-pair}
\P\bigl(u,v\in\mathcal S(R)\bigr)\le|\mathcal U|^4\,2^{-4r+\binom42}\ll_F 2^{-4r}.
\end{equation}
By \eqref{eq:generic-rows}, every generic pair realizes all sixteen row types on $L$, so its rows span affinely. Summing \eqref{eq:F4-pair} over at most $16^r$ such pairs gives \eqref{eq:goodpairs}, since $16^r2^{-4r}=1$. For \eqref{eq:badpair}, combine \eqref{eq:F4-exception} with the sum of \eqref{eq:F4-pair} over the nongeneric pairs spanning affinely. By \Cref{lem:labels} the resulting bound is
$$
\ll_F n^{-1/600}+16^r\cdot16\exp(-|L|/128)\cdot 2^{-4r}\ll_F n^{-1/600}.
$$
The errors in \eqref{eq:trivial-comparison} and the corresponding comparison for the exceptional event are negligible in both estimates.
\end{proof}

\section{The first lift over the dual numbers}\label{sec:ramified}

Assume $q\equiv3\pmod4$. We have $A=\F_2[\epsilon]/(\epsilon^2)$, and $I$ is the set of even-degree coordinates. For each $i\in I$ the prime $x_i$ splits in $F'=F\F_{q^2}$ into $P_i$ and $P_i^*$. Take $P_i$ to be the prime selected by the decomposition group at $x_i$. Thus $\Frob_i\in G_{F'}$ is a Frobenius lift at $P_i$. All odd-degree primes are inert in $F'$.

The calculation of \Cref{sec:unramified} used additivity of the cocycle modulo two. Here the cocycle rule has an extra term. If $\bar z(g)=a+\epsilon b$ and $\bar z(h)=c+\epsilon d$, then \eqref{eq:rho} gives
$$
\bar z(gh)=(a+c)+\epsilon\bigl(b+d+(\chi_{\Frob}(g)\bmod 2)c\bigr).
$$
Thus the constant component is always a character. Both components are characters on $G_{F'}$, the subgroup of elements of even degree. This is why we pass to the quadratic constant extension.

The two primes above $x_i$ need not give the same inertia value. If the value at $P_i$ is $a_i+\epsilon b_i$, conjugation by an element of odd degree gives $a_i+\epsilon(b_i+a_i)$ at $P_i^*$. Thus the pair of inertia values of the $\epsilon$-component is
$$
(b_i,b_i+a_i)=b_i(1,1)+a_i(0,1).
$$
The character $\chi_{x_i}$ restricted to $G_{F'}$ has inertia values $(1,1)$. To realize $(0,1)$ we need a character over $F'$ ramifying at $P_i^*$ alone outside the auxiliary places. Evaluating these two families of characters at the $P_i$ gives two matrices of residue symbols. The coefficient $a_i$ of $(0,1)$ is precisely the reduction of the original inertia value to $k$. By \eqref{eq:tame}, the odd-degree coordinates of every vector in $W_2(x)$ vanish after reduction to $k$. An independent pair in $W_2(x)$ therefore gives two independent columns on the even-degree coordinates, and the second matrix acts on those same columns. We will use this observation in \Cref{subsec:dual-count}.

\subsection{Local square classes at the auxiliary places}\label{subsec:labels}
The square classes relevant to the auxiliary places and their localizations belong to the spaces
\begin{align*}
\begin{split}
\mathcal U'_{S'}&:=\{a\in F'^\times/F'^{\times2}\mid\ord_w(a)\equiv0\pmod2\text{ for all }w\notin S'\},\\
V_{S'}&:=\bigoplus_{w\in S'}(F'_w)^\times/(F'_w)^{\times2}.
\end{split}
\end{align*}
Equip $V_{S'}$ with the sum of the local Hilbert pairings. Each summand has dimension two and nondegenerate pairing by the formula on a unit and a uniformizer. For a prime $P$ outside $S'$ define its \emph{label} by
\begin{equation}\label{eq:dual-label}
\gamma_P\in(\mathcal U'_{S'})^\vee,\qquad \gamma_P(a):=\chi_a(\Frob_P)\qquad(a\in\mathcal U'_{S'}),
\end{equation}
where Frobenius is taken over $F'$.

In \eqref{eq:aux-evaluation} the classes of $S$ formed a basis, so we could prescribe the unit square class at every auxiliary place by an unramified twist. Over $F'$ we chose $S'$ to contain all places over $S$, to be stable under conjugation and to span the divisor class group modulo two. The classes of $S'$ may satisfy relations in $\Pic(C')/2\Pic(C')$, and the evaluations of any unramified twist must satisfy the same relations. Even after we correct the divisor of $P$ modulo two, we need to keep track of the unit square classes that enter Hilbert reciprocity at $S'$.

The label records how $P$ splits in all quadratic extensions allowed to ramify only at $S'$. Its restriction to the unramified characters records the divisor class of $P$ modulo two by \Cref{lem:classes}. The additional evaluations allow us to recover the local square classes of a suitably chosen representative at every place in $S'$. This refinement will cost only a bounded factor in the number of choices for a large prime.

\begin{lemma}\label[lemma]{lem:label-info}
For every $P\notin S'$ we can choose a square class $g_P$ of $F'$ whose divisor modulo two outside $S'$ is $P$ and whose localization at $S'$ is determined by $\gamma_P$. The label also determines $\gamma_{P^*}$. For $P=P_i$ it determines $[x_i]\in H$.
\end{lemma}

\begin{proof}
The classes of the primes in $S'$ span $\Pic(C')/2\Pic(C')$. By \eqref{eq:kummer} over $F'$, the image of the map recording the valuation parities at $S'$ is therefore
$$
\biggl\{(e_w)_{w\in S'}\in\F_2^{S'}\ \biggm|\ \sum_{w\in S'}e_w[w]=0\text{ in }\Pic(C')/2\Pic(C')\biggr\}.
$$
The kernel of the valuation map consists of the everywhere unramified characters of $F'$. By \Cref{lem:classes} these form the dual of $\Pic(C')/2\Pic(C')$. Thus
\begin{equation}\label{eq:label-size}
\dim\mathcal U'_{S'}=\bigl(|S'|-\dim(\Pic(C')/2\Pic(C'))\bigr)+\dim(\Pic(C')/2\Pic(C'))=|S'|.
\end{equation}

Write $\operatorname{loc}_{S'}$ for the map sending a square class to the tuple of its images at the places of $S'$. On $\mathcal U'_{S'}$ this map is injective. Indeed, a class in its kernel is everywhere unramified and its character vanishes at every prime of $S'$, whose classes span $\Pic(C')/2\Pic(C')$. Let $W:=\operatorname{loc}_{S'}(\mathcal U'_{S'})$. For $a,b\in\mathcal U'_{S'}$ the Hilbert symbols outside $S'$ vanish, since both valuations are even there. Hence reciprocity gives
$$
\sum_{w\in S'}(a,b)_w=\sum_{w\notin S'}(a,b)_w=0,\qquad W\subseteq W^\perp.
$$
By injectivity and \eqref{eq:label-size} we have $\dim W=|S'|=\frac12\dim V_{S'}$. Thus $W=W^\perp$.

Choose a complement $V_{S'}=W\oplus W_0$. Correcting the class of $P$ by a divisor supported on $S'$ as in \Cref{subsec:aux} gives some square class with the required parity outside $S'$. All such choices differ by elements of $\mathcal U'_{S'}$, so their localizations form a coset of $W$. Exactly one point of this coset lies in $W_0$. By injectivity it comes from a unique square class $g_P$.

To recover this point, apply reciprocity to $g_P$ and $a\in\mathcal U'_{S'}$. Only $P$ can contribute outside $S'$, so by \eqref{eq:dual-label},
\begin{equation}\label{eq:dual-local-values}
\sum_{w\in S'}(g_P,a)_w=(g_P,a)_P=\chi_a(\Frob_P)=\gamma_P(a).
\end{equation}
Since $W_0\cap W^\perp=W_0\cap W=0$, the evaluations in \eqref{eq:dual-local-values} determine $\operatorname{loc}_{S'}(g_P)$ uniquely. Stability of $S'$ and the fact that $P_i$ has relative residue degree one give, respectively,
$$
\gamma_{P^*}(a)=\gamma_P(a^*)\quad(a\in\mathcal U'_{S'}),\qquad \gamma_{P_i}(h|_{G_{F'}})=h(\Frob_i)\quad(h\in\mathcal U).
$$
Here we identify the restricted character with its square class. The second set of values determines $[x_i]$ by \Cref{lem:classes}.
\end{proof}

For each $k\in I$ use the representative $g_{P_k^*}$ furnished by \Cref{lem:label-info}. Define the matrix of conjugate symbols by
\begin{equation}\label{eq:conj}
R'_{ik}:=\chi_{g_{P_k^*}}(\Frob_i)\qquad(i,k\in I).
\end{equation}
Even when $i=k$, the evaluation is unramified, since $P_i\ne P_i^*$. We distinguish the conjugate $(g_{P_i^*})^*$ from $g_{P_i}$. They have the same valuation parities outside $S'$, but the chosen complement in the preceding construction need not be stable under conjugation.

For $i\ne k$ apply reciprocity to $(g_{P_i^*})^*$ and $g_{P_k^*}$. Outside $S'$ only two terms can contribute. By \eqref{eq:conj}, transporting the second from $P_k^*$ to $P_k$ by conjugation gives
\begin{align*}
\begin{split}
\bigl((g_{P_i^*})^*,g_{P_k^*}\bigr)_{P_i}&=\chi_{g_{P_k^*}}(\Frob_i)=R'_{ik},\\
\bigl((g_{P_i^*})^*,g_{P_k^*}\bigr)_{P_k^*}
&=\bigl(g_{P_i^*},(g_{P_k^*})^*\bigr)_{P_k}=\chi_{g_{P_i^*}}(\Frob_k)=R'_{ki}.
\end{split}
\end{align*}
Thus
\begin{equation}\label{eq:conj-recip}
R'_{ik}+R'_{ki}=\sum_{w\in S'}\bigl((g_{P_i^*})^*,g_{P_k^*}\bigr)_w.
\end{equation}
The right side is fixed by $\gamma_{P_i}$ and $\gamma_{P_k}$ by \Cref{lem:label-info}. When $i=k$, reciprocity for $g_{P_i^*}$ and its conjugate counts the same symbol at $P_i$ and at $P_i^*$. Their contributions add to $2R'_{ii}=0$ in $\F_2$, leaving the diagonal entry undetermined.

\subsection{The diagonal of the conjugate symbol matrix}\label{subsec:diagonal}
We would like to count the common symbol of each split pair just once. For this we need an expression over $F$ for the Hilbert symbol $(a,b)_v$ of the two components $a,b$ of $f\in F'^\times$ at a split place $v$. When $a+b\ne0$, the Steinberg relation applied to $a/(a+b)$ expresses this symbol in terms of the symmetric functions $ab$ and $a+b$. These are the local values of the norm and trace of $f$, so we can sum the resulting symbols over the places of $F$. The issue at an inert place is that cancellation in $f+f^*$ may raise its valuation. We show that whenever this happens the norm is a local square.

At a split prime $v$ of $F$ choose one of the primes $w$ above it. At an inert prime $v$, write $f=\varpi_v^{m_v}u_v$ locally in $F'$ with $\varpi_v$ a uniformizer of $F_v$ and $u_v$ a unit. Let $\delta_v(u_v)$ be zero or one according as its residue is a square or a nonsquare in the quadratic extension of the residue field of $v$.

\begin{lemma}[Norm and trace]\label[lemma]{lem:normtrace}
For $f\in F'^\times$ with $\Tr_{F'/F}(f)\ne0$,
\begin{equation}\label{eq:normtrace}
\sum_{v\ {\rm split}}(f,f^*)_w+\sum_{v\ {\rm inert}}(m_v\bmod 2)\delta_v(u_v)=0\qquad\text{in }\F_2.
\end{equation}
In particular, $R'_{ii}$ is determined by the label $\gamma_{P_i}$.
\end{lemma}

\begin{proof}
Apply Hilbert reciprocity over $F$ to the norm and trace of $f$, so that
\begin{equation}\label{eq:normtrace-global}
\sum_v\bigl(\operatorname{N}_{F'/F}(f),\Tr_{F'/F}(f)\bigr)_v=0.
\end{equation}
At a split place let $a,b$ be the components of $f$. The Steinberg relation $(t,1-t)_v=0$ for $t\ne0,1$ is immediate if $t$ is a square. Otherwise $1-t$ is the norm of $1+\sqrt t$. Taking $t:=a/(a+b)$ and using bilinearity gives
$$
0=\biggl(\frac a{a+b},\frac b{a+b}\biggr)_v=(a,b)_v+(ab,a+b)_v+(a+b,a+b)_v.
$$
The last symbol is zero. Indeed $(c,-c)_v=0$ since $-c$ is the norm of $\sqrt c$ for nonsquare $c$, and the symbol vanishes trivially for square $c$. Here $q_v\equiv1\pmod4$, so $-1$ is a square and $(c,c)_v=(c,-1)_v=0$. It follows that
\begin{equation}\label{eq:normtrace-split}
\bigl(\operatorname{N}_{F'/F}(f),\Tr_{F'/F}(f)\bigr)_v=(ab,a+b)_v=(a,b)_v=(f,f^*)_w
\end{equation}
for either prime $w$ above $v$.

At an inert place we have
$$
\operatorname{N}_{F'/F}(f)=\varpi_v^{2m_v}u_vu_v^*,\qquad \Tr_{F'/F}(f)=\varpi_v^{m_v}(u_v+u_v^*).
$$
The norm has even valuation. Its leading unit has nonsquare indicator $\delta_v(u_v)$, since
$$
\bigl(\bar u_v^{q_v+1}\bigr)^{(q_v-1)/2}=\bar u_v^{(q_v^2-1)/2}.
$$
If $\bar u_v$ has nonzero trace, then $\ord_v(\Tr f)=m_v$. If its trace is zero, the valuation can increase. In this case $\bar u_v^{q_v}=-\bar u_v$ and $q_v\equiv3\pmod4$, so
$$
\bar u_v^{(q_v^2-1)/2}=\bigl(\bar u_v^{q_v-1}\bigr)^{(q_v+1)/2}=(-1)^{(q_v+1)/2}=1.
$$
Thus $\delta_v(u_v)=0$ whenever the valuation increases. In both cases the local formula for an unramified character gives
\begin{equation}\label{eq:normtrace-inert}
\bigl(\operatorname{N}_{F'/F}(f),\Tr_{F'/F}(f)\bigr)_v=\delta_v(u_v)\ord_v(\Tr f)=(m_v\bmod2)\delta_v(u_v)
\end{equation}
in $\F_2$. Substituting \eqref{eq:normtrace-split} and \eqref{eq:normtrace-inert} into \eqref{eq:normtrace-global} proves \eqref{eq:normtrace}.

Now take a representative $f$ of $g_{P_i^*}$. Its trace is nonzero since $f^*=-f$ would give equal valuation parities at $P_i$ and $P_i^*$. Away from the primes below $S'$, only $x_i$ can contribute to \eqref{eq:normtrace}. At $P_i$ the character of $f$ is unramified and $f^*$ has odd valuation. Hence
$$
(f,f^*)_{P_i}=\chi_{g_{P_i^*}}(\Frob_i)=R'_{ii}.
$$
Every other term in \eqref{eq:normtrace} depends only on the local square classes of $f$ at $S'$. By \Cref{lem:label-info} these are determined by $\gamma_{P_i^*}$ and hence by $\gamma_{P_i}$.
\end{proof}

After fixing the labels we know the diagonal and the sums of opposite entries of $R'$ by \Cref{lem:normtrace} and \eqref{eq:conj-recip}. Over $\F_2$ any two matrices satisfying these specifications differ by a symmetric matrix with zero diagonal, that is, an alternating matrix. The diagonal itself need not vanish, as the local calculation in \Cref{subsec:diagonal-example} illustrates. For each unordered pair of indices meeting $L$, we still have to show that one of the two entries is nearly uniform jointly with the ordinary residue symbols. We do this in \Cref{subsec:dual-law}.

\subsection{The two binary equations}\label{subsec:dual-equations}
In this section we use $R$ for the matrix on the even-degree coordinates and $B$ for the symbols with an odd-degree prime. Explicitly,
\begin{align}\label{eq:evenmatrix}
\begin{split}
B_{ij}&:=\chi_{x_j}(\Frob_i) \qquad (i\in I,\ j\in J),\\
R_{ik}&:=\chi_{x_k}(\Frob_i) \qquad (i,k\in I,\ i\ne k),\\
R_{ii}&:=\deg x_i/2+h_*(\Frob_i)+\sum_{k\in I\setminus\{i\}}R_{ik}+\sum_{j\in J} B_{ij}+\chi_Q(\Frob_i)\qquad (i\in I),
\end{split}
\end{align}
with the integer $\deg x_i/2$ read modulo two. For $w\in W_2(x)$ write
$$
w_i=a_i+\epsilon b_i\quad(i\in I),\qquad w_j=\epsilon t_j\quad(j\in J).
$$
We regard $a,b$ as binary columns indexed by $I$ and $t$ as a binary column indexed by $J$. Thus $R,R^{\prime}$ are square matrices of size $|I|$ and $B$ has $|I|$ rows and $|J|$ columns. The contribution of $Q$ to the diagonal of $R$ is written separately, since the inertia value at $Q$ is zero by normalization and does not contribute to $Bt$. This distinction will give us a freely varying diagonal when we count solutions of the first equation.

\begin{lemma}\label[lemma]{lem:dual-system}
For each such $w$ there exist $h_0\in\mathcal U$ and $h_1\in\mathcal U'_{S'}$ for which
\begin{align}\label{eq:odd-values}
\begin{split}
t_j&=h_0(\Frob_j)+\sum_{i\in I}a_i\chi_{x_i}(\Frob_j)\qquad(j\in J),\\
0&=h_0(\Frob_Q)+\sum_{i\in I}a_i\chi_{x_i}(\Frob_Q),
\end{split}
\end{align}
and
\begin{equation}\label{eq:dual-system}
Ra=(h_0(\Frob_i))_{i\in I},\qquad Rb=R'a+Bt+(\gamma_{P_i}(h_1))_{i\in I}.
\end{equation}
In particular, once $a,h_0$ and $B$ are known on the grid, all odd coordinates are determined.
\end{lemma}

\begin{proof}
Choose $z\in Z_2(x)$ realizing $w$. The additive character $\red(z)$ is unramified at all odd-degree primes. Comparing inertia and cancelling the auxiliary parities by \Cref{lem:classes} gives a character identity on $G_F$,
\begin{equation}\label{eq:reduced-global}
\red(z)=\sum_{i\in I}a_i\chi_{x_i}+h_0,\qquad h_0\in\mathcal U.
\end{equation}
We first determine $t$. At an odd-degree index $j\in J$, the two factors in the second term of \eqref{eq:tame} satisfy
$$
\rho_x(\Frob_j)-1\equiv\varpi\pmod{\varpi^2},\qquad z(\sigma_j)\equiv\varpi t_j\pmod{\varpi^2}.
$$
Their product is divisible by two, even though neither factor need be. Take representatives in $\OO$ and use $\varpi^2/2\equiv1\bmod\varpi$. Then
$$
\frac{(\rho_x(\Frob_j)-1)z(\sigma_j)}2\equiv\frac{\varpi^2}2t_j\equiv t_j\pmod\varpi.
$$
Thus dividing \eqref{eq:tame} modulo four by two and reducing to $k$ gives $\red(z(\Frob_j))=t_j$. At $Q$ we have $\red(z(\Frob_Q))=0$ by normalization. Substituting \eqref{eq:reduced-global} proves \eqref{eq:odd-values}. The symbols there appear in the opposite order to those of $B$, but \eqref{eq:reciprocity} gives
$$
\chi_{x_i}(\Frob_j)=B_{ij}+\sum_{s\in S}(f_{x_i},f_{x_j})_s\qquad(i\in I,\ j\in J).
$$
The sum is fixed by the classes on the grid. This proves the assertion about $B$.

We next recover the $\epsilon$-component on $G_{F'}$. Here $\bar z$ is additive. If $\tau$ has odd degree, the cocycle law and $\bar\rho(\sigma_i)=1$ give
$$
\bar z(\tau\sigma_i\tau^{-1})=\bar\rho(\tau)\bar z(\sigma_i)=(1+\epsilon)(a_i+\epsilon b_i)=a_i+\epsilon(b_i+a_i).
$$
Conjugation carries $P_i$ to $P_i^*$, and replacing a tame generator by an odd power does not change its value in $A$. Thus $(a_i+\epsilon b_i)\chi_{x_i}$ accounts for the value at $P_i$ and differs from the desired value at $P_i^*$ by $\epsilon a_i$. Adding $\epsilon a_i\chi_{g_{P_i^*}}$ makes exactly this correction away from $S'$. At an odd-degree prime $x_j$ there is just one prime above it, with unchanged inertia. We obtain on $G_{F'}$ the expression
\begin{align}\label{eq:restricted}
\begin{split}
\bar z={}&\sum_{i\in I}(a_i+\epsilon b_i)\chi_{x_i}+h_0\\
&+\epsilon\biggl(\sum_{i\in I}a_i\chi_{g_{P_i^*}}+\sum_{j\in J}t_j\chi_{x_j}+\chi_{h_1}\biggr).
\end{split}
\end{align}
All characters from $F$ here are restricted to $G_{F'}$. To justify the last term, subtract the other terms from $\bar z$. The constant component is zero by \eqref{eq:reduced-global}. The remaining binary character in the $\epsilon$-component has zero inertia outside $S'$ by the preceding calculation, so it is represented by a square class $h_1\in\mathcal U'_{S'}$.

Finally let $i\in I$. As $\deg x_i$ is even, $\lambda^{\deg x_i}=q^{\deg x_i/2}\equiv(-1)^{\deg x_i/2}\bmod4\OO$. Combining \eqref{eq:obstruction}, \eqref{eq:grid} and \eqref{eq:evenmatrix} gives
\begin{equation}\label{eq:dual-multiplier}
\overline{c_i(x)}=\chi_x(\Frob_i)+\deg x_i/2=\chi_{x_i}(\Frob_i)+R_{ii}\quad\text{in }\F_2\subset A.
\end{equation}
In particular this coefficient acts separately on $a_i$ and $b_i$. Inserting \eqref{eq:restricted} and \eqref{eq:dual-multiplier} into \eqref{eq:first-local} cancels the two occurrences of $(a_i+\epsilon b_i)\chi_{x_i}(\Frob_i)$. The contribution from $P_i^*$ remains as the diagonal term of $R'a$ by \eqref{eq:conj}. We get
\begin{align*}
\begin{split}
0&=\bar z(\Frob_i)+\overline{c_i(x)}(a_i+\epsilon b_i)\\
&=(Ra)_i+h_0(\Frob_i)+\epsilon\bigl((Rb)_i+(R'a)_i+(Bt)_i+\gamma_{P_i}(h_1)\bigr).
\end{split}
\end{align*}
Separating the two components gives \eqref{eq:dual-system}.
\end{proof}

\subsection{The distribution of the symbols}\label{subsec:dual-law}
Fix the odd-degree primes and all small even-degree primes. For $i\in L$ with $\deg x_i=2d$, the combined choice of $x_i$ and its orientation is uniform on the degree-$d$ primes $P$ of $F'$ with $P\ne P^*$ and the prescribed class of the prime below $P$. The averaging over orientations matters here. An arbitrary choice of one prime from every conjugate pair could bias a sum of characters over $F'$. With both choices included we can apply \Cref{lem:primes} over $F'$ after imposing the label by character orthogonality.

Condition on each label $\gamma_{P_i}$. This refines the class condition by \Cref{lem:label-info} and preserves independence across coordinates. The local corrections in \eqref{eq:conj-recip}, the diagonal of $R'$ and the evaluations $\gamma_{P_i}(h_1)$ are all fixed. We can therefore estimate the joint law by selecting only one direction from each pair of opposite entries of each matrix.

\begin{lemma}\label[lemma]{lem:law-dual}
Each nonempty set of choices with fixed label in degree $d$ as above has size $\asymp_F q^{2d}/d$. Under the conditional distribution just described, let $X\in\F_2^b$ be the vector of bits
\begin{equation}\label{eq:bits}
(R_{ik},R'_{ik})\quad(i<k,\ i,k\in I,\ \{i,k\}\cap L\ne\varnothing),\qquad B_{ij}\quad(i\in L,\ j\in J),\qquad \chi_Q(\Frob_i)\quad(i\in L).
\end{equation}
Then
$$
d_{\mathrm{TV}}\bigl(\mathcal L(X),\mathrm{Unif}(\F_2^b)\bigr)\ll_F q^{-N/3}.
$$
All diagonal entries of $R'$ are fixed by the labels.
\end{lemma}

\begin{proof}
Fix a possible label $\gamma$. By \eqref{eq:dual-label} and character orthogonality,
\begin{equation}\label{eq:label-fourier}
\ind_{\{\gamma_P=\gamma\}}=\frac{1}{|\mathcal U'_{S'}|}\sum_{a\in\mathcal U'_{S'}}(-1)^{\chi_a(\Frob_P)+\gamma(a)}.
\end{equation}
For a compatible label, the trivial character and the constant quadratic character contribute equally. Every other character defines a geometric extension of $F'$ ramified only in $S'$, of genus $O_F(1+\log n)$ by the choice of $S'$ in \Cref{subsec:aux}. The excluded primes fixed by $*$ lie over degree-$d$ primes of $F$, so they contribute $O_F(q^d)$ to the error. Summing \eqref{eq:label-fourier} and applying \eqref{eq:primebounds} over $\F_{q^2}$ gives
\begin{equation}\label{eq:dual-label-count}
\#\{P\mid \deg P=d,\ P\ne P^*,\ \gamma_P=\gamma\}=\frac{2q^{2d}}{|\mathcal U'_{S'}|d}+O_F\bigl((1+\log n)q^d\bigr).
\end{equation}
Since $2d>N$ and $|\mathcal U'_{S'}|=O_F(1)$, this proves the size estimate.

For $0\ne t\in\F_2^b$, choose $i\in L$ occurring in the product $(-1)^{t\cdot X}$ and fix the remaining primes and orientations. By \eqref{eq:reciprocity} and \eqref{eq:conj-recip} we can move every symbol involving $i$ to $\Frob_i$. This gives $(-1)^{t\cdot X}=\pm(-1)^{\psi(\Frob_i)}$ with a fixed sign, where $\psi$ is a nonempty sum of the following characters over $F'$,
$$
\chi_{x_k}|_{G_{F'}},\quad\chi_{g_{P_k^*}}\quad(k\in I\setminus\{i\}),\qquad \chi_{x_j}|_{G_{F'}}\quad(j\in J),\qquad \chi_Q|_{G_{F'}}.
$$
To see why the first two characters supply separate bits, let $\alpha,\alpha'\in\F_2$ denote their respective coefficients for a given $k$. Evaluating on tame inertia generators at $P_k,P_k^*$ gives
$$
\bigl(\psi(\sigma_{P_k}),\psi(\sigma_{P_k^*})\bigr)=\alpha(1,1)+\alpha'(0,1)=(\alpha,\alpha+\alpha').
$$
This pair vanishes only for $\alpha=\alpha'=0$. Different $k$ give disjoint pairs of primes, and each odd prime $x_j$ or $Q$ contributes its own single prime of ramification. Thus $\psi$ ramifies somewhere outside $S'$, and so does every $\psi+\chi_a$ in the expansion \eqref{eq:label-fourier}.

The resulting covers are geometric of genus $O_F(n)$, since their branch degrees are $O_F(n)$. For every $a\in\mathcal U'_{S'}$, \eqref{eq:primebounds} gives
$$
\biggl|\sum_{\deg P=d,\ P\ne P^*}(-1)^{(\psi+\chi_a)(\Frob_P)}\biggr|\ll_F nq^d.
$$
Here the primes in the sum lie above primes of degree $2d$ over $F$. They avoid all ramification by the distinct large degrees in \Cref{def:typical}. Inserting this bound into \eqref{eq:label-fourier} and dividing by \eqref{eq:dual-label-count} gives a bound uniform in the other primes. After averaging over them we obtain
$$
\bigl|\E(-1)^{t\cdot X}\bigr|\ll_F\frac{nq^d}{q^{2d}/d}=ndq^{-d}\le n^2q^{-N/2}.
$$
Since $b=O(r^2)$, the claimed bound follows from \eqref{eq:tv-fourier}. The diagonal assertion follows from \Cref{lem:normtrace}.
\end{proof}

\subsection{Counting the two components}\label{subsec:dual-count}
There are $16^{|I|}$ choices for the even coordinates of an ordered pair. Suppose that the rows $(\red(u_i),\red(v_i))$ for $i\in L$ span $\F_2^2$ affinely. For fixed auxiliary characters, the first equation in \eqref{eq:dual-system} prescribes the action of $R$ on two independent binary columns. This gives $2|I|$ binary conditions up to a bounded loss from symmetry. To sum over the $16^{|I|}$ choices we need as many conditions again. Fix $R$ and $B$ and read the second equation as
$$
R'a=Rb+Bt+(\gamma_{P_i}(h_1))_{i\in I}.
$$
For fixed $a,b,h_0,h_1$, the right side is now known by \eqref{eq:odd-values}. We can prescribe the action of $R'$ on the same two columns as before. In particular, the argument also applies when both $b$-columns are zero.

\begin{proof}[Proof of \Cref{prop:initial} for $q\equiv3\pmod4$]
We bound the number of liftable pairs by counting solutions of \Cref{lem:dual-system}. We discard the equation at $Q$ in \eqref{eq:odd-values} at the outset. By \eqref{eq:reciprocity} this equation can impose a relation on the symbols $\chi_Q(\Frob_i)$ for a prescribed $a,h_0$. Discarding it gives an upper bound and leaves these symbols available to vary the diagonal of $R$.

Work first in the model in which the bits of \eqref{eq:bits} are independent and fair, conditional on the fixed primes and labels in \Cref{subsec:dual-law}. Given all the off-diagonal entries of $R$ and all columns of $B$, the formula for $R_{ii}$ in \eqref{eq:evenmatrix} is a fixed bit plus $\chi_Q(\Frob_i)$ for each $i\in L$. These diagonal entries are therefore independent fair bits. It follows from \eqref{eq:reciprocity} that conditional on $B$ and on the entries of $R$ between small and large indices, the large block of $R$ is a uniform symmetric matrix plus a fixed matrix. Even after we fix all of $(R,B)$, the selected off-diagonal bits of $R'$ remain independent and fair. By \eqref{eq:conj-recip} and \Cref{lem:normtrace} the large block of $R'$ is then a uniform alternating matrix plus a fixed matrix.

For an ordered pair write its two columns on $I$ as
$$
(u_i,v_i)=U_i+\epsilon V_i,\qquad U_i,V_i\in\F_2^2\quad(i\in I).
$$
Let $U,V$ be the matrices with these rows. The pair is independent precisely when $U$ has rank two, since every odd coordinate reduces to zero in $k$. Suppose $U$ has rank two but its rows on $L$ fail to span $\F_2^2$ affinely. Then for some $\alpha\in\F_2^2\setminus\{0\}$, the first equation of \eqref{eq:dual-system} gives
$$
0\ne a:=U\alpha,\qquad a_i=a_j\quad(i,j\in L),\qquad Ra=(h_0(\Frob_i))_{i\in I}
$$
for the corresponding linear combination $h_0$ of the unramified characters. If $a$ is one on $L$, the large diagonal supplies one independent bit in each large row. If $a$ is zero on $L$, some $a_k=1$ with $k\in I\setminus L$, and we use $R_{ik}$ for each $i\in L$. There are at most $2^{|I\setminus L|+1}$ candidates for $a$. By \eqref{eq:lengths}, the probability of this exception is at most
\begin{equation}\label{eq:dual-exception}
|\mathcal U|2^{|I\setminus L|+1}\cdot 2^{-|L|}\ll_F 2^{|I\setminus L|-|L|}\ll n^{-1/600}.
\end{equation}

Now fix $U,V$ with the rows of $U$ on $L$ spanning affinely. Fix one choice of $(h_0,h_1)$ for each column and condition on $B$. In a small row $k\in I\setminus L$ the two matrices act differently. Holding the small primes and labels fixed, \eqref{eq:evenmatrix} and \Cref{lem:normtrace} give
\begin{align}\label{eq:dual-small-rows}
\begin{split}
(RU)_k&=\sum_{i\in L}R_{ki}(U_i+U_k)+\text{a fixed row},\\
(R'U)_k&=\sum_{i\in L}R'_{ki}U_i+\text{a fixed row}.
\end{split}
\end{align}
The extra $U_k$ in the first line comes from $R_{kk}$, whereas $R'_{kk}$ is already fixed. By \eqref{eq:affine-span}, both sets of coefficients span $\F_2^2$,
$$
\langle U_i+U_k\mid i\in L\rangle=\langle U_i\mid i\in L\rangle=\F_2^2.
$$
For the first equation of \eqref{eq:dual-system}, the first line of \eqref{eq:dual-small-rows} thus gives probability $2^{-2}$ for each prescribed small row of $RU$. Distinct small rows use disjoint bits. Once we expose these bits, the large rows prescribe the action of the translated symmetric block on the two independent columns of $U_L$. By \Cref{lem:linear},
\begin{equation}\label{eq:dual-constant}
\P(\text{both first equations hold}\mid B)\le 2^{-2|I\setminus L|}2^{-2|L|+1}=2^{-2|I|+1}.
\end{equation}

Condition now on $(R,B)$. Equation \eqref{eq:odd-values} determines both $t$-columns on $J$, so the second equation of \eqref{eq:dual-system} applied to both vectors prescribes $R'U$. The event in \eqref{eq:dual-constant} is already determined by $(R,B)$, hence imposing it places no further restriction on $R'$.

The second line of \eqref{eq:dual-small-rows} again gives combined probability $2^{-2|I\setminus L|}$ for the small rows. After exposing their bits we use the alternating matrix bound of \Cref{lem:linear} for the two columns of $U_L$, obtaining
\begin{equation}\label{eq:dual-nilpotent}
\P(\text{both second equations hold}\mid R,B)\le 2^{-2|I\setminus L|}2^{-2|L|+3}=2^{-2|I|+3}.
\end{equation}
Averaging \eqref{eq:dual-nilpotent} over the choices of $(R,B)$ satisfying the first equations and applying \eqref{eq:dual-constant} gives, for the fixed data,
\begin{equation}\label{eq:dual-joint}
\P(\text{all four equations hold})\le 2^{-2|I|+1}2^{-2|I|+3}=2^{-4|I|+4}.
\end{equation}

There are $16^{|I|}$ choices for $(U,V)$ and $O_F(1)$ choices of the auxiliary characters. Each specifies at most one full pair once $(R,B)$ is known, so there is no factor exponential in $|J|$. Every generic pair has affinely spanning reduced rows on $L$ by \eqref{eq:generic-rows}. By \Cref{lem:labels} at most a fraction $16\exp(-|L|/128)$ of all choices of $(U,V)$ fail genericity. The bounds are uniform in the fixed primes and labels. After the comparison in \Cref{lem:law-dual} and averaging over these choices, summing \eqref{eq:dual-joint} gives
$$
\E_*\#\{(u,v)\in W_2(x)^2\mid (u,v)\text{ is generic}\}\ll_F 16^{|I|}2^{-4|I|+4}+16^rq^{-N/3}.
$$
Since $16^{|I|}2^{-4|I|+4}=16$, this proves \eqref{eq:goodpairs}. Restricting the sum to the nongeneric choices and adding \eqref{eq:dual-exception} gives
\begin{align*}
\begin{split}
&\P_*\bigl(W_2(x)\text{ contains an independent nongeneric pair}\bigr)\\
&\qquad\ll_F n^{-1/600}+16^{|I|}e^{-|L|/128}2^{-4|I|+4}+q^{-N/3}\ll_F n^{-1/600}
\end{split}
\end{align*}
by \eqref{eq:lengths} and the error estimate in \Cref{subsec:counting}. This proves \eqref{eq:badpair}.
\end{proof}

\section{Differences of cocycles on a product of primes}\label{sec:differences}

The main result of this section is \Cref{lem:bilinear}, which provides the cancellation estimate needed in the proof of \Cref{prop:cancellation}. We return to the original grid $\mathcal X$ over $F$ and fix the orientations once and for all. The extra labels of \Cref{sec:ramified} will no longer be used.

The obstruction to a prescribed lift is naturally defined only where that lift exists. Passing to a free group allows us to take differences on the entire product and to keep the conditions for descent as separate equations.

Fix a generic pair $u,v$ and a level $2\le m\le M$. By genericity we can relabel $m+1$ distinct large coordinates in $I$ so that
\begin{equation}\label{eq:chosen}
(u_i,v_i)=(0,0)\quad(1\le i\le m-1),\qquad (u_m,v_m)=(1,0),\qquad (u_{m+1},v_{m+1})=(0,1).
\end{equation}
Hold all other coordinates fixed. Write $Y_i:=x_i$ for $i\le m-1$, $P:=x_m$ and $B:=x_{m+1}$. We work on $\mathcal Y\times\mathcal P\times\mathcal B$, where $\mathcal Y:=\prod_{i\le m-1}\mathcal X_i$, $\mathcal P:=\mathcal X_m$ and $\mathcal B:=\mathcal X_{m+1}$. We suppress the fixed coordinates in $x=(Y,P,B)$.

The $Y_i$ supply the $m-1$ factors of two needed to divide by $2^{m-1}$ in \eqref{eq:obstruction}. We will use two choices of $P$ to construct a quadratic character and evaluate it at primes above $B$. To see why the primes play different roles, suppose $u,v\in W_m(x)$ and choose $z\in Z_m(x)$ realizing $u$. Substituting \eqref{eq:chosen} into \eqref{eq:artin} gives
$$
\Art_{m,x}(u,v)=\beta\biggl(\Pi_{m,m+1}(z)+\sum_{\substack{j\in I\\j>m+1}}v_j\Pi_{m,j}(z)\biggr).
$$
The obstruction at $P$ drops out, whereas the one at $B$ has coefficient one. The other terms may still depend on both primes through $z$. More importantly, a lift realizing $u$ at one value of $Y$ may fail to exist at another. We first separate the formulas for the cocycles from the conditions for their existence.

\subsection{A common presentation}\label{subsec:free}
Consider replacing $x_i=\pi$ by $x_i'=\pi'$ while keeping the $i$th inertia value $t_i\in A_m$ fixed. On a group containing both inertia generators we prescribe the two sets of values as follows.
$$
\begin{array}{c|cc}
 & \sigma_\pi & \sigma_{\pi'}\\
\hline
x_i=\pi & t_i & 0\\
x_i'=\pi' & 0 & t_i
\end{array}
$$
The zero entries impose the unramified condition at the unused prime. The relations of the Galois group then have to be checked for each prescription.

The generating set below generalizes the one in Koymans-Pagano-Shusterman \cite[Proposition~2.3]{KPS}. Their single generator $\Frob_q$ detects the constant character. Here the Frobenius elements at the primes of $S$ detect all of $\mathcal U$. Let $\Sigma$ be the set of all primes that can occur in $D_x$ on the grid, including $Q$. Let $G$ be the maximal pro-$2$ quotient of $G_F$ unramified outside $\Sigma\cup S$. A set of topological generators is
\begin{equation}\label{eq:free-generators}
\{\sigma_\pi\mid\pi\in\Sigma\}\ \cup\ \{\Frob_a\mid a\in S\}.
\end{equation}
To verify the assertion, consider the continuous homomorphisms $G\to\F_2$. By \Cref{lem:classes} there is a basis $(h_s)_{s\in S}$ of $\mathcal U$ dual to the classes of $S$. For $\pi,\pi'\in\Sigma$ and $s,a\in S$, the inertia formula \eqref{eq:inertia-parity} applied to \eqref{eq:rep} and the choice of Frobenius lifts at $S$ give
\begin{equation}\label{eq:generator-pairing}
\begin{pmatrix}
\chi_\pi(\sigma_{\pi'}) & \chi_\pi(\Frob_a)\\
h_s(\sigma_{\pi'}) & h_s(\Frob_a)
\end{pmatrix}
=\begin{pmatrix}
\ind_{\{\pi=\pi'\}} & 0\\
0 & \ind_{\{s=a\}}
\end{pmatrix}.
\end{equation}
Given a character $\chi:G\to\F_2$, subtract $\sum_{\pi\in\Sigma}\chi(\sigma_\pi)\chi_\pi$. The remaining ramification divisor is supported on $S$ and has zero class in $H$ by \eqref{eq:kummer}. Since the classes of $S$ form a basis, the divisor is zero. The difference therefore belongs to $\mathcal U$, and \eqref{eq:generator-pairing} gives the expansion
$$
\chi=\sum_{\pi\in\Sigma}\chi(\sigma_\pi)\chi_\pi+\sum_{s\in S}\chi(\Frob_s)h_s.
$$
In particular, only the zero character vanishes on all the proposed generators. If the closed subgroup they generate were proper in $G$, its image would be proper in some finite $2$-group quotient. Every maximal subgroup of a finite $2$-group is normal of index two, so this would give a nonzero quadratic character vanishing on all the generators.

Let $\widetilde G$ be the \emph{free pro-$2$ group} on the generators in \eqref{eq:free-generators}. Thus an arbitrary choice of their images in a finite $2$-group extends uniquely to a continuous homomorphism from $\widetilde G$. Passing to inverse limits gives the same property for pro-$2$ targets. Write $\mathcal R$ for the kernel in
$$
1\longrightarrow\mathcal R\longrightarrow\widetilde G\longrightarrow G\longrightarrow1.
$$
Use the same notation for free generators and their images. Fix lifts $\widetilde{\Frob}_\pi$ for $\pi\in\Sigma$ and $\widetilde\sigma_a$ for $a\in S$ in $\widetilde G$. These choices and the set of \emph{test elements}
\begin{equation}\label{eq:tests}
\mathcal D:=\mathcal R\cup\{\widetilde\sigma_a\mid a\in S\}\cup\{\widetilde{\Frob}_Q\}
\end{equation}
are common to the grid. All the characters in \eqref{eq:rho} and \eqref{eq:grid} are pulled back to $\widetilde G$.

An \emph{assignment} for $w\in\{u,v\}$ is a tuple $t$ indexed by the disjoint union $[r]\sqcup S$. It consists of values $t_j\in A_m$ with $\bar t_j=w_j$ for $j\in[r]$ and arbitrary values $t_a\in A_m$ for $a\in S$. For such an assignment $t$ define the cocycle $z_{x,t}$ on $\widetilde G$ with multiplier $\rho_x$ by
\begin{equation}\label{eq:assignment}
z_{x,t}(\Frob_a):=t_a,\qquad
z_{x,t}(\sigma_\pi):=
\begin{cases}
t_j & \pi=x_j\text{ for some }j\in[r],\\
0 & \text{otherwise}.
\end{cases}
\end{equation}
To see that this defines a unique continuous cocycle, send each free generator $\gamma$ to the matrix
$$
M_\gamma:=\begin{pmatrix}\rho_x(\gamma)&z_{x,t}(\gamma)\\0&1\end{pmatrix}\in\mathrm{GL}_2(A_m).
$$
The translations in $A_m$ and the image of $\rho_x$ modulo $2^m$ are finite $2$-groups. Hence these matrices generate a finite $2$-group, and freeness extends the assignment uniquely to a representation as in \Cref{rmk:matrices}. The multiplier of the resulting homomorphism agrees with $\rho_x$ on the generators and hence on all of $\widetilde G$. We keep the tuple $t$ fixed at every vertex. The resulting function $z_{x,t}$ varies with $x$, both through $\rho_x$ and through the selection of active inertia generators in \eqref{eq:assignment}.

\begin{lemma}\label[lemma]{lem:descent}
An assignment for $w$ gives a member of $Z_m(x)$ realizing $w$ if and only if $z_{x,t}(g)=0$ for all $g\in\mathcal D$. This identifies the set of successful assignments with the fiber over $w$ of the map in \eqref{eq:W}.
\end{lemma}

\begin{proof}
The multiplier already factors through $G$. For $g\in\widetilde G$ and $h\in\mathcal R$ the cocycle identity \eqref{eq:cocycle} gives
$$
z_{x,t}(gh)-z_{x,t}(g)=\rho_x(g)z_{x,t}(h),\qquad \rho_x(g)\in A_m^\times.
$$
Thus $z_{x,t}$ is constant on the cosets of $\mathcal R$ precisely when it vanishes on $\mathcal R$. This is the condition for \emph{descent} to $G$. After descent, write $z$ for the pullback to $G_F$. The inertia values at primes of $\Sigma$ outside $D_x$ vanish by \eqref{eq:assignment}. Outside $\Sigma\cup S$ the inertia groups map trivially to $G$ by construction.

At $Q$ the assignment gives $z(\sigma_Q)=0$. In the pro-$2$ quotient, inertia is generated by the image of $\sigma_Q$ and the unramified quotient is generated by the image of $\Frob_Q$. Applying the same description of inertia at $S$, we obtain
\begin{align*}
\begin{split}
z|_{I_a}=0&\quad\Longleftrightarrow\quad z_{x,t}(\widetilde\sigma_a)=0\qquad(a\in S),\\
z|_{D_Q}=0&\quad\Longleftrightarrow\quad z_{x,t}(\widetilde{\Frob}_Q)=0.
\end{split}
\end{align*}
These are exactly the remaining tests in \eqref{eq:tests}. Once they hold, the inertia vector of $z$ is $(\bar t_j)_{j\in[r]}=w$.

Conversely the matrix representation of any realizing cocycle $z$ has finite $2$-group image and is unramified outside $D_x$, so it factors through $G$. Its pullback to $\widetilde G$ passes all three groups of tests. The inverse map to the construction is
$$
z\longmapsto\bigl((z(\sigma_{x_j}))_{j\in[r]},(z(\Frob_a))_{a\in S}\bigr),
$$
since \eqref{eq:assignment} then recovers the values on every generator.
\end{proof}

\subsection{The highest difference}\label{subsec:difference}
At level $m=2$ we have one varying prime $Y_1$. Choose two distinct values $Y_1^0,Y_1^1$ and keep $P,B,t$ fixed. The two multipliers agree modulo two by \eqref{eq:rho}. Since $t_1$ is even by \eqref{eq:chosen}, the reductions of the cocycles agree on every generator and hence on the whole free group. In particular,
$$
z_{(Y^0,P,B),t}(g)-z_{(Y^1,P,B),t}(g)\in2A_2\qquad(g\in\widetilde G).
$$
There are two sources of this factor of two. Consider a letter following a prefix $a$ in a word. If the two multipliers at $a$ have opposite signs, the contributions of a letter $\sigma_P$ have difference
$$
\bigl(\rho_{(Y^0,P,B)}(a)-\rho_{(Y^1,P,B)}(a)\bigr)t_m=2\rho_{(Y^0,P,B)}(a)t_m.
$$
For an assignment for $u$, division by two gives $\bar\rho(a)u_m=\bar\rho(a)$. A letter $\sigma_B$ in the same position gives $\bar\rho(a)u_{m+1}=0$. In contrast, a letter $\sigma_{Y_1^0}$ contributes only at the first endpoint. Its contribution $\rho_{(Y^0,P,B)}(a)t_1$ is even because $t_1$ itself is even, regardless of the signs of the multipliers.

For $Y^0,Y^1\in\mathcal Y$ and $\alpha\in\{0,1\}^{m-1}$ set $Y^\alpha:=(Y_i^{\alpha_i})_{i\le m-1}$ and $|\alpha|:=\sum_i\alpha_i$. The notation $Y^0,Y^1$ also denotes the two constant vertices. For these two endpoints put $\eta_i:=\chi_{Y_i^0}+\chi_{Y_i^1}$. Define the difference at $g\in\widetilde G$ by
\begin{equation}\label{eq:cube-difference}
\Delta_{Y^0,Y^1}z_{P,B,t}(g):=\sum_{\alpha\in\{0,1\}^{m-1}}(-1)^{|\alpha|}z_{(Y^\alpha,P,B),t}(g).
\end{equation}
To see why we take $m-1$ differences, first consider a term in which only the multiplier varies with $Y$. For $a\in\widetilde G$, changing $Y_i^0$ to $Y_i^1$ multiplies $\rho_x(a)$ by $(-1)^{\eta_i(a)}$. Reading each $\eta_i(a)$ as $0$ or $1$, we have the integer identity
\begin{equation}\label{eq:sign-product}
\sum_{\alpha\in\{0,1\}^{m-1}}(-1)^{|\alpha|+\sum_i\alpha_i\eta_i(a)}=\prod_{i=1}^{m-1}\bigl(1-(-1)^{\eta_i(a)}\bigr)=2^{m-1}\prod_{i=1}^{m-1}\eta_i(a).
\end{equation}
Thus $m-1$ differences give precisely the factor $2^{m-1}$ in \eqref{eq:obstruction} when $\eta_i(a)=1$ for every $i$. One more difference of this kind would kill the term modulo $2^m$. The product that remains after division will tell us which conjugates of inertia detect ramification in \Cref{lem:ramification}. We first have to account for the terms in which the value assigned to a generator also varies.

\begin{prop}\label[prop]{lem:difference}
For every assignment $t$ for $u$ or $v$ and every $g\in\widetilde G$, the difference $\Delta_{Y^0,Y^1}z_{P,B,t}(g)$ belongs to $2^{m-1}A_m$. Define its \emph{normalized difference} by
\begin{equation}\label{eq:diff-quotient}
\nabla_{Y^0,Y^1}z_{P,B,t}(g):=2^{1-m}\Delta_{Y^0,Y^1}z_{P,B,t}(g)\in A,
\end{equation}
where division means the inverse of $A\xrightarrow{\ \cdot2^{m-1}\ }2^{m-1}A_m$. For an assignment for $u$ this function is independent of $B$ and we write it as $\nabla^t_{Y^0,Y^1;P}$. For an assignment for $v$ it is independent of $P$ and we write $\nabla^t_{Y^0,Y^1;B}$.

On $\bigcap_{i=1}^{m-1}\ker\eta_i$ the normalized difference is a cocycle with multiplier $\bar\rho$, so its composition with $\beta$ is additive. Moreover, for $Y^2\in\mathcal Y$ and an assignment for $u$,
\begin{equation}\label{eq:telescope}
\sum_{\alpha\in\{1,2\}^{m-1}}\nabla^t_{Y^0,Y^\alpha;P}(g)=\nabla^t_{Y^1,Y^2;P}(g).
\end{equation}
The same identity holds for an assignment for $v$ with $B$ in place of $P$.
\end{prop}

\begin{proof}
Consider first a finite word in the free generators and their inverses. Appending a letter to a prefix $a$, we obtain from \eqref{eq:cocycle}
$$
z_{x,t}(a\gamma^{\pm1})-z_{x,t}(a)=
\begin{cases}
\rho_x(a)z_{x,t}(\gamma) & \text{for }\gamma,\\
-\rho_x(a\gamma^{-1})z_{x,t}(\gamma) & \text{for }\gamma^{-1}.
\end{cases}
$$
It thus suffices to consider terms $\pm\rho_x(a)z_{x,t}(\gamma)$ with $\gamma$ a positive generator and $a$ a prefix independent of $x$. For inverse letters the prefix includes the inverse. By \eqref{eq:grid} and \eqref{eq:rho} we have
\begin{equation}\label{eq:signvariation}
\rho_{(Y^\alpha,P,B)}(a)=\rho_{(Y^0,P,B)}(a)\prod_{i=1}^{m-1}(-1)^{\alpha_i\eta_i(a)}.
\end{equation}

If the generator value is independent of $Y$, then \eqref{eq:signvariation} and \eqref{eq:sign-product} give its contribution to \eqref{eq:cube-difference} as
$$
\pm 2^{m-1}\rho_{(Y^0,P,B)}(a)z_{(Y^0,P,B),t}(\gamma)\prod_{i=1}^{m-1}\eta_i(a).
$$
After division by $2^{m-1}$ the multiplier reduces to $\bar\rho(a)$, independent of $P,B$, and only the generator value modulo two remains. For an assignment for $u$ and any $\pi\in\mathcal B$, \eqref{eq:assignment} gives
$$
\overline{z_{(Y^0,P,B),t}(\sigma_\pi)}=\ind_{\{\pi=B\}}u_{m+1}=0.
$$
Thus even if $\gamma$ is the inertia generator at a candidate for $B$, the resulting term is independent of $B$. The same argument applies to $P$ for an assignment for $v$.

Now take $\gamma=\sigma_\pi$ with $\pi\in\mathcal X_j$ and $j\le m-1$. In the $j$th coordinate the generator value may change with the endpoint. The other $m-2$ coordinates supply a factor $2^{m-2}$ by \eqref{eq:sign-product}. Thus the contribution to \eqref{eq:cube-difference} is
\begin{equation}\label{eq:moving-inertia}
\pm 2^{m-2}\rho_{(Y^0,P,B)}(a)t_j\bigl(\ind_{\{\pi=Y_j^0\}}-(-1)^{\eta_j(a)}\ind_{\{\pi=Y_j^1\}}\bigr)\prod_{i\ne j}\eta_i(a).
\end{equation}
The missing factor of two comes from $t_j\in2A_m$ by \eqref{eq:chosen}. Since $m\ge2$, any two choices of $t_j/2$ differ by an element of $2^{m-1}A_m\subseteq2A_m$. Dividing \eqref{eq:moving-inertia} by $2^{m-1}$ therefore gives the well-defined element
$$
\bar\rho(a)\,\overline{t_j/2}\bigl(\ind_{\{\pi=Y_j^0\}}+\ind_{\{\pi=Y_j^1\}}\bigr)\prod_{i\ne j}\eta_i(a)\in A,
$$
independent of both $P$ and $B$. The calculation proves divisibility and the asserted independence for finite words. The finite words are dense in $\widetilde G$ and the maps have finite discrete targets. Hence both conclusions hold on $\widetilde G$ by continuity. This also shows precisely why we demanded zero in $A$ at each of the $m-1$ coordinates. In the dual number case, a value reducing to $\epsilon$ modulo two vanishes in $k$ but need not be divisible by two.

If $g\in\bigcap_i\ker\eta_i$, all multipliers at $g$ coincide by \eqref{eq:signvariation}. Summing the cocycle rule over the vertices in \eqref{eq:cube-difference} gives, for every $h\in\widetilde G$,
\begin{align*}
\begin{split}
\Delta_{Y^0,Y^1}z_{P,B,t}(gh)&=\Delta_{Y^0,Y^1}z_{P,B,t}(g)+\rho_{(Y^0,P,B)}(g)\Delta_{Y^0,Y^1}z_{P,B,t}(h),\\
\nabla_{Y^0,Y^1}z_{P,B,t}(gh)&=\nabla_{Y^0,Y^1}z_{P,B,t}(g)+\bar\rho(g)\nabla_{Y^0,Y^1}z_{P,B,t}(h).
\end{split}
\end{align*}
The second line follows by division as in \eqref{eq:diff-quotient}. Since $\red(\bar\rho(g))=1$ and $\beta$ factors through $k$, composition with $\beta$ gives an additive character on the common kernel.

For the identity with three endpoints, the one-coordinate calculation before division is
$$
\bigl(z(Y_i^0)-z(Y_i^1)\bigr)-\bigl(z(Y_i^0)-z(Y_i^2)\bigr)=-\bigl(z(Y_i^1)-z(Y_i^2)\bigr),
$$
where the other variables are held fixed. Applying this identity in all $m-1$ coordinates gives
$$
\sum_{\alpha\in\{1,2\}^{m-1}}(-1)^{\#\{i\mid\alpha_i=2\}}\Delta_{Y^0,Y^\alpha}z_{P,B,t}(g)=(-1)^{m-1}\Delta_{Y^1,Y^2}z_{P,B,t}(g).
$$
Each full difference is divisible by $2^{m-1}$. Only now do we divide by $2^{m-1}$ and drop all the signs in $A$, giving \eqref{eq:telescope}.
\end{proof}

\subsection{Recovering the last vertex}\label{subsec:last}
So far all our differences have been defined on the free group. We now relate them to the conditions for descent. Fix a nonempty ordered list of assignments for each of $u$ and $v$, allowing repetitions. Such lists will arise when we expand powers of a count in \Cref{subsec:interpolation}. Let $E$ be the event on $\mathcal Y\times\mathcal P\times\mathcal B$ that every assignment in both lists passes all tests of \Cref{lem:descent}.

On a cube with endpoints $Y^0,Y^1$ define the two events
\begin{align*}
\begin{split}
E_u&:=\{(Y^0,Y^1,P)\mid \nabla^t_{Y^0,Y^1;P}(g)=0\text{ for all }g\in\mathcal D\text{ and all listed }t\text{ for }u\},\\
E_v&:=\{(Y^0,Y^1,B)\mid \nabla^t_{Y^0,Y^1;B}(g)=0\text{ for all }g\in\mathcal D\text{ and all listed }t\text{ for }v\}.
\end{split}
\end{align*}
The variables in these definitions are justified by \Cref{lem:difference}. An individual test for $u$ at a vertex can depend on $B$ through the multiplier. Its normalized difference over the cube is independent of $B$.

\Needspace{3\baselineskip}
\begin{lemma}\label[lemma]{lem:last}
We have
\begin{align}\label{eq:last}
\begin{split}
\prod_{\alpha\in\{0,1\}^{m-1}}\ind_E(Y^\alpha,P,B)
&=\ind_{E_u}(Y^0,Y^1,P)\ind_{E_v}(Y^0,Y^1,B)\\
&\quad\cdot\prod_{\alpha\in\{0,1\}^{m-1}\setminus\{(1,\ldots,1)\}}\ind_E(Y^\alpha,P,B).
\end{split}
\end{align}
\end{lemma}

\begin{proof}
If a vertex indexed by $\alpha\ne(1,\ldots,1)$ fails a test, both sides of \eqref{eq:last} vanish. Otherwise fix $g\in\mathcal D$ and a listed assignment $t$. All terms but the last in \eqref{eq:cube-difference} vanish, so by \Cref{lem:difference}
$$
(-1)^{m-1}z_{(Y^1,P,B),t}(g)=\Delta_{Y^0,Y^1}z_{P,B,t}(g)\in2^{m-1}A_m.
$$
Using the isomorphism in \eqref{eq:diff-quotient} we conclude that
$$
z_{(Y^1,P,B),t}(g)=0\quad\Longleftrightarrow\quad
\begin{cases}
\nabla^t_{Y^0,Y^1;P}(g)=0 & \text{if }t\text{ is listed for }u,\\
\nabla^t_{Y^0,Y^1;B}(g)=0 & \text{if }t\text{ is listed for }v.
\end{cases}
$$
Requiring these equivalences for every test and assignment gives \eqref{eq:last}, even when some vertices coincide.
\end{proof}

For fixed endpoints, $E_u$ and $E_v$ cut out a product of subsets of $\mathcal P$ and $\mathcal B$. We can replace the condition at $Y^1$ by membership in this product because we have retained the tests at all the other vertices. The remaining indicators in \eqref{eq:last} can still couple $P$ and $B$. With $Y^0$ fixed, however, each of them omits at least one coordinate $Y_i^1$. In \Cref{subsec:box2} we use this omission to remove those indicators while retaining the two separate restrictions.

\subsection{Ramification of the resulting characters}\label{subsec:resulting}
Fix one listed assignment $t$ for $u$ and two points $Y^1,Y^2\in\mathcal Y$ with $Y_i^1\ne Y_i^2$ for all $i$. These are the two endpoints used to define the characters in the final sum. From now on the $\eta_i$ refer to this pair of endpoints. Put
\begin{equation}\label{eq:K}
\eta_i:=\chi_{Y_i^1}+\chi_{Y_i^2},\qquad K:=F\bigl(\sqrt{f_{Y_i^1}f_{Y_i^2}}\mid i\in[m-1]\bigr).
\end{equation}
For the cube $\prod_{i=1}^{m-1}\{Y_i^1,Y_i^2\}$, $K$ plays the role of the field denoted by $F(C)$ in Koymans-Pagano-Shusterman \cite[Section~1.2]{KPS}. We use $K$ here since $C$ denotes our base curve. Under \eqref{eq:square-characters}, $\eta_i$ corresponds to $f_{Y_i^1}f_{Y_i^2}$. The primes $Y_i^1,Y_i^2$ have the same class, so the auxiliary valuations in \eqref{eq:rep} cancel modulo two. The pairs for different $i$ are disjoint by \Cref{subsec:grid}. Thus for every nonempty $J_0\subseteq[m-1]$,
$$
\Ram\biggl(\sum_{i\in J_0}\eta_i\biggr)=\bigcup_{i\in J_0}\{Y_i^1,Y_i^2\}.
$$
In particular the characters are independent and no nonzero combination is constant. By \eqref{eq:K} we obtain
\begin{equation}\label{eq:cube-galois}
G_K=\bigcap_{i=1}^{m-1}\ker\eta_i\subset G_F,\qquad \Gal(K/F)\xrightarrow{\ \sim\ }\F_2^{m-1},\quad a\longmapsto(\eta_i(a))_{i=1}^{m-1}.
\end{equation}
Thus $[K:F]=2^{m-1}$ and $K/F$ is geometric, since any nontrivial extension of constants inside this $2$-extension would contain the quadratic constant extension.

On the common kernel in $\widetilde G$, \Cref{lem:difference} gives an additive character after composition with $\beta$. We compare two choices of $P$ to cancel the inertia contributions of the fixed branch primes. Even at $P$ itself there is a subtlety. The value assigned to $\sigma_P$ is constant on the cube, so
$$
z_{(Y^\alpha,P,B),t}(\sigma_P)=t_m\quad\text{for all }\alpha\in\{1,2\}^{m-1}\quad\Longrightarrow\quad \nabla^t_{Y^1,Y^2;P}(\sigma_P)=0.
$$
A conjugate $a\sigma_Pa^{-1}$ can represent inertia at a different prime of $K$ above $P$. Its cocycle value involves the multiplier at $a$, and the variation of this multiplier will give the required ramification.

\begin{lemma}\label[lemma]{lem:ramification}
Suppose $P,P'\in\mathcal P$ are distinct and $\nabla^t_{Y^1,Y^2;P}$ and $\nabla^t_{Y^1,Y^2;P'}$ vanish on $\mathcal R$. Then the sign character on $\bigcap_i\ker\eta_i\subset\widetilde G$ given by
\begin{equation}\label{eq:xi}
\xi_{P,P'}:=(-1)^{\beta(\nabla^t_{Y^1,Y^2;P}+\nabla^t_{Y^1,Y^2;P'})}
\end{equation}
defines a quadratic character of $G_K$. It ramifies at some prime above $P$ and at some prime above $P'$, and is unramified away from primes over $P,P'$, the $Y_i^1,Y_i^2$ and $S$. For fixed $P'$, the product of the characters for any two distinct $P_1,P_2\ne P'$ is geometric and nontrivial. The genus of $K$ and the genera of the quadratic extensions defined by these characters and products are $O_F(2^{m-1} n)$.
\end{lemma}

\begin{proof}
By \Cref{lem:difference} the exponent in \eqref{eq:xi} is additive on the common kernel. Each $\eta_i$ factors through $G$, so this kernel contains $\mathcal R$. By hypothesis the exponent vanishes on $\mathcal R$. It therefore descends to the subgroup of $G$ fixing $K$, and inflation along $G_K\to G$ gives a character of $G_K$.

Let $\pi\in\Sigma$ be outside the $2(m-1)$ primes in \eqref{eq:K}. Since $\pi$ is unramified in $K$, the conjugates $a\sigma_\pi a^{-1}$ for $a\in\widetilde G$ lie in the common kernel and their images in $G$ account for the pro-$2$ tame inertia generators at all primes above $\pi$. The cocycle law gives
\begin{equation}\label{eq:conjugate-inertia}
z_{x,t}(a\sigma_\pi a^{-1})=(1-\rho_x(\sigma_\pi))z_{x,t}(a)+\rho_x(a)z_{x,t}(\sigma_\pi).
\end{equation}
The coefficient $1-\rho_x(\sigma_\pi)$ is constant on the cube in $Y$ and belongs to $\{0,2\}$. Thus by \Cref{lem:difference} the first term of \eqref{eq:conjugate-inertia} contributes
$$
(1-\rho_x(\sigma_\pi))\Delta_{Y^1,Y^2}z_{P,B,t}(a)\in2\cdot2^{m-1}A_m=\{0\}.
$$
The inertia value in the second term is fixed on the cube. Applying \eqref{eq:sign-product} to the multiplier in that term and dividing as in \eqref{eq:diff-quotient} gives
\begin{equation}\label{eq:conjugate-difference}
\nabla^t_{Y^1,Y^2;P}(a\sigma_\pi a^{-1})=\bar\rho(a)\,\overline{z_{x,t}(\sigma_\pi)}\prod_{i=1}^{m-1}\eta_i(a),
\end{equation}
where $x$ may be any vertex with the indicated $P$. Replace $P$ by $P'$ at the same vertex to obtain $x'$. By \eqref{eq:assignment} and \eqref{eq:chosen}, only the two entries at $P,P'$ can change, and $u_m=1$. Hence
\begin{equation}\label{eq:paired-inertia}
\overline{z_{x,t}(\sigma_\pi)}+\overline{z_{x',t}(\sigma_\pi)}=\ind_{\{\pi=P\}}+\ind_{\{\pi=P'\}}\quad\text{in }A.
\end{equation}
Since $\red(\bar\rho(a))=1$ and $\beta(1)=1$, substituting \eqref{eq:conjugate-difference} and \eqref{eq:paired-inertia} into \eqref{eq:xi} gives
\begin{equation}\label{eq:inertia-sign}
\xi_{P,P'}(a\sigma_\pi a^{-1})=(-1)^{(\ind_{\{\pi=P\}}+\ind_{\{\pi=P'\}})\prod_{i=1}^{m-1}\eta_i(a)}.
\end{equation}
By \eqref{eq:cube-galois} we can choose $a$ above $(1,\ldots,1)$. Then \eqref{eq:inertia-sign} gives ramification over both $P$ and $P'$. At every other $\pi$ under consideration the sign is one for every $a$. Primes outside $\Sigma\cup S$ are already unramified by construction.

In fact the descent hypothesis forces $P$ and $P'$ to split completely in $K$. Take $\pi\in\{P,P'\}$. The tame relation of \Cref{subsec:galois} holds after descent and $q^{\deg\pi}$ is odd. Hence
\begin{align*}
\begin{split}
\xi_{P,P'}\bigl(a\widetilde{\Frob}_\pi\sigma_\pi\widetilde{\Frob}_\pi^{-1}a^{-1}\bigr)
&=\xi_{P,P'}(a\sigma_\pi a^{-1})^{q^{\deg\pi}}\\
&=\xi_{P,P'}(a\sigma_\pi a^{-1}).
\end{split}
\end{align*}
Choose $a$ as above. By \eqref{eq:inertia-sign} the common value is $-1$, so $\eta_i(a\widetilde{\Frob}_\pi)=1=\eta_i(a)$ for every $i$. Thus $\eta_i(\Frob_\pi)=0$ for all $i$, and \eqref{eq:cube-galois} shows that $\Frob_\pi$ fixes $K$. Now the primes over $\pi$ correspond bijectively to the vectors in $\F_2^{m-1}$, and only $(1,\ldots,1)$ gives ramification.

For a fixed $P'$ and distinct $P_1,P_2$ different from $P'$, the same choice of $a$ gives
$$
(\xi_{P_1,P'}\xi_{P_2,P'})(a\sigma_{P_1}a^{-1})=(-1)\cdot 1=-1.
$$
Thus the product is ramified, so it is nontrivial and geometric.

It remains to bound the genera. For a tame geometric extension $L_2/L_1$, the contribution of each prime $v$ to the ramification term in Riemann-Hurwitz satisfies
\begin{equation}\label{eq:tame-degree-bound}
\sum_{w\mid v}(e(w/v)-1)\deg w\le\sum_{w\mid v} e(w/v)\deg w=[L_2:L_1]\deg v.
\end{equation}
The possible branch primes on $F$ have total degree $O_F(n)$. Indeed, each endpoint contributes at most $n$, the primes chosen from $\mathcal P$ have degree at most $n$ each, and $\sum_{s\in S}\deg s=O_F(\log n)$ by \Cref{subsec:aux}. Their inverse images in $K$ thus have total degree $O_F(2^{m-1}n)$. For a quadratic extension $K'/K$ in the statement, write $g_{K'}$ and $g_K$ for the respective genera. Applying \eqref{eq:tame-degree-bound} in Riemann-Hurwitz for $K/F$ and $K'/K$ gives
\begin{align*}
\begin{split}
2g_K-2&=2^{m-1}(2g_C-2)+O_F(2^{m-1}n),\\
2g_{K'}-2&=2(2g_K-2)+O_F(2^{m-1}n).
\end{split}
\end{align*}
This proves the asserted genus bounds.
\end{proof}

\subsection{A bilinear estimate}\label{subsec:bilinear}
We use the large sieve argument of Koymans-Pagano-Shusterman \cite[Lemma~7.6]{KPS}. Here \Cref{lem:ramification} rules out every exceptional off-diagonal correlation. The lifting conditions will restrict both sets of primes, so we allow arbitrary subsets and normalize by the original sizes.

\begin{thm}\label[thm]{lem:bilinear}
Let $\mathcal P_0\subset\mathcal P$ consist of primes for which $\nabla^t_{Y^1,Y^2;P}$ vanishes on $\mathcal R$, or any subset of them. Let $\mathcal B_0\subset\mathcal B$ be any subset of the primes splitting completely in $K$. For $B\in\mathcal B_0$ use the prime $w_B$ of $K$ specified by the fixed decomposition group. For $P'\in\mathcal P_0$ and complex coefficients of modulus at most one,
\begin{equation}\label{eq:bilinear}
\frac{1}{|\mathcal P||\mathcal B|} \biggl|\sum_{P\in\mathcal P_0\setminus\{P'\}}\ \sum_{B\in\mathcal B_0} a_P b_B\,\xi_{P,P'}(w_B)\biggr|\le q^{-N/8}
\end{equation}
for all sufficiently large $n$ depending only on $F$, uniformly in $2\le m\le M$.
\end{thm}

\begin{proof}
Assume $\mathcal B_0\ne\varnothing$ and fix $B\in\mathcal B_0$. By complete splitting the chosen primes above $\mathcal B_0$ are distinct and have degree $\deg B$. Other primes of $K$ of this degree may ramify, so we extend each character by zero at its ramified primes. Applying the Cauchy-Schwarz step of the cited proof with the coefficients $b_{B_1}$ extended by zero off the chosen primes bounds the square of the left side of \eqref{eq:bilinear} by
\begin{equation}\label{eq:bilinear-square}
\frac{1}{|\mathcal P|^2|\mathcal B|}\sum_{\deg w=\deg B}\biggl|\sum_{P\in\mathcal P_0\setminus\{P'\}}a_P\,\xi_{P,P'}(w)\biggr|^2.
\end{equation}
By \Cref{lem:ramification} and \eqref{eq:primebounds}, each diagonal sum is bounded by
\begin{equation}\label{eq:bilinear-diagonal}
\pi_{\deg B}(K)\ll_F q^{\deg B}/\deg B,
\end{equation}
since $\deg B>N$ and $2^{m-1}\le n^{(\log 2)/1000}$. For $P_1\ne P_2$ the product character is geometric by \Cref{lem:ramification}. Its value can differ from the product of the zero-extended values only at the $O_F(2^{m-1}n)$ primes where both factors ramify. Thus \eqref{eq:primebounds} gives
\begin{align}\label{eq:bilinear-off-diagonal}
\begin{split}
\sum_{\deg w=\deg B}\xi_{P_1,P'}(w)\xi_{P_2,P'}(w)
&=\sum_{\deg w=\deg B}(\xi_{P_1,P'}\xi_{P_2,P'})(w)+O_F(2^{m-1}n)\\
&\ll_F 2^{m-1}nq^{\deg B/2}.
\end{split}
\end{align}
Using \eqref{eq:bilinear-diagonal}, \eqref{eq:bilinear-off-diagonal} and \eqref{eq:gridsize}, we obtain
$$
\eqref{eq:bilinear-square}\ll_F |\mathcal P|^{-1}+(\deg B)\,2^{m-1}nq^{-\deg B/2}\ll_F nq^{-N}+2^{m-1}n^2q^{-N/2}.
$$
This is at most $q^{-N/4}$ for large $n$, giving \eqref{eq:bilinear} upon taking square roots. No lower bound on $|\mathcal P_0|$ or $|\mathcal B_0|$ was used.
\end{proof}

\section{Cancellation with the lifting conditions imposed}\label{sec:cancellation}

Fix a grid, an orientation, a generic pair $(u,v)$ and $2\le m\le M$ as in \Cref{prop:cancellation}. Choose $Y,P,B$ as in \eqref{eq:chosen}. To apply \Cref{lem:bilinear} we must be able to specify a set of primes $P$ and a set of primes $B$ separately. The condition $u,v\in W_m(Y,P,B)$ can couple these primes even for fixed $Y$. An arbitrary restriction on $(P,B)$ could, for instance, select just the positive terms of a character sum.

We use Cauchy-Schwarz twice, for different reasons. First we need an identity for the sign. After fixing the generator values by interpolation, we take two choices of each $Y_i$. Multiplying the signs over the resulting cube brings in the difference of \Cref{lem:difference}. At this point every vertex still carries its own lifting conditions. We choose one vertex, called the last, and use the tests at all the others to replace its lifting conditions by separate conditions on $P$ and $B$ via \Cref{lem:last}.

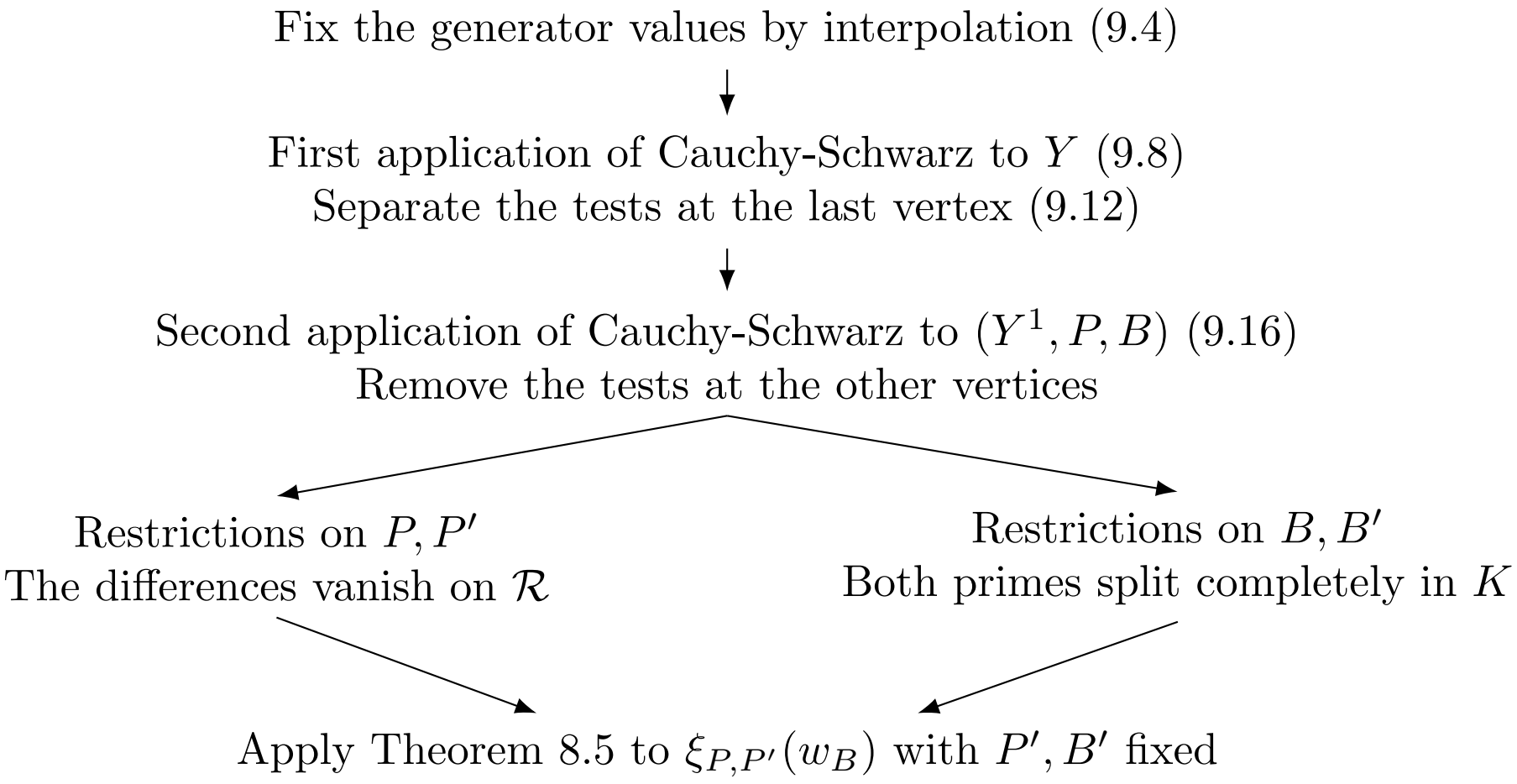
\begin{figure}[htb]
\centering
\begin{tikzpicture}[every node/.style={font=\small,align=center},arr/.style={-{Latex[length=1.7mm]}}]
\node (start) at (0,0) {Fix the generator values by interpolation \eqref{eq:interpolation}};
\node (cube) at (0,-1.2) {First application of Cauchy-Schwarz to $Y$ \eqref{eq:first-box}\\Separate the tests at the last vertex \eqref{eq:phase-factor}};
\node (repeat) at (0,-2.55) {Second application of Cauchy-Schwarz to $(Y^1,P,B)$ \eqref{eq:second-box}\\Remove the tests at the other vertices};
\node (left) at (-3.55,-4.15) {Restrictions on $P,P'$\\The differences vanish on $\mathcal R$};
\node (right) at (3.55,-4.15) {Restrictions on $B,B'$\\Both primes split completely in $K$};
\node (sum) at (0,-5.7) {Apply \Cref{lem:bilinear} to $\xi_{P,P'}(w_B)$ with $P',B'$ fixed};
\draw[arr] (start) -- (cube);
\draw[arr] (cube) -- (repeat);
\draw[arr] (repeat.south) -- (left.north);
\draw[arr] (repeat.south) -- (right.north);
\draw[arr] (left.south) -- ([xshift=-1.5cm]sum.north);
\draw[arr] (right.south) -- ([xshift=1.5cm]sum.north);
\end{tikzpicture}
\caption{The restrictions retained in the proof of \Cref{prop:cancellation}.}
\label{fig:averaging}
\end{figure}

The second application removes the conditions at those other vertices. With $Y^0$ fixed, each of them omits at least one of the variables $Y_i^1$. We can therefore apply Cauchy-Schwarz in a way that keeps the two conditions at the last vertex. We also double $P$ and $B$. Comparing $P$ with $P'$ gives the character of \Cref{lem:ramification}, and comparing $B$ with $B'$ cancels every part of the sign independent of the evaluation prime. The restrictions we retain will ensure that this character descends to $G_K$ and that both evaluation primes split completely in $K$. \Cref{fig:averaging} shows where the two hypotheses of the bilinear estimate enter the argument.

\subsection{Fixing the generator values}\label{subsec:interpolation}
For $w\in\{u,v\}$ write $T_w(x)$ for the number of assignments for $w$ passing all the tests in \eqref{eq:tests}. By \Cref{lem:descent},
\begin{align*}
\begin{split}
T_w(x)&=\sum_{t\text{ for }w}\ind_{\{z_{x,t}(g)=0\text{ for every }g\in\mathcal D\}}\\
&=\#\{z\in Z_m(x)\mid\overline{z(\sigma_i)}=w_i\text{ for every }i\in[r]\}.
\end{split}
\end{align*}
The first expression allows us to fix $t$ while $x$ varies. The second counts a fiber of the map in \eqref{eq:W}. A nonempty fiber is a coset of the kernel, so its size is a power of two. An assignment has $r+|S|$ entries in $A_m$, and $|A_m|\le 2^{2m}$ since $\OO$ has rank at most two over $\Z_2$. Consequently
$$
T_w(x)\in\{0\}\cup\{2^a\mid 0\le a\le 2m(r+|S|)\},\quad T_w(x)>0\ \Longleftrightarrow\ w\in W_m(x).
$$

To remove the multiplicity $T_u(x)T_v(x)$ while keeping the assignments fixed across the cube, we apply the interpolation formula of Koymans-Pagano-Shusterman \cite[proof of Theorem~9.7]{KPS} separately to $u$ and $v$. With
$$
P_m(T):=1-\prod_{a=0}^{2m(r+|S|)}(1-2^{-a}T)=\sum_{d=1}^{2m(r+|S|)+1}c_{m,d}T^d,
$$
we have
\begin{equation}\label{eq:fiber-indicator}
P_m(T_w(x))=\ind_{\{w\in W_m(x)\}},\qquad \sum_d|c_{m,d}|\le 1+\prod_{a\ge0}(1+2^{-a})\le 1+\exp(2).
\end{equation}
A power $T_w(x)^d$ counts ordered lists of $d$ successful assignments for $w$, allowing repetitions. Fix a pair $\mathbf t=(\mathbf t_u,\mathbf t_v)$ of nonempty lists of assignments for $u,v$. Let $E$ be the event of \Cref{subsec:last} that every listed assignment succeeds, now considered on the full grid. Define
$$
f_{\mathbf t}(x):=
\begin{cases}
(-1)^{\Art_{m,x}(u,v)} & x\in E,\\
0 & x\notin E.
\end{cases}
$$
On $E$ we may compute the pairing using any listed assignment $t$ for $u$ by \Cref{prop:artin}. We choose one such $t$ for the entire calculation. Off $E$ no pairing is needed. For fixed lengths $d,e\ge1$ the sum over lists therefore satisfies
\begin{equation}\label{eq:list-count}
\sum_{\substack{\mathbf t=(\mathbf t_u,\mathbf t_v)\\|\mathbf t_u|=d,\ |\mathbf t_v|=e}}f_{\mathbf t}(x)=T_u(x)^dT_v(x)^e\,g_m(x;u,v).
\end{equation}
Summing \eqref{eq:list-count} with weights $c_{m,d}c_{m,e}$ and using \eqref{eq:fiber-indicator} gives
\begin{equation}\label{eq:list-expansion}
g_m(x;u,v)=\sum_{d,e\ge1}c_{m,d}c_{m,e}\sum_{\substack{\mathbf t=(\mathbf t_u,\mathbf t_v)\\|\mathbf t_u|=d,\ |\mathbf t_v|=e}}f_{\mathbf t}(x).
\end{equation}
Here the lengths range up to $\deg P_m$. Since each entry of a list is a choice of $r+|S|$ generator values, the number of pairs of lists of lengths $d,e$ is at most
$$
|A_m|^{(r+|S|)(d+e)}\le 2^{4m(r+|S|)(2m(r+|S|)+1)}=\exp\bigl(O_F(m^2r^2)\bigr).
$$
We used $|S|=O_F(1)$. Average \eqref{eq:list-expansion} over $x$, take absolute values and apply the coefficient bound in \eqref{eq:fiber-indicator}. Bounding the average over the coordinates outside \eqref{eq:chosen} by a maximum, and writing $f$ for $f_{\mathbf t}$, we obtain
\begin{equation}\label{eq:interpolation}
\bigl|\E_{x\in\mathcal X}g_m(x;u,v)\bigr|\le\exp\bigl(O_F(m^2r^2)\bigr)\max\bigl|\E_{Y,P,B} f(Y,P,B)\bigr|.
\end{equation}
The maximum is over the two lists and all values of the fixed coordinates.

\subsection{Differencing in the zero coordinates}\label{subsec:box1}
We will use the following form of repeated Cauchy-Schwarz. Each bounded factor we wish to remove must omit at least one of the variables. The price for removing the factors is that the main function is evaluated at every vertex of a cube.

\begin{lemma}\label[lemma]{lem:box}
Let $z$ range uniformly over a product of $a$ finite sets. Let $f$ and $p_1,\ldots,p_a$ be real functions on this product with $|p_i|\le1$ and $p_i$ independent of the $i$th coordinate. For independent copies $z^0,z^1$, with vertices formed coordinatewise as in \Cref{subsec:difference}, we have
\begin{equation}\label{eq:box}
\biggl|\E_z f(z)\prod_{i=1}^a p_i(z)\biggr|^{2^a}\le \E_{z^0,z^1}\prod_{\alpha\in\{0,1\}^a}f(z^\alpha).
\end{equation}
\end{lemma}

\begin{proof}
For $a\ge2$ apply Koymans-Pagano-Shusterman \cite[Lemma~9.4]{KPS} with $n=a$ and $g=f$. Their cubes are parametrized by ordered pairs $(z^0,z^1)$, so dividing by the size of the product set and raising to the power $2^a$ gives \eqref{eq:box}. For $a=1$ the function $p_1$ is constant, so
$$
|\E_z f(z)p_1(z)|^2\le(\E_z f(z))^2=\E_{z^0,z^1}f(z^0)f(z^1).
$$
\end{proof}

Fix the lists and the other coordinates in \eqref{eq:interpolation}. For $j\in I$ with $j\ge m$, the inertia term in the numerator of \eqref{eq:obstruction} is $c_j(x)t_j$. Although $t_j$ is fixed, $c_j(x)$ can vary with $Y$. Indeed, by \eqref{eq:grid}, for fixed $P,B$ we have
$$
\chi_x(\Frob_j)=\biggl(h_*+\chi_Q+\sum_{k=m}^r\chi_{x_k}\biggr)(\Frob_j)+\sum_{i=1}^{m-1}\chi_{Y_i}(\Frob_j).
$$
Only the final sum depends on $Y$. We partition $\mathcal Y$ according to the array
\begin{equation}\label{eq:frob-array}
\Lambda(Y,P,B):=\bigl(\chi_{Y_i}(\Frob_j)\bigr)_{1\le i\le m-1,\ m\le j\le r}.
\end{equation}
The array fixes $\chi_x(\Frob_j)$ for each $j\ge m$ and hence fixes $c_j(x)$ for such $j\in I$ by \eqref{eq:rho} and \eqref{eq:obstruction}. We impose equality of the two arrays by an indicator, so both endpoints can be sampled independently and uniformly on $\mathcal Y$.

The entry $(i,j)$ of \eqref{eq:frob-array} depends on the vertex $Y^\alpha$ only through $Y_i^{\alpha_i}$. Thus all vertices have the same array precisely when
\begin{equation}\label{eq:arrays}
\bigl(\chi_{Y_i^0}+\chi_{Y_i^1}\bigr)(\Frob_j)=0\qquad(1\le i\le m-1,\ m\le j\le r).
\end{equation}
Let $F_v$ be the event that \eqref{eq:arrays} holds at $j=m+1$, where $x_j=B$, and $F_u$ the event that it holds at all the other $j$. In particular,
$$
\ind_{\{\Lambda(Y^0,P,B)=\Lambda(Y^1,P,B)\}}=\ind_{F_u}(Y^0,Y^1,P)\ind_{F_v}(Y^0,Y^1,B).
$$
The event $F_v$ puts $\Frob_B$ in the kernel of each character $\chi_{Y_i^0}+\chi_{Y_i^1}$. After the second application of Cauchy-Schwarz this will give the splitting condition in \Cref{lem:bilinear}.

\Needspace{4\baselineskip}
\begin{lemma}\label[lemma]{lem:first-box}
For the fixed lists we have
\begin{equation}\label{eq:first-box}
\bigl|\E_{Y,P,B}f\bigr|^{2^{m-1}}\le 2^{(m-1)r(2^{m-1}-1)}\E_{Y^0,Y^1,P,B}\biggl[\ind_{F_u\cap F_v} \prod_{\alpha\in\{0,1\}^{m-1}} f(Y^\alpha,P,B)\biggr].
\end{equation}
\end{lemma}

\begin{proof}
By convexity, the left side of \eqref{eq:first-box} is at most $\E_{P,B}|\E_Y f|^{2^{m-1}}$. Fix $P,B$. For each $i$, declare two choices of $Y_i$ equivalent if they give the same $i$th row of \eqref{eq:frob-array}. There are at most $2^{r-m+1}$ classes per coordinate, and by \eqref{eq:arrays} a cube satisfies these equivalence relations precisely on $F_u\cap F_v$.

For $m\ge3$ apply Koymans-Pagano-Shusterman \cite[Lemma~9.3]{KPS} with $n=m-1$ and complexity at most $2^{r-m+1}$. After normalization and raising to the power $2^{m-1}$, the factor in their bound is at most
\begin{equation}\label{eq:array-holder}
2^{(r-m+1)2^{m-1}}\le 2^{(m-1)r(2^{m-1}-1)}.
\end{equation}
For $m=2$ Cauchy-Schwarz over the classes gives
$$
|\E_Y f|^2\le 2^{r-1}\sum_{\Lambda_0}\bigl|\E_Y f\ind_{\{\Lambda=\Lambda_0\}}\bigr|^2
=2^{r-1}\E_{Y^0,Y^1}\bigl[\ind_{F_u\cap F_v} f(Y^0,P,B)f(Y^1,P,B)\bigr].
$$
Averaging over $P,B$ proves \eqref{eq:first-box}.
\end{proof}

\subsection{The sign on a cube}\label{subsec:phase}
The product on the right of \eqref{eq:first-box} vanishes if any vertex fails the assignment tests. On the other cubes, multiplication of the signs adds the pairings in $\F_2$. To identify this sum, use the assignment $t$ for $u$ selected in \Cref{subsec:interpolation}. On the entire product put
\begin{equation}\label{eq:phase}
\Psi(Y^0,Y^1;P,B):=\beta\biggl(\sum_{\substack{j\in I\\j\ge m}}v_j\nabla^t_{Y^0,Y^1;P}(\widetilde{\Frob}_{x_j})\biggr).
\end{equation}
This formula is meaningful even where the assignment fails, since the normalized difference is defined on $\widetilde G$. Using the events of \Cref{subsec:last} and \Cref{subsec:box1}, define for fixed $Y^0$
\begin{align}\label{eq:retained-phase}
\begin{split}
G_{Y^0}(Y^1,P,B):={}&\ind_{E_u\cap F_u}(Y^0,Y^1,P)\ind_{E_v\cap F_v}(Y^0,Y^1,B)\\
&\cdot(-1)^{\Psi(Y^0,Y^1;P,B)}.
\end{split}
\end{align}
The two indicators impose the differenced tests and the equalities of Frobenius values. We will keep them together with the sign when we apply Cauchy-Schwarz again. The next lemma isolates the remaining dependence on the original lifting conditions.

\begin{lemma}\label[lemma]{lem:phase}
The integrand in \eqref{eq:first-box} satisfies
\begin{equation}\label{eq:phase-factor}
\ind_{F_u\cap F_v}\prod_{\alpha\in\{0,1\}^{m-1}}f(Y^\alpha,P,B)=G_{Y^0}(Y^1,P,B)\prod_{\alpha\ne(1,\ldots,1)}\ind_E(Y^\alpha,P,B),
\end{equation}
where the last product is over $\alpha\in\{0,1\}^{m-1}$ other than $(1,\ldots,1)$. The only term of $\Psi$ that can depend on $B$ is $\beta(\nabla^t_{Y^0,Y^1;P}(\widetilde{\Frob}_B))$.
\end{lemma}

\begin{proof}
The supports agree by \eqref{eq:last}. On the common support put $z_\alpha:=z_{(Y^\alpha,P,B),t}$. All these cocycles descend, so by \Cref{prop:artin} we may compute the pairing at each vertex using $z_\alpha$. Fix $j\in I$ with $j\ge m$. By \eqref{eq:arrays} and \eqref{eq:assignment}, both $c_j(x)$ and $z_\alpha(\sigma_j)=t_j$ are constant on the cube. Thus \eqref{eq:obstruction} gives in $A_m$
\begin{align*}
\begin{split}
2^{m-1}\sum_\alpha(-1)^{|\alpha|}\Pi_{m,j}(z_\alpha)
&=\Delta_{Y^0,Y^1}z_{P,B,t}(\widetilde{\Frob}_{x_j})+c_j(x)t_j\sum_\alpha(-1)^{|\alpha|}\\
&=\Delta_{Y^0,Y^1}z_{P,B,t}(\widetilde{\Frob}_{x_j}),
\end{split}
\end{align*}
since $\sum_\alpha(-1)^{|\alpha|}=(1-1)^{m-1}=0$. Applying the inverse of $A\xrightarrow{\ \cdot 2^{m-1}\ }2^{m-1}A_m$ as in \eqref{eq:diff-quotient} puts us in characteristic two. The alternating signs disappear, giving
\begin{equation}\label{eq:cube-obstruction}
\sum_\alpha\Pi_{m,j}(z_\alpha)=\nabla^t_{Y^0,Y^1;P}(\widetilde{\Frob}_{x_j}).
\end{equation}
Since $v_j=0$ for $j<m$ by \eqref{eq:chosen}, we can now combine \eqref{eq:artin} and \eqref{eq:cube-obstruction} to obtain
\begin{align*}
\begin{split}
\sum_\alpha\Art_{m,(Y^\alpha,P,B)}(u,v)
&=\beta\biggl(\sum_{\substack{j\in I\\j\ge m}}v_j\sum_\alpha\Pi_{m,j}(z_\alpha)\biggr)\\
&=\Psi(Y^0,Y^1;P,B).
\end{split}
\end{align*}
This is the exponent of the sign in \eqref{eq:phase-factor}.

Finally $v_m=0$ and $v_{m+1}=1$. Splitting off these coordinates in \eqref{eq:phase} gives
\begin{align*}
\begin{split}
\Psi(Y^0,Y^1;P,B)
&=\beta\bigl(\nabla^t_{Y^0,Y^1;P}(\widetilde{\Frob}_B)\bigr)\\
&\quad+\beta\biggl(\sum_{\substack{j\in I\\j>m+1}}v_j\nabla^t_{Y^0,Y^1;P}(\widetilde{\Frob}_{x_j})\biggr).
\end{split}
\end{align*}
The second term is independent of $B$ because the primes $x_j$ there are fixed and the normalized difference is independent of $B$ by \Cref{lem:difference}.
\end{proof}

\subsection{Removing the other vertex conditions}\label{subsec:box2}
Consider first $m=3$. Fix $Y^0=(Y_1^0,Y_2^0)$ and let $Y_1^1,Y_2^1$ vary. The following square records the factors in \eqref{eq:phase-factor}. In the three entries involving $\ind_E$ we write the two coordinates of $Y$ separately. All three indicators may depend on both $P$ and $B$.
$$
\begin{array}{c|cc}
 & Y_1^0 & Y_1^1\\
\hline
\noalign{\vskip 3pt}
Y_2^0 & \ind_E(Y_1^0,Y_2^0,P,B) & \ind_E(Y_1^1,Y_2^0,P,B)\\[3pt]
Y_2^1 & \ind_E(Y_1^0,Y_2^1,P,B) & G_{Y^0}(Y^1,P,B)
\end{array}
$$
Here the lower right entry contains the sign of the entire square. The two entries in the left column omit $Y_1^1$, so we can take their product for $p_1$ in \Cref{lem:box}. The upper right entry omits $Y_2^1$ and serves as $p_2$. The lower right entry still depends on both variables. Replacing its original test by \eqref{eq:last} is what allows us to keep separate restrictions on $P$ and $B$ there.

For general $m$, group the vertices $\alpha\ne(1,\ldots,1)$ in \eqref{eq:phase-factor} by the first coordinate $i$ with $\alpha_i=0$. For fixed $Y^0$ put
$$
p_i(Y^1,P,B):=\prod_{\substack{\alpha\in\{0,1\}^{m-1}\\\alpha_i=0,\ \alpha_j=1\ (j<i)}}\ind_E(Y^\alpha,P,B)\qquad(1\le i\le m-1),
$$
where for $i=1$ the only constraint is $\alpha_1=0$. Every vertex in the product uses $Y_i^0$, so $p_i$ is independent of $Y_i^1$. Substituting \eqref{eq:phase-factor} into \eqref{eq:first-box} now gives
\begin{align}\label{eq:grouped-box}
\begin{split}
\bigl|\E_{Y,P,B}f\bigr|^{2^{m-1}}
&\le 2^{(m-1)r(2^{m-1}-1)}\\
&\quad\cdot\E_{Y^0}\biggl|\E_{Y^1,P,B}G_{Y^0}(Y^1,P,B)\prod_{i=1}^{m-1}p_i(Y^1,P,B)\biggr|.
\end{split}
\end{align}
The absolute value inside the outer average allows us to apply \Cref{lem:box} for each $Y^0$ separately.

We apply the lemma in all $m+1$ coordinates of $(Y^1,P,B)$ with $p_m=p_{m+1}=1$. The factor $\ind_{E_u\cap F_u}$ in \eqref{eq:retained-phase} omits $B$, so we could include it in $p_{m+1}$. We would then lose the vanishing on $\mathcal R$ needed in \Cref{lem:ramification}. Likewise, putting $\ind_{E_v\cap F_v}$ into $p_m$ would lose the condition on $\Frob_B$. Keeping both factors in $G_{Y^0}$ leaves separate restrictions on the two sets of primes, which \Cref{lem:bilinear} allows.

Take independent copies $(Y^1,P,B)$ and $(Y^2,P',B')$, and put $(P_1,P_2):=(P,P')$ and $(B_1,B_2):=(B,B')$. For fixed $Y^0$, the bound \eqref{eq:box} becomes
\begin{align}\label{eq:box-fixed}
\begin{split}
&\biggl|\E_{Y^1,P,B}G_{Y^0}(Y^1,P,B)\prod_{i=1}^{m-1}p_i(Y^1,P,B)\biggr|^{2^{m+1}}\\
&\qquad\le\E_{Y^1,Y^2,P,P',B,B'}\prod_{\substack{\alpha\in\{1,2\}^{m-1}\\a,c\in\{1,2\}}}G_{Y^0}(Y^\alpha,P_a,B_c).
\end{split}
\end{align}
Raise \eqref{eq:grouped-box} to the power $2^{m+1}$ and move the power inside the average over $Y^0$ by convexity. Inserting \eqref{eq:box-fixed} and using $2^{m-1}2^{m+1}=4^m$, we obtain
\begin{align}\label{eq:second-box}
\begin{split}
\bigl|\E_{Y,P,B} f\bigr|^{4^m}
&\le 2^{(m-1)r(2^{m-1}-1)2^{m+1}}\\
&\quad\cdot\E_{Y^0,Y^1,Y^2,P,P',B,B'}\prod_{\substack{\alpha\in\{1,2\}^{m-1}\\a,c\in\{1,2\}}}G_{Y^0}(Y^\alpha,P_a,B_c).
\end{split}
\end{align}
The restrictions on the primes can still depend on $Y^0$. In the sum of the phases over $\alpha$, the dependence on $Y^0$ will disappear by \eqref{eq:telescope}.

\begin{lemma}\label[lemma]{lem:second-box}
The expectation on the right of \eqref{eq:second-box} is at most $q^{-N/9}$ for all sufficiently large $n$ depending only on $F$.
\end{lemma}

\begin{proof}
We exclude the coincidences $Y_i^1=Y_i^2$ for some $i$ and $P=P'$. By \eqref{eq:gridsize} their total probability is at most
\begin{equation}\label{eq:collision}
\sum_{i=1}^{m-1}\frac1{|\mathcal X_i|}+\frac1{|\mathcal P|} \ll_F mnq^{-N}.
\end{equation}
The product in \eqref{eq:second-box} has absolute value at most one, so this also bounds the contribution of the excluded terms. We allow $B=B'$ and coincidences with $Y_i^0$. Neither affects the following construction.

\smallskip
\noindent\emph{The two sets of primes.}
Fix $Y^0,Y^1,Y^2$ with $Y_i^1\ne Y_i^2$ for all $i$ and form the field $K$ in \eqref{eq:K} using $Y^1,Y^2$. We collect the restrictions from the two indicators in $G_{Y^0}$ by setting
\begin{align*}
\begin{split}
\mathcal P_0&:=\{P\in\mathcal P\mid (Y^0,Y^\alpha,P)\in E_u\cap F_u\text{ for all }\alpha\in\{1,2\}^{m-1}\},\\
\mathcal B_0&:=\{B\in\mathcal B\mid (Y^0,Y^\alpha,B)\in E_v\cap F_v\text{ for all }\alpha\in\{1,2\}^{m-1}\}.
\end{split}
\end{align*}
By \eqref{eq:retained-phase}, the first indicator in each factor of \eqref{eq:second-box} is independent of $B_c$ and the second is independent of $P_a$. Repetitions have no effect on an indicator, so the combined support condition is
\begin{equation}\label{eq:prime-support}
(P,P',B,B')\in\mathcal P_0^2\times\mathcal B_0^2.
\end{equation}
We check the two hypotheses of \Cref{lem:bilinear} for these sets.

For $P\in\mathcal P_0$ and $g\in\mathcal R\subset\mathcal D$, each event $E_u$ makes one term of \eqref{eq:telescope} vanish. Thus
\begin{equation}\label{eq:cube-descent}
\nabla^t_{Y^1,Y^2;P}(g)=\sum_{\alpha\in\{1,2\}^{m-1}}\nabla^t_{Y^0,Y^\alpha;P}(g)=0\qquad(g\in\mathcal R).
\end{equation}
For $B\in\mathcal B_0$, use $F_v$ in \eqref{eq:arrays} at $j=m+1$ with endpoints $Y^0,Y^\alpha$. For each $i$, taking $\alpha_i=1$ and $\alpha_i=2$ gives
$$
\chi_{Y_i^1}(\Frob_B)=\chi_{Y_i^0}(\Frob_B)=\chi_{Y_i^2}(\Frob_B).
$$
By the distinct degrees of the varying coordinates, $B$ is unramified in $K/F$. Using \eqref{eq:K} we obtain
\begin{equation}\label{eq:cube-splitting}
\eta_i(\Frob_B)=0\ \ (1\le i\le m-1)\quad\Longrightarrow\quad \Frob_B|_K=1\quad\Longrightarrow\quad B\text{ splits completely in }K.
\end{equation}
Hence \eqref{eq:cube-descent} and \eqref{eq:cube-splitting} hold throughout \eqref{eq:prime-support}. Any additional restrictions within $\mathcal P_0$ or $\mathcal B_0$ are allowed in \Cref{lem:bilinear}.

\smallskip
\noindent\emph{The product of signs.}
On \eqref{eq:prime-support} the exponent in \eqref{eq:second-box} is the sum of the phases \eqref{eq:phase} over $\alpha,a,c$. First sum over $c$. Every term independent of $B_c$ occurs twice and cancels in $\F_2$. By \Cref{lem:phase},
\begin{equation}\label{eq:phase-at-B}
\sum_{c=1}^2\Psi(Y^0,Y^\alpha;P_a,B_c)=\sum_{c=1}^2\beta\bigl(\nabla^t_{Y^0,Y^\alpha;P_a}(\widetilde{\Frob}_{B_c})\bigr).
\end{equation}
Next sum over $\alpha$. For fixed $a,c$ the telescoping identity \eqref{eq:telescope} gives
\begin{equation}\label{eq:sumphase}
\sum_{\alpha\in\{1,2\}^{m-1}}\beta\bigl(\nabla^t_{Y^0,Y^\alpha;P_a}(\widetilde{\Frob}_{B_c})\bigr)=\beta\bigl(\nabla^t_{Y^1,Y^2;P_a}(\widetilde{\Frob}_{B_c})\bigr).
\end{equation}
Finally sum over $a$. By \eqref{eq:cube-descent} and \Cref{lem:ramification}, the two choices of $P_a$ give the character $\xi_{P,P'}$ in \eqref{eq:xi}. By \eqref{eq:cube-splitting}, $\widetilde{\Frob}_{B_c}$ belongs to the common kernel of the $\eta_i$ and induces Frobenius at the chosen prime $w_{B_c}$ of $K$ above $B_c$. The character is unramified there, so
\begin{equation}\label{eq:phase-at-P}
(-1)^{\sum_{a=1}^2\beta(\nabla^t_{Y^1,Y^2;P_a}(\widetilde{\Frob}_{B_c}))}=\xi_{P,P'}(w_{B_c}).
\end{equation}
Combining \eqref{eq:phase-at-B}, \eqref{eq:sumphase} and \eqref{eq:phase-at-P} yields
\begin{equation}\label{eq:finalsigns}
\prod_{\substack{\alpha\in\{1,2\}^{m-1}\\a,c\in\{1,2\}}}G_{Y^0}(Y^\alpha,P_a,B_c)=\xi_{P,P'}(w_B)\,\xi_{P,P'}(w_{B'}).
\end{equation}

\smallskip
\noindent\emph{The bilinear sum.}
Fix $P'\in\mathcal P_0$ and $B'\in\mathcal B_0$. In \eqref{eq:finalsigns} the second factor is now a coefficient $a_P:=\xi_{P,P'}(w_{B'})$ of modulus one depending only on $P$. By \eqref{eq:prime-support} the average over $P,B$, with the contribution at $P=P'$ set to zero, is bounded in absolute value by
\begin{equation}\label{eq:cube-bilinear}
\frac{1}{|\mathcal P||\mathcal B|}\biggl|\sum_{P\in\mathcal P_0\setminus\{P'\}}\sum_{B\in\mathcal B_0}a_P\,\xi_{P,P'}(w_B)\biggr|\le q^{-N/8},
\end{equation}
where the inequality is \eqref{eq:bilinear} with $b_B=1$. The denominator is $|\mathcal P||\mathcal B|$ because the excluded pairs contribute zero to the original average. We need no lower bound on the densities of $\mathcal P_0$ and $\mathcal B_0$.

If either fixed prime is outside its allowed set, the contribution is zero. Thus \eqref{eq:cube-bilinear} holds uniformly when averaging over $P',B'$ and the three choices of $Y$. Adding the contribution in \eqref{eq:collision}, the expectation in \eqref{eq:second-box} is at most
$$
q^{-N/8}+O_F(mnq^{-N})=q^{-N/8}\bigl(1+O_F(mnq^{-7N/8})\bigr)\le q^{-N/9}
$$
for large $n$, since $m\le M$ and $N=\lfloor n^{1/100}\rfloor$.
\end{proof}

\subsection{The range of lifting levels}\label{subsec:levels}
\begin{proof}[Proof of \Cref{prop:cancellation}]
Apply \Cref{lem:second-box} to \eqref{eq:second-box}. The two applications of Cauchy-Schwarz have raised the original average to the power $2^{m-1}2^{m+1}=4^m$. Taking roots gives
\begin{align}\label{eq:root-saving}
\begin{split}
\bigl|\E_{Y,P,B}f\bigr|^{4^m}&\le 2^{(m-1)r(2^{m-1}-1)2^{m+1}}q^{-N/9},\\
\bigl|\E_{Y,P,B}f\bigr|&\le 2^{(m-1)r(1-2^{1-m})}q^{-N/(9\cdot4^m)}.
\end{split}
\end{align}
The partition by \eqref{eq:frob-array} therefore costs at most $2^{(m-1)r}$ after taking roots. The estimate is uniform in both lists and in the fixed coordinates. Substituting \eqref{eq:root-saving} into \eqref{eq:interpolation} yields
\begin{equation}\label{eq:full-saving}
\bigl|\E_{x\in\mathcal X}g_m(x;u,v)\bigr|\le \exp\biggl(O_F(m^2r^2+(m-1)r)-\frac{N\log q}{9\cdot4^m}\biggr).
\end{equation}
We compare the two terms in the exponent. By \eqref{eq:cutoffs} and \eqref{eq:lengths}, uniformly in $2\le m\le M$,
\begin{align*}
\begin{split}
m^2r^2+(m-1)r&\ll(\log n)^4=o(n^{1/200}),\\
\frac{N\log q}{9\cdot4^m}&\ge\frac{\lfloor n^{1/100}\rfloor\log q}{9n^{(\log 4)/1000}}\gg n^{1/100-(\log 4)/1000}.
\end{split}
\end{align*}
Since $1/100-(\log 4)/1000>1/200$, the exponent in \eqref{eq:full-saving} is at most $-n^{1/200}$ for sufficiently large $n$ depending only on $F$. This proves \Cref{prop:cancellation}. Together with \Cref{prop:initial} and the deduction in \Cref{sec:reduction}, it completes the proof of \Cref{thm:main}.
\end{proof}

\begin{rmk}[The rows needed for higher lifts]\label[rmk]{rmk:higher-rows}
For \Cref{prop:cancellation} it suffices that the rows $(u_i,v_i)$ with $i\in L$ include $M-1$ copies of $(0,0)$ and one copy each of $(1,0)$ and $(0,1)$ in $A^2$. Indeed, at level $m$ we use any $m-1$ of the zero rows for $Y_1,\ldots,Y_{m-1}$ in \eqref{eq:chosen}. When an inertia generator varies with $Y_i$, the other differences supply a factor of $2^{m-2}$. The zero row ensures that the assigned inertia value for either vector is divisible by two, giving the full factor of $2^{m-1}$ in \Cref{lem:difference}. This is why the entries must vanish in $A$ itself.

Take $(1,0)$ at $P$ and $(0,1)$ at $B$. Since $u_{m+1}=v_m=0$, the normalized differences for $u$ and $v$ are independent of $B$ and $P$, respectively, which separates the tests in \Cref{lem:last}. The character in \Cref{lem:ramification} ramifies above $P$ because $u_m=1$ and $\beta(1)=1$. Since $v_{m+1}=1$, the Frobenius term at $B$ occurs with coefficient one in \Cref{lem:phase}. The contributions from the fixed coordinates cancel when we compare $B$ and $B'$. We can reuse the same rows at every level. The stronger condition \eqref{eq:generic-rows} is useful at the first lift. For instance, when $q\equiv5\pmod8$, these three row types alone do not ensure that the four binary columns satisfy the affine spanning hypothesis of \Cref{lem:Raction}.
\end{rmk}

\appendix
\section{A double cover of an elliptic curve over \texorpdfstring{$\F_3$}{F3}}\label[appendix]{sec:example}

We return to the elliptic curve $E/\F_3$ of \Cref{ex:twist}, now as the base of a double cover. Write $y^2=x^3-x$ and let $O$ be its point at infinity. Its four rational points are $O$ and $(r,0)$ for $r\in\F_3$. All three affine points have order two. Using \eqref{eq:degree-splitting} and \eqref{eq:unramified-torsion}, we obtain
$$
\Pic^0(E)\simeq E(\F_3)\simeq\F_2^2,\qquad \dim_{\F_2}H^0=2,\qquad \dim_{\F_2}\mathcal U=3.
$$ First we exhibit a nonzero diagonal symbol in \Cref{lem:normtrace}. We then give a cover for which the initial equations detect the full multiplicity of a central zero. In this appendix we apply the local arguments directly, without the size conditions of \Cref{def:typical}.

\subsection{A nonzero diagonal symbol}\label{subsec:diagonal-example}
Write $\F_9=\F_3(i)$ with $i^2=-1$. Take $P:=(i,1-i)$ and $f:=(1+i)(y-1-i)$. The simple zeros of $f$ are $(r-i,1+i)$ for $r\in\F_3$, including $P^*$, and it has a triple pole at $O$. At $P$ the function $f$ is a unit, while $f^*$ has a simple zero. Thus
$$
f(P)=(1+i)i=i-1,\qquad \operatorname{N}_{\F_9/\F_3}(i-1)=(i-1)(-i-1)=-1.
$$
The residue is a nonsquare, giving $(f,f^*)_P=1$ by \eqref{eq:binary-invariant}.

Translation by $r\in\F_3$ in the $x$-coordinate gives the same value at the two other split pairs. At $O$, with uniformizer $-x/y$, the leading unit is $-(1+i)$, also of norm $-1$. Thus \eqref{eq:normtrace} reads
$$
\underbrace{1+1+1}_{\text{split pairs}}+\underbrace{(-3\bmod 2)\cdot1}_{O}=0\qquad\text{in }\F_2.
$$
The last three contributions determine the first, which shows why the diagonal cannot in general be set equal to zero.

\subsection{A central zero of order four}\label{subsec:explicit}
Consider the double cover $X\to E$ given by $z^2=f$ with $f:=y^9-y$, and let $\chi$ be its quadratic character. The map $E\to\P^1_y$ has degree three and is unramified above the affine line, since the derivative of $x^3-x-y^2$ with respect to $x$ is $-1$. Thus $f$ has $27$ simple geometric zeros and a pole of order $27$ at $O$. Using \eqref{eq:branch-conductor}, \eqref{eq:double-genus} and \eqref{eq:rational-splitting}, we find
$$
\deg\mathfrak f(\chi)=27+1=28,\qquad 2g_X-2=2(2g_E-2)+28=28,\qquad \deg P_\chi=2(15-1)=28.
$$

There is a geometric reason for vanishing. The map $X\to H_4$ given by $(x,y,z)\mapsto(y,z)$ has degree three, where $H_4$ is the genus-four curve $z^2=t^9-t$. On rational Tate modules, norm after pullback is multiplication by three. Pullback is therefore injective. The two involutions are compatible and the quotient of $H_4$ is rational, so the image lies in $V^-$.

To find the contribution from $H_4$, observe that $t^9-t=0$ throughout $\F_9$. For $t\in\F_{81}\setminus\F_9$ we have
$$
(t^9-t)^9=t-t^9,\qquad (t^9-t)^8=-1,\qquad (t^9-t)^{40}=-1.
$$
Thus every nonzero value is a nonsquare in $\F_{81}$. Including the point at infinity, both point counts are ten. For the eight Frobenius eigenvalues $\alpha_1,\ldots,\alpha_8$ on $V_{H_4}$, \eqref{eq:weil} gives
\begin{equation}\label{eq:example-traces}
\sum_{j=1}^8\alpha_j^2=1+9-10=0,\qquad \sum_{j=1}^8\alpha_j^4=1+81-10=72.
\end{equation}
Each $\alpha_j^4$ has modulus $9$. Equality in the triangle inequality in \eqref{eq:example-traces} gives $\alpha_j^4=9$ for every $j$. The first sum forces four squares to be $3$ and four to be $-3$. Conjugate roots occur with equal multiplicities over $\Q$, so
$$
\det(1-u\Phi\mid V_{H_4})=(1-3u^2)^2(1+3u^2)^2=(1-9u^4)^2.
$$
This factor of $P_\chi$ accounts for at least two zeros at $u=3^{-1/2}$, counted with multiplicity.

We compute the precise order of vanishing on $X$ independently. Write $\eta_d$ for the quadratic character of $\F_{3^d}$ extended by zero and $\Tr_d$ for the trace to $\F_3$. The $\F_3$-linear map $x\mapsto x^3-x$ on $\F_{3^d}$ has kernel $\F_3$. Its image is contained in $\ker\Tr_d$, and both spaces have dimension $d-1$. Hence
\begin{equation}\label{eq:example-fiber}
\#\{x\in\F_{3^d}\mid x^3-x=y^2\}=3\ind_{\{\Tr_d(y^2)=0\}}.
\end{equation}
The branch point $O$ contributes zero. Combining \eqref{eq:example-fiber} with \eqref{eq:counts} and \eqref{eq:quotient} yields
\begin{equation}\label{eq:example-sums}
\log P_\chi(u)=\sum_{d\ge1}\frac{s_d}{d}u^d,\qquad
s_d:=3\sum_{\substack{y\in\F_{3^d}\\\Tr_d(y^2)=0}}\eta_d(y^9-y).
\end{equation}
For odd $d$ the involution $y\mapsto-y$ gives $s_d=0$. For even $d\le14$ the sums are
$$
\begin{array}{c|rrrrrrr}
d&2&4&6&8&10&12&14\\
\hline
s_d&0&-48&-108&-720&-4320&-6588&18144
\end{array}
$$
For $d=2e$ we can express $s_{2e}$ as a sum over $\F_{3^e}^2$. Choose a nonsquare $D\in\F_{3^e}$ and write $y=a+b\sqrt D$ with $a,b\in\F_{3^e}$. The conjugate of $y$ is $a-b\sqrt D$. Consequently,
\begin{align*}
\begin{split}
\Tr_{2e}(y^2)&=2\Tr_e(a^2+Db^2),\\
y^9-y&=(a^9-a)+(D^4b^9-b)\sqrt D,\\
\eta_{2e}(y^9-y)&=\eta_e\bigl((a^9-a)^2-D(D^4b^9-b)^2\bigr).
\end{split}
\end{align*}
The last line uses $\eta_{2e}(w)=\eta_e(w^{3^e+1})$, since $(3^e+1)(3^e-1)/2=(3^{2e}-1)/2$.

Write $P_\chi(u)=\sum_{j=0}^{28}c_j u^j$. Differentiating \eqref{eq:example-sums} and multiplying by $uP_\chi(u)$ gives
$$
\sum_{j=1}^{28}jc_j u^j=P_\chi(u)\sum_{d\ge1}s_du^d.
$$
Comparing coefficients and using the functional equation \eqref{eq:functional-equation} gives
\begin{equation}\label{eq:example-coefficients}
c_0=1,\qquad jc_j=\sum_{d=1}^j s_dc_{j-d}\quad(1\le j\le14),\qquad c_{28-j}=3^{14-j}c_j\quad(0\le j\le14).
\end{equation}
For instance, $c_2=0$, $c_4=-48/4=-12$ and $c_6=-108/6=-18$. Using the full table in \eqref{eq:example-coefficients} yields
\begin{equation}\label{eq:example-poly}
P_\chi(u)=(1-3u^2)^4(1+3u^2)^2(1+3u^2+12u^4+27u^6+81u^8)^2.
\end{equation}
The central zero has order four. Thus \eqref{eq:multiplicity} gives two copies of the abelian surface $A_3$ in the Prym variety of this cover.

\subsection{The inertia vectors at the first lift}
We take $Q:=O$. There are seven even-degree branch primes. Six have degree two and are represented by $P_{r,\pm}:=(r+i,\pm(1-i))$ for $r\in\F_3$. The seventh, denoted by $P_6$, is represented by $y=i$ and $x^3-x=-1$. It has degree six since the latter equation has no root over $\F_9$ by the trace criterion. The remaining finite branch primes lie over $y=0,1,-1$ and have odd degree.

By \eqref{eq:odd-inertia} the reduction to $k$ of any lift to level two is unramified outside these seven primes and locally trivial at $O$. A basis for the space of quadratic characters with these restrictions is represented by
$$
g_r:=(x-r)^2+1\quad(r\in\F_3),\qquad g_*:=y^2+y-1,\qquad g_6:=y^2+1,\qquad x,\qquad x-1.
$$
In the order $P_{0,+},P_{0,-},P_{1,+},P_{1,-},P_{2,+},P_{2,-},P_6$, the valuation parities of the first five functions are
\begin{equation}\label{eq:example-inertia}
\begin{array}{c|cc|cc|cc|c}
g_0&1&1&0&0&0&0&0\\
g_1&0&0&1&1&0&0&0\\
g_2&0&0&0&0&1&1&0\\
g_*&1&0&1&0&1&0&0\\
g_6&0&0&0&0&0&0&1
\end{array}
\end{equation}
The five rows are independent. For $a=0,1$ the function $x-a$ has divisor $2[(a,0)]-2[O]$, so \eqref{eq:inertia-parity} gives a zero inertia vector. These two characters are detected on Frobenius. Indeed, at $P_{r,\pm}$,
$$
\operatorname{N}_{\F_9/\F_3}(r+i-a)=(r-a)^2+1,\qquad \chi_{x-a}(\Frob_{P_{r,\pm}})=\ind_{\{r\ne a\}}.
$$
The evaluations for $r=0,1$ form an invertible binary matrix, so these characters are independent and the seven prime classes span $H^0$. All seven functions have even valuation and square leading unit at $O$. By \Cref{lem:classes} and \eqref{eq:constant-twist}, the dimensions of the allowed valuation vectors and the unramified kernel after normalization are respectively
$$
7-\dim_{\F_2}H^0=5,\qquad \dim_{\F_2}\mathcal U-1=2.
$$
This proves the basis assertion.

We compute the first projected equations in this basis. The unknowns are the seven binary exponents of the basis functions in a square class. Each even branch prime contributes one row, because after projection to $k=\F_2$ the local equation is a single bit. In particular, the two unramified basis functions still have columns in this matrix, although they contribute nothing to the inertia vector.

For an even branch prime $P$ and a basis element $g$, let $e_P(g):=\ord_P(g)\bmod2$ in $\{0,1\}$. By \eqref{eq:first-local} the coefficient of $g$ in the row at $P$ is
\begin{equation}\label{eq:example-entry}
\chi_g(\Frob_P)+\bigl(\chi_f(\Frob_P)+\deg P/2\bigr)e_P(g)=\chi_{g/f^{e_P(g)}}(\Frob_P)+\frac{\deg P}{2}e_P(g).
\end{equation}
The quotient has valuation zero at $P$, so its character value is the nonsquare indicator of its residue. At a simple zero of $g$ this residue equals $(dg/dy)/(df/dy)=-dg/dy$ since $df/dy=-1$. This is the cancellation of the self evaluation used in \Cref{lem:dual-system}. We obtain the matrix
\begin{equation}\label{eq:example-matrix}
\begin{array}{c|ccccccc}
&g_0&g_1&g_2&g_*&g_6&x&x-1\\
\hline
P_{0,\pm}&0&1&1&1&1&0&1\\
P_{1,\pm}&1&0&1&1&1&1&0\\
P_{2,\pm}&1&1&0&1&1&1&1\\
P_6&0&0&0&1&1&0&0
\end{array}
\end{equation}
where each of the first three rows occurs twice. For the last row one can use that the norms of $x-r$ and $(x-r)^2+1$ to $\F_9$ are both $-1$.

For example, in the row $P_{0,+}$ take $g=g_0=x^2+1$. Differentiating $x^3-x=y^2$ gives $dx/dy=y$ in characteristic three. Hence
$$
-\frac{dg_0}{dy}(P_{0,+})=xy\big|_{P_{0,+}}=i(1-i)=1+i,\qquad \operatorname{N}_{\F_9/\F_3}(1+i)=-1.
$$
The two terms on the right of \eqref{eq:example-entry} are both one. Their sum in $\F_2$ explains the zero in the first column of \eqref{eq:example-matrix}.

The sum of the first three displayed rows in \eqref{eq:example-matrix} is the last row. The minor in the columns $g_*,x,x-1$ of the first three rows has determinant one over $\F_2$. Hence the matrix has rank three. Its last two columns have rank two, so the kernel contains no nonzero unramified character. More explicitly, the four square classes
$$
g_0x,\qquad g_1(x-1),\qquad g_2x(x-1),\qquad g_*g_6
$$
belong to the kernel, as one checks by adding the corresponding columns. Their inertia vectors are independent by \eqref{eq:example-inertia}. The first three are supported on the disjoint pairs $P_{r,\pm}$ for $r=0,1,2$, respectively, and the last has a nonzero coordinate at $P_6$. This exhibits the entire four-dimensional space allowed by the first projected equations.

Conversely, the prime classes just computed and $[O]$ span $H$, the only spanning hypothesis needed in \Cref{lem:detection}. Write $x$ for the tuple of branch primes other than $O$ in the notation of \eqref{eq:W}. Applying \Cref{prop:two} to \eqref{eq:example-poly} and using the rank of \eqref{eq:example-matrix} gives
$$
4=\ord_{s=1/2}L(s,\chi)\le\dim_k\red\biggl(\bigcap_{m\ge1}W_m(x)\biggr)\le\dim_k\red(W_2(x))\le7-3=4.
$$
The four independent vectors given by \Cref{prop:two} come from integral cocycles. Since they span the four-dimensional space allowed by the projected equations, every vector in that space is realized by an integral cocycle. The upper bound comes from the first lifting equations, and equality uses the independent computation of the order of vanishing.

\bibliographystyle{amsplain}
\bibliography{references}
\end{document}